\documentclass[a4paper, 12pt]{article}     % onecolumn (second format)
\usepackage{amsmath}
\usepackage{ stmaryrd }
\usepackage{amsthm}
\usepackage{url,a4wide}
\usepackage{amsmath,xspace,color,pict2e}
\usepackage{amsfonts,amssymb}
\usepackage[UKenglish]{babel}
\usepackage{macros}
\usepackage{tikz-cd}
\usepackage{enumerate}
\usepackage{mathtools}
\usepackage[mathscr]{eucal}
\begin{document}
\date{}

\title{Hermitian duals and the local Langlands correspondence for rigid inner twists}

\author{Maximilien J. Mackie \\
% Mathematical Institute, University of Oxford \\ 
%\url{maximilien.mackie@maths.ox.ac.uk}
}

\maketitle
%Introduction: compare with Kaletha formula for contragredient
\begin{abstract}
    The local Langlands correspondence is a conjectural relation between representations of a $p$-adic group and L-parameters. In this paper we state a  conjectural  enhanced local Langlands correspondence for representations of rigid inner twists and show, assuming this correspondence, that hermitian duality corresponds to twisting enhanced L-parameters by the antilinear involution on the L-group associated to the compact real form. %We also show various standard desiderata of the local Langlands correspondence are in fact equivalent to this compatibility with hermitian duals.
    Along the way we prove a Langlands classification for representations of rigid inner twists.
\end{abstract}

\tableofcontents

\section{Introduction}
The local Langlands correspondence is a (in many cases conjectural) relation between representations of a reductive group and L-parameters. There are various  operations one may perform on a representation, and it is natural to identify how these are realised as operations on L-parameters. 
For the contragredient this has been well-studied  \cite{ AdamsVogan16, kaletha12} and shown to correspond to composing the  enhanced L-parameter with the Chevalley involution on the L-group. Adams and Vogan also show, for $\GL_n(\Re)$, that the hermitian dual corresponds to composing the L-parameter with antilinear involution associated to the compact real form on the L-group (we also refer to this involution as the compact real form). This involution has also been studied by Antor and Okada \cite{AntorOkada} for unipotent representations of arbitrary $p$-adic groups.

\subsection{Motivation}
Fix a faithful embedding  $R \colon \LG \to \GL_n(\C)$ with image stable under $g \mapsto \overline{g^{\tr}}^{-1}$. These exist by Lemma \ref{Lemma: faithfulEmbH},  and gives a compact real form $\sigma$ on $\LG$. For an L-parameter $\phi \colon L_F \to \LG$ write $\phi^\sigma = \sigma \circ \phi$. Then $R \circ \phi$ is a complex representation of $L_F$ depending only on the conjugacy class of $\phi$, and
\[
({R} \circ \phi^\sigma)(\gamma) =  \left(\overline{({R} \circ \phi)(\gamma)}^\tr\right)^{-1}
\]
so ${R} \circ \phi^\sigma$ is the hermitian dual of $R \circ \phi$. This shows, on the Galois side, that hermitian duality corresponds to the compact real form.

Now suppose the existence of a  Langlands correspondence which associates tempered representation to  L-parameters $\phi$ with bounded image. We show, for an arbitrary reductive $p$-adic group $G$, that taking the hermitian dual corresponds to twisting by a compact real form on the L-group. Unlike the contragredient, there is little to do in the tempered case: it is well-known that tempered representations are unitary, and we show that an L-parameter is bounded if and only if it can be conjugated to have image lying in the fixed points of $\sigma$ (Proposition \ref{prop: tempered params}). %The same argument works % $\sigma$ fixes 
%for  enhanced L-parameters. %(Lemma \ref{lemma: enh well defined +}). 
The main work of this article therefore is in extending this to the nontempered enhanced setting.

\subsection{Main results}
Let $F$ be a nonarchimedean local  field of characteristic zero, $\bG$  a quasisplit connected reductive $F$-group, and $\bZ = Z(\bG_\der)$. Let $\Pi^\rig(\bG, \bZ)$ denote the set of isomorphism classes of representations of rigid inner twists of $\bG$ realised by $\bZ$ \cite{Kaletha2016Rigid}. This  contains all irreducible representations of all inner forms of $\bG$. For a  Levi $\bM$ let $\Pi_\temp^\rig(\bM, \bZ)$ for the set of tempered representations of rigid inner twists of $\bM$ realised by the same $\bZ = Z(\bG_\der)$.

%By Theorem \ref{thm: Langlands class rep of RI}s

Let $\mathcal{E}(\bG)$ be the set of enhanced L-parameters of $\bG$. For a  Levi $\bM$ let $\cE_\bdd(\bM)$ be the set of bounded enhanced L-parameters.
Our Langlands conjecture (see Conjecture \ref{conj: LLC}) is the existence of bijections
\[
\LL \colon \Pi^\rig(\bG, \bZ) \to \cE(\bG), \qquad \LL_\bM \colon \Pi^\rig_\temp(\bM, \bZ) \to \cE_\bdd(\bM)
\]
compatible with
\begin{enumerate}
    \item parabolic induction on both sides,
    \item the representations of an $F$-group $\bG'$ inner to $\bG$, determined by some cohomology class $[c]$, are in bijection with the subset of enhanced L-parameters for which a certain central subgroup has character associated to the same class via Kaletha's perfect pairing (\ref{eq: Kaletha}).
 %   \item compatibility with the action of the Weyl group on both sides.
\end{enumerate}

In particular we prove a Langlands classification for representations of rigid inner twists, and use this to extend Kaletha's conjectural tempered local Langlands correspondence for rigid inner twists \cite{Kaletha2016Rigid}. In a different direction, Solleveld's adaptation of the Langlands classification for representations has been used to extend a tempered correspondence for an arbitrary $p$-adic group  to a full correspondence in \cite{ABPS} without the additional assumption of a tempered correspondence for Levi subgroups.

Under the assumption of %Conjecture \ref{conj: LLC}
these bijections, we show the following are equivalent (Proposition \ref{prop: equivalences}):
    \begin{enumerate}
        \item the map $\LL$ is compatible with the action of the Weyl group on both sides, 
        \item for every $\dot \pi \in \Pi^\rig(\bG, \bZ)$, $\LL(\dot \pi^h) = \LL(\dot \pi)^\sigma$, and
        \item the map $\LL$ is compatible with Silberger and Zink's \cite[1.4*, 4.6*]{SilZink} alternative Langlands classification of representations and of L-parameters (see \S \ref{sec: equivalences}).
    \end{enumerate}

\paragraph{Acknowledgement.}
It is my pleasure to thank Dan Ciubotaru, James Newton, and Mario Marcos Losada for many useful discussions.

\section{Groups over $F$}
Fix a connected reductive group $\bG$ over a nonarchimidean local field of characteristic zero $F$.
We follow the notation  of \cite{SilZink} and \cite{casselman}. The definitions of parabolic subgroups and relative Weyl groups is based on \cite[\S25]{Milne_2017}. %For an algebraic group $\bH$   over $F$  we use ordinary letters $G=\bG(F)$ to denote the $F$-rational points and write
%$\Pi(H)$ to denote the set of isomorphism classes of irreducible smooth complex representations of $H$.

\subsection{Parabolic subgroups} \label{sec: parabolics}

 %, split over the extension $E$  with Galois group $\Gamma_{E/F}$. 
Fix a maximal $F$-split torus $\bA_0$ of $\bG$.
The relative Weyl group 
\begin{equation} \label{eq: rational Weyl group}
    W (\bG, \bA_0) = N_\bG(\bA_0)(F) / Z_\bG(\bA_0)(F) = (N_\bG(\bA_0) / Z_\bG(\bA_0))(F)
\end{equation}
 is canonically isomorphic to the Weyl group of the relative root system $\Sigma_0$ obtained from the adjoint action of the torus $\bA_0$  on $\Lie \bG$ \cite[25.16]{Milne_2017}. The action of $w \in W(G, A_0)$ on $a \in A_0$ is by $w(a) = n a n^{-1}$ where $n \in N_\bG(\bA_0)(F)$ is any lift of $w$.

 The centraliser $\bM_0 = Z_\bG (\bA_0) \supset \bA_0$  is a minimal $F$-Levi of $\bG$. Fix  a minimal $F$-parabolic $\bP_0 = \bM_0 \bN_0$. This determines a relative base and positive subset $\Delta_0 \subset \Sigma_0^+ \subset \Sigma_0$ such that $\bN_0$ is generated by the relative root groups $\bU_\alpha$ for $\alpha \in \Sigma_0^+ $. For  $\Theta \subset \Delta_0$   let $\bP_\Theta$ be the group generated by $\bM_0$ and $\bU_{\alpha}$ for $\alpha \in \Sigma_0^+ \cup (\Sigma_0 \cap \Z \Theta)$. Thus $\bP_\varnothing = \bP_0$ and $\bP_{\Delta_0} = \bG$. Let  
$\bA_\Theta = \left(\bigcap_{\alpha \in \Theta} \ker \alpha \right)^0$ and  $\bM_\Theta = Z_\bG(\bA_\Theta)$. Then $\bP_\Theta$ admits Levi decomposition
\[
\bP_\Theta = \bM_\Theta \bN_\Theta
\]
where $\bN_\Theta$ is the unipotent radical, generated by the root groups $\bU_{\alpha}$ for $\alpha \in \Sigma_0^+ \backslash  \Z \Theta$.

An $F$-parabolic subgroup $\bP$ is %\emph{semistandard}  if $\bM_0 \subset \bP$ and 
\emph{standard}  if it contains $\bP_0 $. Every standard $F$-parabolic has the form $\bP_\Theta$ for a unique $\Theta \subset \Delta_0$. Every $F$-parabolic is $G$-conjugate to a standard $F$-parabolic.

Let $\bP$ be %semistandard 
standard. There are uniquely determined subgroups
$$\bN_P,\quad \bM_P , \quad \bA_P$$
which are the unipotent radical, the  unique %\emph{semistandard}
\emph{standard} Levi 
containing
$\bM_0$, and the maximal central $F$-split torus in the centre of $\bM_P$. These satisfy
\[
\bA_P \subset \bA_0 \subset \bM_0 \subset \bM_P.
\]
Thus
$ \bA_{\bP_\Theta} = \bA_\Theta $, $\bM_{\bP_\Theta} = \bM_\Theta$,  $\bN_{\bP_\Theta} = \bN_\Theta$.
%A Levi factor is \emph{standard} if it is the semistandard Levi of a standard parabolic.

 The \emph{opposite} parabolic $\bP^\op$  to $\bP$ (with respect to $\bM_\bP$)  is uniquely determined by having the same Levi $\bM_\bP$ and satisfying $\bP \cap \bP^\op =\bM_\bP$. Hence $\bP^\op = (\bP \cap\bP^\op) \bN_\bP^\op$ with $\bN_\bP^\op$ generated by the root subgroups $\bU_{-\alpha}$ negative to those occurring in $\bN_\bP$. This is defined over $F$. 

Let $w_0 \in W(\bG, \bA_0)$ be the long element of the relative Weyl group of $\bG$, and  similarly $w_\Theta \in W(M_\Theta, A_0) \subset W(\bG, \bA_0)$.  Let
 \begin{equation}
     \Theta^* =   w_0 w_\Theta \Theta = -w_0 \Theta \subset \Delta_0.
 \end{equation}
% and $\bM_\Theta^* = \bM_{\Theta^*}$. Similarly for $\bP_\Theta$, $ \bN_{\Theta}$, $\bA_\Theta$.

\subsection{Unramified characters}
For a reductive group $\bH$ over $F$ let $X^*(\bH)$ be the group of $F$-rational characters $\bH \to \GL_1$.
For an $F$-Levi $\bM$ %of an $F$-parabolic $\bP$  
let $\afr_\bM^*  = X^*(\bM) \otimes \Re$ and $\afr_{\bA_\bM}^* = X^*(\bA_\bM) \otimes \Re$. Restriction gives a canonical isogeny of $F$-rational character groups $X^*(\bM) \to X^*(\bA_\bM)$ so we identify $\afr_{\bA_\bM}^*  = \afr_\bM^*$.
Let $X_\hyp(\bM) =  \Hom(\bM(F) , \Re_{>0}) $ be the group of positive real valued continuous unramified characters of $\bM(F)$. There is a canonical isomorphism 
\begin{equation} \label{eq: characters}
    \afr_\bM^*  \to X_\hyp(\bM), \qquad \nu \otimes s \mapsto (\chi_\nu \colon x \mapsto |\nu(x)|_F^s)
\end{equation}
where $|\cdot|$ is the normalised absolute value on $F$.

For a %semistandard 
standard Levi $\bM$ restriction along $\bM \supset \bM_0$  gives an inclusion $\Res{{M_0}}{{M}} \colon \afr_\bM^* \subset  \afr_{\bM_0}^* $, %with which we identify $\afr_M^* \subset  \afr_{M_0}^*$
 and also $ \afr_{\bM_0}^* \supset \Delta_0$ via the identification $\afr_{\bA_0}^* = \afr_{\bM_0}^*$.

Suppose $\bP_\Theta$ is a standard parabolic with standard Levi $\bM_\Theta$.  Let 
\[
\Delta(\bP_\Theta)  = \{ \alpha |_{\bA_\Theta} : \alpha \in \Delta_0 \backslash \Theta \} \subset X^*(\bA_\Theta).
 \]
 This is the set of simple roots which occur in the action of $\bA_\Theta$ on $\Lie \bN_\Theta$ and is in bijection with $\Delta_0 \backslash \Theta$.
A real parameter $\nu \in \afr_{\bM_\Theta}^*$ is \emph{regular and positive} if for all $\alpha \in \Delta(\bP_\Theta)$,
\[
\la  \nu ,   \alpha \ra > 0 
\]
where $\la, \ra$ is any  $W(G, A_0)$-invariant inner product on $\afr_{\bM_0}^*$. The set of regular and positive real parameters in $\afr_{\bM_\Theta}^*$ is $\afr_{\Theta}^{*+}$. 

%\begin{lemma}
%  Under the inclusions $\afr_{M_\Theta}^* \subset  \afr_{M_0}^*$ and $\Theta \subset \afr_{M_0}^*$,
%  \[
%  \afr_{M_\Theta}^* = \Theta^\perp.
%  \]
%\end{lemma}
%\begin{proof}
%    The first claim follows from the definition of $\bA_\Theta = (\bigcap_{\alpha \in \Theta} \ker \alpha)^\circ$. 
%\end{proof}

\subsection{Splitting the $\bG$}

The algebraic group $\bG$ splits  over a finite Galois extension $E$ with Galois group $\Gamma_{E/F}$.   Fix an  $E$-split maximal  torus and Borel $\bT \subset \bB \subset \bG_E$
satisfying $\bT(\overline{F}) \subset \bM_0(\overline{F})$ and
\[
\bP_0(\overline{F}) \supset \bB(\overline{F}) \supset \bT (\overline{F}) \supset \bA_0(\overline{F}).
\] 
This determines an absolute based root datum
\[
\R = \R(\bG_E, \bT, \bB) = (X^*(\bT), \Sigma(\bT, \bG), X_*(\bT), \Sigma(\bT, \bG)^\vee, \Delta(\bT, \bB)).
\]

 There is a  restriction map $X^*(\bT) \to X^*(\bA_0) = X^*(A_0)$ and $\Delta_0 = \{ \alpha|_{\bA_0} : \alpha \in \Delta(\bT, \bB), \alpha|_{\bA_0} \neq 0 \}$. When $\bG$ is quasisplit  $(\bP_0)_E = \bB$ and $(\bM_0)_E = \bT$.

A parabolic subgroup of $\bG_E$ is \emph{absolutely standard} if it contains $\bB$. Its Levi factor
containing $\bT$ is then also called absolutely standard. Every absolutely standard parabolic has an uniquely determined absolutely standard Levi. 

Let
$I \subset \Delta(\bT,\bB)$ and $W_I \subset W(\bG_E,\bT)$ be the subgroup generated by the simple
reflections $s_\alpha$, $\alpha\in I$. Then $W_I=W(\bM_I,\bT)$ and $\bP_I=\bB W_I\bB$, and $W_I\mapsto\bP_I$
is an inclusion-preserving bijection between subgroups of $W(\bG_E,\bT)$ generated by simply reflections, and the absolutely
standard parabolic subgroups of $\bG_E$ \cite[2.3]{SilZink}.

The absolute based root datum $\R = \R(\bG_E, \bT , \bB)$
%\[
%%\R(\bG, \bT , \bB) = \{ X^*(\bT) , \Sigma(\bT, \bG_E), X_*(\bT) , %\Sigma(\bT , \bG_E)^\vee, \Delta(\bT , \bB) \}
%\]
receives an action $ \Gamma_{E/F} \to \Aut \R$ \cite[2.1]{SilZink} (see also \cite[\S4.1]{taibi}). A choice of pinning 
\[
\cP = ( \bB, \bT, \{X_\alpha : \alpha \in \Delta(\bT, \bB) \} )
\]
on $\bG_E$ identifies \cite[\S23e]{Milne_2017}
\[
\Aut \R \cong \Aut (\bG_E , \cP) \subset \Aut \bG_E
\]
 and the composition is an action by pinned  automorphisms $\mu \colon \Gamma_{E/F} \to \Aut(\bG_E, \cP)$.

%\begin{lemma}[{\cite[2.3.4 Proposition]{silberger}}] \label{lem: restriction parabolics}
%    An absolutely standard parabolic $\bP_{\widetilde{\Theta}}$ of $\bG_{{E}}$ is defined over $F$ if and only if it is standard (i.e., it contains $\bP_0$) and ${\widetilde{\Theta}}$ is stable under $\widetilde{\mu}(\Gamma_{E/F})$. In this case its absolutely standard Levi is also defined over $F$. 
%\end{lemma}

\begin{lemma}[{\cite[2.4.3 Corollary]{SilZink}}] \label{lemma: restriction E to F}
  Let $\widetilde{\Theta} \subset \Delta(\bT, \bB)$.  The absolutely standard parabolic $\bP_{\widetilde{\Theta}}$ of $\bG_{{E}}$ is defined over $F$ if and only if  it contains $(\bP_0)_E$, and $\widetilde{\Theta}$ is stable under ${\mu}(\Gamma_{E/F})$. In this case its absolutely standard Levi is also defined over $F$. 
\end{lemma}
%We call these \emph{absolutely standard $F$-parabolics}. 
For $\widetilde{\Theta} \subset \Delta(\bT, \bB)$ satisfying the above condition write $\bP_\Theta$, $\Theta \subset \Delta_0$ for the standard $F$-parabolic satisfying $(\bP_\Theta)_E = \bP_{\widetilde{{\Theta}}}$. Conversely it is clear that if $\bP_\Theta \subset \bG$ is  a standard parabolic then $(\bP_\Theta)_E = \bP_{\widetilde \Theta}$ is an absolutely standard parabolic corresponding to $\widetilde \Theta \subset \Delta(\bT, \bB)$. This determines an injective map
\[
\Theta \mapsto \widetilde{\Theta}
\]
from subsets of $\Delta_0$ to $\mu(\Gamma_{E/F})$-stable subsets of $\Delta(\bT, \bB)$, which is a bijection if $\bG$ is quasisplit.

\begin{corollary}
    Let $I_0 = \Delta(\bT , \bB \cap (\bM_0)_E) \subset \Delta(\bT , \bB)$ be the simple roots for the split group $(\bM_0)_E$. Then $I_0$ is $\mu(\Gamma_{E/F})$-stable and
    \[
    (\bP_0)_E = \bP_{I_0}, \quad (\bM_0)_E = \bM_{I_0}.
    \]
   An absolutely standard parabolic $\bP_I $ is defined over $F$ if and only if $I \supset {I_0}$ and $I$ is $ \mu (\Gamma_{E/F})$-stable. Similarly for Levis.
\end{corollary}

\section{Complex groups}

\subsection{Compact real forms}
 Throughout this subsection $H$ is a complex linear reductive algebraic  group with finitely many connected components and identity component $H^\circ$.

\begin{definition}
    A \emph{compact real form} $\sigma$ on  $H$ is an antiholomorphic involutive automorphism such that the fixed point set $H^\sigma$ is a  compact subgroup meeting every connected component of $H$.
\end{definition}
  For $g \in \GL_n(\C)$ let $g^* = \overline{{} g^\tr}$. Then $g \mapsto (g^*)^{-1}$ is a compact real form on $\GL_n(\C)$ with fixed points $U(n)$.

\begin{lemma}[{\cite[Lemma 2.1]{Mostow}, see also \cite[Lemma 3.5]{Adams_2018}}] \label{lemma: Mostow}
    Let $\sigma$ be a compact real form on  $H$. Let $K = H^\sigma$ and $\frak{p} = i \Lie(K)$. Then $K$ is a maximal compact subgroup and
\[
K \times \frak{p} \to H
\]
is a diffeomorphism.
   % \begin{enumerate}
 %       \item $K \times \frak{p} \to H$ is a diffeomorphism, and
  %      \item  $K$ is maximal compact in $H$ meeting every connected component.
 %   \end{enumerate}
\end{lemma}

\begin{lemma} \label{Lemma: faithfulEmbH}
    There is an embedding $H \to \GL_n(\C)$ such that $K \subset U(n)$ and $\sigma(g) = (g^*)^{-1}$. 
\end{lemma}

\begin{proof} 
Take a faithful representation $H \to \GL(V)$. As $K$ is compact in $\GL(V)$  there is a basis of $V$ identifying $\GL(V) = \GL_n(\C)$ such that $K \subset U(n)$. Hence $\sigma(g)  = g = (g^*)^{-1}$ on $K$.  As $K$ meets every connected component of $H$ we have $H = K H^0$ and so it suffices to show $\sigma|_{H^0}(g) = (g^*)^{-1}$. 

Let $\theta(g) = (g^*)^{-1}$. The Lie group $ H^0$ is generated by elements $g$ in the image of the Lie algebra $\Lie H^0  =  \Lie K \oplus i \Lie K$ \cite[Lemma 3.4]{Adams_2018}. 
For $X \in \Lie K$, $\diff \sigma (X) = X$ by definition and $\diff \sigma (iX) = -iX$ as $\sigma$ is antiholomorphic. Also
$\diff \theta (X) = -X^* = X$ as $K \subset U(n)$ and $\diff \theta (iX) = -i X$. Hence $\sigma = \theta$.
\end{proof}
\qed

\begin{proposition} \label{prop: Zariski}
    Let $L \subset H$ be a $\sigma$-stable  Zariski-closed subgroup, and $\frak{l} = \Lie L$. Then
    \begin{enumerate}
    \item $(L \cap K) \times (\frak{l} \cap \frak{p}) \to L$ is a  diffeomorphism, 
        \item $\sigma$ restricts to a compact real form on L, and %$L \cap K = L^\sigma$ is a maximal compact subgroup of L meeting every connected component.
        \item $\sigma$ descends to the identity on $\pi_0(L)$.
    \end{enumerate}
\end{proposition}
\begin{proof}
The second claim is \cite[Lemma 3.10]{Adams_2018} and their proof goes via a sketch of the first claim. We fill in the details.

By Lemma \ref{lemma: Mostow} the map is injective and a diffeomorphism onto its image.
We show surjectivity. %By \cite[Lemma 3.10]{Adams_2018} L is reductive and $\sigma$ restricts to a compact real form on L.
Embed $H \subset \GL_n(\C)$ and $K \subset U(n)$ so $\sigma(g) = (g^*)^{-1}$. 
Let $g \in L$. Then $\sigma(g) \in L$ hence $p = g^* g \in L$. 
 This is a positive definite hermitian matrix so the spectral theorem for $\GL_n(\C)$ gives $p = u d u^{-1}$ with $u \in U(n)$ and $d = \diag({r_1}, \dots , {r_n})$ where $r_i \in \Re_{>0}$, and there is a well-defined  $p^{\lambda} = u d^\lambda u^{-1}$ for each $\lambda \in \Re$ compatible with the $\Z$-action from the group structure. 
 
 We show $p^{\lambda} \in L$ for all $\lambda \in \Re$.
%The multiplicative group $\la p \ra$ lies inside a torus $T \cong \mathbb{G}_m^n$ and hence so does its Zariski closure $Z = \overline{\la p \ra}$. 
% It suffices to show $p^{1/2} \in Z$. Let $f \in I(Z)$. Then $f($
 The coordinates of $p$ and $p^\lambda$ are
\[
(p)_{i,j} = \sum_k u_{ik}  \overline{u_{jk}} r_k \qquad (p^\lambda)_{ij} = \sum_k u_{ik}  \overline{u_{jk}} r_k^\lambda.
\]
%and raising $p$ to a real power $\lambda$ multiplies each $r_k$ by $\lambda$.
Let $f \in I(L) \subset \mathcal{O}[\GL_n] =  \C[x_{11} , \dots , x_{nn}, \det^{-1}]$ where the $x_{ij}$ are coordinate projections. Clearing denominators gives $f  \in \C[x_{11} , \dots , x_{nn}]$. Then 
for any $\lambda \in \Re$, 
\[
f(p^\lambda) =  \sum_l c_{l} z_l^\lambda.
\]
where the $z_l \in \Re_{>0}$ are products of powers of $r_k$ grouped together so the $z_l$ are distinct.
 All integer powers of $p$ are in L so this is a system of linear equations corresponding to a nonsingular Vandermonde matrix. Hence all $c_l$ are zero so $f(p^\lambda)=0$ for all $\lambda \in \Re$.

 Let $D =\Ad_u( \diag (\log r_1, \dots, \log r_n) )$. Then $ \exp (\lambda D) = p^\lambda \in L$ so $D \in \frak{l}$ and $\diff \sigma( D) = -  D $ so $ D \in %\frak{l}  \cap i \Lie U(n) = 
 \frak{l} \cap \frak{p}$. So $p^{1/2} = \exp \frac{1}{2} D$ and $g = g p^{-1/2} p^{1/2}$ with %$\sigma(g p^{-1/2}) = \sigma(g) \sigma(p^{-1/2})$ and
 \[
 (g p^{-1/2})^* = (p^{-1/2})^* g^* = p^{-1/2} g^* = (g p^{-1/2})^{-1}
% \sigma(p^{-1/2}) = \sigma (u d^{-1/2} u^{-1}) = u d^{1/2} u^{-1} = p^{1/2}
 \]
 so $g p^{-1/2} \in L \cap K$ and $g$ factors as $g p^{-1/2} p^{1/2}$.

 For the third claim, let $C$ be a connected component of L. Then by the second claim  $L^\sigma $ meets  $C$ so there is some $c \in C \cap L^\sigma$ such that $C = c L^0$ where $L^0$ is the identity component. As $\sigma|_L$ is an antiholomorphic involution it is a homeomorphism so $\sigma(L^0) = L^0$. Hence $\sigma(C) = \sigma (c L^0) = C$ so $\sigma$ acts trivially on $\pi_0(L)$.
\end{proof}
\qed

Fix a pinning $\cP = (B, T, \{X_\alpha \colon \alpha \in \Delta \}) $ on  the connected reductive group $H^\circ$. The \emph{compact real form associated to the pinning} is  the antiholomorphic automorphism acting on $T$ by $\sigma(\lambda(z)) = \lambda(\overline{z})^{-1}$ for $\lambda \in X_*(T) , z \in \C^\times$ and satisfying 
\begin{equation} \label{eq: cpct real form def}
   \diff\sigma(X_\alpha) = - X_{- \alpha}
\end{equation} 
where $X_{-\alpha}$ is the $-\alpha$ weight vector satisfying $\alpha([X_\alpha , X_{-\alpha}])= 2$. 

\iffalse
\begin{lemma} \label{lemma: sigma on sc and ad}
    Let $p \colon H_\scon \to H^\circ$ be the simply-connected cover of the derived group of $H^\circ$ with  induced pinning $\cP_\scon$ and associated compact real form $\sigma_\scon$. Then $p \circ \sigma_\scon = \sigma \circ p$. Similarly for the adjoint group $q \colon H^\circ \to H_\ad$.
\end{lemma}
\begin{proof}
    View $p \circ \sigma_\scon$ and $\sigma \circ p$ as smooth morphisms of real Lie groups. Their differentials agree and $H_\scon$ is a connected so they are equal. 
    
    As $\sigma$ is an automorphism it preserves $Z(H^\circ)$ so descends along $q$ and the same argument applies.
\end{proof}
\qed

We will therefore simply write $\sigma$ for the compact real form on $H_\scon$, $H^\circ$, and $H_\ad$.

\fi

\begin{lemma} \label{lemma: isogenous pinnings commute}
%Fix a based root datum with base $\Delta$. 
Let $p \colon H_1^\circ \to H_2^\circ$ be an isogeny of pinned connected reductive groups  %with pinnings $\cP_1 = (B_1, T_1, \{X_{1,\alpha} \colon \alpha \in \Delta_1 \}) $  and $\cP_2 $ similarly. 
which preserves the pinnings.
Let $\sigma_1$ and $\sigma_2$ be the associated compact real forms. %Let $\Gamma$ be a finite group acting on both by pinned automorphisms.
 Then $\sigma_2 \circ p = p \circ \sigma_1$.
\end{lemma}
\begin{proof}
   View $p \circ \sigma_1$ and $\sigma_2 \circ p$ as smooth morphisms of real Lie groups. Their differentials agree and $H_1^\circ$ is connected so they agree.
\end{proof}

\begin{lemma} \label{lemma: bounded} 
    Let $H^\circ$ be a connected reductive complex group with pinning $\cP = (B, T, \{X_\alpha \colon \alpha \in \Delta \}) $ and $\Gamma$ a finite group acting on $H^\circ$ by pinned automorphisms. Let $\sigma$ be the compact real form    associated to $\cP$. Then $\sigma$ extends canonically to a compact real form  on $H^\circ \rtimes \Gamma$ with fixed points
    \[
    (H^\circ \rtimes \Gamma)^\sigma = (H^\circ)^{\sigma} \rtimes \Gamma.
    \]
    Furthermore every compact subgroup of $H^\circ \rtimes \Gamma$ is conjugate by an element of $H^\circ$ into $(H^\circ \rtimes \Gamma)^\sigma$.
\end{lemma}
\begin{proof}
    %Recall ${}^LG$ comes with a pinning $\mathcal{P} = (T, (e_\alpha))$ on $G^\vee$ such that $\Gamma_{E/F}$ acts by pinned automorphisms. 
     By construction compact real form  commutes with pinned automorphisms so extends to $\sigma(h, \gamma) = (\sigma(h), \gamma)$.
    %First we show  $-w_0$ is central in $\Aut(H^\circ, \cP)$.
    %Let $\R$ be the root datum of $(H^\circ , T)$. Its automorphism group splits as $\Aut \R = W(H^\circ , T) \rtimes \Aut(H^\circ , \cP)$.
   % Let $\gamma \in \Aut(H^\circ , \cP)$. 
%Then $- w_0 = (-1) w_0$ with $-1 \in Z(\Aut \R)$  so $\gamma (-w_0) \gamma^{-1} = - \gamma w_0 \gamma^{-1}$. By normality $\gamma w_0 \gamma^{-1} \in W(H^\circ , T)$ and as $\gamma$ is a pinned automorphism it acts by a permutation on the set of simple roots $\Delta$. Hence $\gamma w_0 \gamma^{-1} \Delta = - \Delta$  and so by uniqueness of the long element this is $\gamma w_0 \gamma^{-1} = w_0$. Hence $\gamma (-w_0) \gamma^{-1} = - w_0 $ and so $\sigma_\cP$ lifts to  an antiholomorphic map on $H^\circ \rtimes \Gamma$ by $\sigma(h, \gamma) = (\sigma_\mathcal{P}(h), \gamma)$. % as   $(H^\circ \rtimes \Gamma)^\sigma$ is a maximal compact subgroup meeting every component of $H^\circ \rtimes \Gamma$.
   The final claim follows from \cite[Theorem 3.1]{Mostow} as $\Gamma$ is finite and $H^\circ$ is the connected component of the identity in $H^\circ \rtimes \Gamma$.
\end{proof}
\qed

\begin{lemma} \label{lemma: opp parab sigma}
    Let $\sigma$ be the compact real form associated to the pinning $\cP$ on $H^\circ$. For every
parabolic  $P_I\supset B$ with Levi factor $M_I\supset T$, \[
\sigma(P_I)=P_I^\op \text{ and }
\sigma(M_I)=M_I.\]
\end{lemma}
\begin{proof}
As $\sigma(P_I)$ is a closed connected subgroup it suffices to verify $\diff \sigma(\Lie P_I) = \Lie P_I^\op$ and $\diff \sigma(\Lie M_I)=\Lie M_I$. This follows from the definition of the subgroups and of $\sigma$. 
\end{proof}
\qed

\subsection{The L-group}
Throughout this subsection $\bG$ is a quasisplit reductive $F$-group, so $I_0 = \varnothing$. %, so $\bP_0 = \bB$, $I_0 = \varnothing$, and $\bM_0 = \bT$
The \emph{dual group of} $\bG$ is  $G^\vee = \bG^\vee (\C)$,  the split connected reductive complex group with torus $T^\vee$ and Borel $B^\vee$ on the dual based root datum of $\bG_E , \bT, \bB$:
\begin{align*}
\R^\vee &= \{ X_*(\bT), \Sigma(\bT , \bG)^\vee, X^*(\bT) , \Sigma(\bT , \bG) , \Delta(\bT , \bB)^\vee \} \\
&= \{ X^*(T^\vee) , \Sigma(T^\vee , G^\vee) , X_*(T^\vee) , \Sigma(T^\vee , G^\vee)^\vee , \Delta(T^\vee , B^\vee)  \}     
\end{align*}
with fixed pinning $\cP = (B^\vee, T^\vee, \{X_{\alpha^\vee} \colon \alpha^\vee \in \Delta(T^\vee , B^\vee) \}) $. This has an associated compact real form $\sigma$ and also determines an isomorphism $\Aut \R^\vee \cong \Aut (G^\vee, \cP)$.  Hence
\[
\Gamma_{E/F} \to \Aut \R \cong \Aut \R^\vee \cong \Aut (G^\vee, \cP) %\subset \Aut G^\vee
\]
gives an action $\mu^\vee \colon \Gamma_{E/F} \to \Aut G^\vee$ by pinned automorphisms. 
All Levis and parabolics of $\Gv$ shall be denoted with the superscript $\vee$.

%\begin{lemma}[{\cite[]{SilZink}}] \label{lemma: relative W}
%    The relative Weyl group can be written as
%    \begin{equation} \label{eq: rational Weyl group rep}
%  W(\bG , \bA_0) \cong  N_{W(\bG , \bT)}(W_{I_0})^{\mu(\Gamma_{E/F})} / W_{I_0}^{\mu(\Gamma_{E/F})} \cong N_{W(\Gv , T^\vee)}(W_{I_0^\vee})^{\mu^\vee(\Gamma_{E/F})} / W_{I_0^\vee}^{\mu^\vee(\Gamma_{E/F})}.
 %   \end{equation}
%\end{lemma}

\begin{lemma}[{\cite[2.2.3 Corollary, 2.4.2 Proposition]{SilZink}}] \label{lemma: Weyl group iso}
The map $w \mapsto \hat w={}^tw^{-1}$ is a $\mu$--$\mu^\vee$-equivariant isomorphism
$W(\bG_E,\bT) \to W(G^\vee,T^\vee)$ mapping $s_\alpha \mapsto s_{\alpha^\vee}$, and
\[
W(\bG,\bA_0) = W(\bG_E,\bT)^{\mu(\Gamma_{E/F})} \cong W(G^\vee,T^\vee)^{\mu^\vee(\Gamma_{E/F})}.
\]
  %  There is a $\widetilde \mu(\Gamma_{E/F})$--$\mu^\vee (\Gamma_{E/F})$ equivariant isomorphism
%    \[
 %   W(\bG , \bT ) = \bN_{\bG}(\bT) / \bT \cong N_{\Gv}(T^\vee) / %T^\vee = W(\Gv , T^\vee)
 %   \]
  %  given by $(w \in \Aut X^*(\bT)) \mapsto (\hat w = {}^\tr w^{-1}  \in \Aut X_*(\bT) = \Aut X^*(T^\vee))$. On simple reflections write $s_\alpha \mapsto s_{\alpha^\vee}$.
\end{lemma}

The canonical bijection $\Delta(\bT , \bB) \to  \Delta(T^\vee , B^\vee)$,  $ \alpha \mapsto \alpha^\vee$
gives a bijection  \[W(\bG_E,\bT) \supset W_I \leftrightarrow   W_{I^\vee} \subset W(\Gv , T^\vee)\]
and hence a bijection between absolutely standard parabolics of $\bG_E$ and the standard parabolics of $\Gv$. Similarly for Levis.

For $\Theta \subset \Delta_0$ the composite map $\Theta \mapsto \widetilde \Theta \mapsto \widetilde{\Theta}^\vee$  gives 
an injection   $\bP_\Theta \mapsto P_{\widetilde \Theta^\vee}^\vee$ from  standard $F$-parabolics in $\bG$ to  standard parabolics in $\Gv$,  and similarly for Levis $\bM_\Theta \mapsto M_{\widetilde \Theta^\vee}^\vee$. % \cite[(5),(6)]{SilZink}.
%In particular the absolutely standard Levi $\bM_\Theta$ in $\bG$ will correspond to the absolutely standard Levi $M_{\Theta^\vee}$ in $G^\vee$. 
Furthermore 
\[
M_{\widetilde \Theta^\vee}^{\vee} = (\bM_{\Theta})^\vee(\C) = M_\Theta^\vee,
\]
that is, the complex group $M_{\widetilde \Theta^\vee}^{\vee} $ with torus $T^\vee$ and Borel $M_{\widetilde \Theta^\vee}^{\vee} \cap B^\vee$  is the dual group to  $\bM_\Theta$ on the root datum of $(\bM_\Theta)_{E} = \bM_{\widetilde \Theta}, \bT,\bB \cap  \bM_{\widetilde \Theta}$ \cite[2.3]{SilZink}.
We therefore also define 
\[
P_\Theta^\vee = P_{\widetilde \Theta^\vee}^\vee.
\]

\begin{corollary}[{\cite[2.3.5 Corollary]{SilZink}}]
    The  standard parabolic $ P^\vee_{I^\vee} \subset \Gv$ corresponds to a standard $F$-group $ \bP_\Theta \subset \bG$ if and only if it is $\mu^\vee (\Gamma_{E/F})$-stable. % and $I_0 \subset I$.
\end{corollary}

 %      The action of $\sigma_\cP$ on $T^\vee$ is $s_c s_h \mapsto w_0(s_c s_h^{-1})$. %HERE HERE HERE
 %      The claim now follows for $A_{\Theta^\vee} \subset T$, and hence for $M_{\Theta^\vee}$. 
       %SHOW sigma(B) = B hence preserves abs standard parabolics.
 %      Now as $\sigma_\cP$ is an algebraic automorphism it follows that $\sigma_\cP(P_{\Theta^\vee})$ is a parabolic admitting the Levi $M_{(\Theta^*)^\vee} $ is also a parabolic with Levi components
 %      There is a unique absolutely standard parabolic with Levi $M_{\Theta^\vee}$ is $P_{\Theta^\vee}$, and it is clear that $\sigma_\cP(P_{\Theta^\vee})$ 
 %   \end{proof}

The \emph{L-group} ${}^LG$ of $\bG$ is defined relative to the action $\mu^\vee \colon \Gamma_{E/F} \to \Aut G^\vee$
\[
{}^LG = G^\vee \rtimes  \Gamma_{E/F} . 
\]
This is a complex reductive group with identity component  $G^\vee$, finite component group $\Gamma_{E/F}$, and Lemma \ref{lemma: bounded} extends the compact real form $\sigma$ to $\LG$. 

For a standard Levi $M_\Theta$, the pinning on $\Gv$ restricts to the dual group $M_\Theta^\vee$ and this is $\mu^\vee (\Gamma_{E/F})$-stable so restricting the action gives the L-group of $\bM_\Theta$
\[
{}^LM_\Theta = M_{\Theta}^{\vee} \rtimes \Gamma_{E/F}
\]
recovering $\LG$ when $\Theta = \Delta_0$. 
Write  $i_\Theta \colon {}^LM_\Theta \to \LG$ for the inclusion.

\begin{lemma} \label{lemma: commute with iota}
The compact real form $\sigma$ on $\LG$ restricts to the compact real form on ${}^LM_\Theta$ associated to the restriction of the pinning $\cP$,  and commutes with $i_\Theta$.
\end{lemma}
\begin{proof}
Every standard Levi in $\Gv$ has the form $M_\Theta^\vee = Z_{\Gv}(A_{\widetilde{\Theta}^\vee}^\vee)$ for some $A_{\widetilde{\Theta}^\vee}^\vee \subset T^\vee$.
From the definition of $\sigma$ on $T^\vee$ it preserves  kernels of characters hence preserves $A_{\widetilde{\Theta}^\vee}^\vee $. So  $M_\Theta^\vee$ is $\sigma$-stable so $\sigma$ restricts to a compact real form on $M_\Theta^\vee$ by Proposition \ref{prop: Zariski}. This commutes with pinned automorphisms so extends to ${}^LM_\Theta$ by acting trivially on $\Gamma_{E/F}$, hence commutes with the inclusion. 
\end{proof}
\qed

%\begin{lemma}   \label{lemma: sigma parabolic}
%The compact real form sends absolutely standard parabolics in $\Gv$ to their opposites. % and the unique absolutely standard parabolic conjugate to $\sigma (P_I^\vee)$ is  $P_{-w_0^\abs  I}^\vee$ where $n_0 \in N_{\Gv}(T^\vee)$ is a lift of the long element $w_0^\abs \in W(\Gv , T^\vee)$.  
%    \end{lemma}
 %   \begin{proof}
%As $\sigma$ is a antiholomorphic involution it is a homeomorphism hence sends parabolics to parabolics and by considering root subgroups it follows that  $\sigma(P_I^\vee) = {P_I^\vee}^\op  \supset {B^\vee}^\op $ and $\sigma(M_I^\vee) = M_I^\vee$. %By Lemma~\ref{lemma: action on tori} conjugation by $n_0$ will then give the absolutely standard parabolic associated to $-w_0^\abs I$.
%The compact real form is a pinned automorphism so $\sigma_\cP$ preserves $B^\vee$ hence $\sigma_\cP(P_{\Theta}^{\vee})$ is an absolutely standard parabolic in $\Gv$ and hence uniquely determined by its %Levi factor $\sigma_\cP(M_\Theta^\vee)$ and 
%unipotent radical $\sigma_\cP ( N_\Theta^\vee)$ where $N_\Theta^\vee$ is generated by root subgroups $U_\alpha$ for $\alpha \in \Sigma(T^\vee , B^\vee)^h \backslash  \Z \Theta$. As $\sigma_\cP$ acts by $-w_0$ on root subgroups it follows that $\sigma_\cP ( N_\Theta^\vee) = N_{\Theta^*}^\vee$. Hence $P_{\Theta}^{\vee} \to P_{\Theta^*}^{\vee}$ and the other claims follow.
 %   \end{proof}
 %   \qed

    \emph{Parabolic subgroups in}  ${}^LG$ are the closed subgroups ${}^L{P}$ such that the restriction of the projection ${}^LG = G^\vee \rtimes  \Gamma_{E/F} \to \Gamma_{E/F}$  to ${}^L{P}$ is surjective and ${}^L{P} \cap G^\vee$ is a parabolic in $G^\vee$. The Borel $B^\vee$ is $\Gamma_{E/F}$-stable hence determines a parabolic ${}^LB = B^\vee \rtimes \Gamma_{E/F}$ in $\LG$. 
    A parabolic subgroup in $\LG$ is \emph{standard} if it contains ${}^LB$. % and \emph{relevant} if it contains ${}^LM_0 $. (If $\bG$ is quasisplit then all standard parabolics in $\LG$ are relevant.)
    Every parabolic in $\LG$ is $\Gv$-conjugate to a unique standard parabolic. Every standard parabolic has a unique \emph{standard} Levi factor containing ${}^LT = T^\vee \rtimes \Gamma_{E/F}$.
    From \cite[2.5.4 Proposition]{SilZink} %$\Gamma_{E/F}$-stable 
    subsets %I_0 \subset \Theta \subset \Delta(\bT, \bB)$
    $\Theta \subset \Delta_0$ are in bijection with standard  parabolics  via
    \[
  \Theta  \mapsto  {}^LP_\Theta = P^\vee_{\Theta} \rtimes \Gamma_{E/F} 
    \]
and  the standard Levi of  ${}^LP_\Theta$ is ${}^LM_\Theta$. %This satisfies ${}^LM_\Theta \supset {}^LM_0$ and we call these \emph{relevant standard} Levis.
By Lemma \ref{lemma: opp parab sigma} 
\[
\sigma({}^LP_\Theta) = (P_\Theta^\vee)^\op \rtimes \Gamma_{E/F}.
\]

\begin{lemma}[{\cite[4.3 Corollary]{SilZink}}] \label{lemma: SilZink afr to hyp}
  Let $\bM \subset \bG$ be a %semistandard 
  standard Levi.  There is an identification $X_*(Z({}^LM)^0) = X^*(\bM)$ and hence
  \[
  \afr_\bM^*  \cong  X^*(\bM) \otimes \Re_{>0} \cong Z({}^LM)^0_\hyp , \qquad \alpha \otimes r \mapsto \alpha \otimes q^r \mapsto \alpha(q^r)
  \]
  where $q$ is the cardinality of the residue field of $F$ and $Z({}^LM)^0_\hyp$ is the image of the evaluation map.  Write 
\begin{equation} \label{eq: twist param}
    \afr_\bM^* \to Z({}^LM)^0_\hyp, \qquad \nu \mapsto z(\nu)
\end{equation}
for the composition. 
This is compatible with the commuting diagram
\[
\begin{tikzcd}
     \afr_\bM^* \arrow[d, "{\Res{{M_0}}{{M}}}"'] \arrow[r] & Z({}^LM)^0_\hyp  \arrow[d] \\
     \afr_{\bM_0}^* \arrow[r]&  Z({}^LM_0)^0_\hyp
\end{tikzcd}
\]
%where the left arrow estriction along $\bM \supset \bM_0$  gives an inclusion $\Res{{M_0}}{{M}} \colon \afr_\bM^* \subset  \afr_{\bM_0}^* $, and there is also an inclusion $Z({}^LM)^0_\hyp \subset Z({}^LM_0)^0_\hyp$
where the bottom arrow  is $W(\bG, \bA_0)   \cong W(G^\vee,T^\vee)^{\mu^\vee(\Gamma_{E/F})}$-equivariant.
\end{lemma}

\begin{lemma} \label{lemma: sigma on afr}
    Let $\bM$ be a standard Levi. The compact real form acts on $Z({}^LM)^0_\hyp$ by
    \[
    \sigma(z(\nu)) = z(-\nu).
    \]
\end{lemma}
\begin{proof}
  As $Z({}^LM)^0 \subset T^\vee$,  we can identify $X_*(Z({}^LM)^0) \otimes \Re_{>0} \subset X_*(T^\vee) \otimes \Re_{>0}$. The result now follows from the definition of $\sigma$.
\end{proof}
\qed

\section{Langlands classifications}
\subsection{Representations}
In this subsection $\bG$ is an arbitrary connected reductive $F$-group.
Write $\Pi(\bG)$ for the set of isomorphism classes of smooth complex irreducible representations of $\bG(F)$, and $\Pi_\temp(\bG)$ for the subset of tempered representation.

\begin{lemma} \label{lemma: W(Theta) action trivial}
    The action of $W(\bM_\Theta, \bA_0)$ on $\afr_{\bM_\Theta}^*$ is trivial.
\end{lemma}
\begin{proof}
% Restriction is an isomorphism $X^*(\bM_\Theta) \cong X^*(\bA_\Theta)$  and that 
The Weyl group action is the adjoint action of $ \bN_{\bM_\Theta}(\bA_0)(F) \subset \bM_\Theta(F)$, hence is trivial on characters of $\bM_\Theta$.
\end{proof}
\qed

 \begin{lemma} \label{lemma: action on tori}
      Let $n \in N_\bG(\bA_0) (F)$ be a lift of $w \in W(\bG, \bA_0)$. Then $n \bA_\Theta n^{-1} = \bA_{w\Theta}$ and $n\bU_\alpha n^{-1} = \bU_{w \alpha}$ for $\alpha \in \Sigma_0$.
 \end{lemma}
\begin{proof}
From $n a n^{-1} = w(a)$ it follows  $n \left( \bigcap_{\alpha \in \Theta} \ker \alpha \right) n^{-1} = \bigcap_{\alpha \in w\Theta} \ker \alpha $, and this is a homoemorphism %\marginpar{Not sure about this} 
    %Conjugation by an element  of $\bG(F)$ is an isomorphism of $F$-group schemes so restricts to an isomorphism of the reduced identity components.
    so preserves identity components.
    
   For the second claim it suffices to check each root subgroup separately. The root subgroup $ \bU_\alpha $ is uniquely determined by being unipotent, normalised by $\bA_0$, and having Lie algebra $(\Lie \bG)_\alpha$ \cite[25.19]{Milne_2017}. Conjugation by $n \in N_\bG(\bA_0)(F)$ preserves unipotence and the normalisation property. Let $X \in  \Lie \bU_\alpha$ so $\Ad(n)X \in \Ad(n) \Lie \bU_\alpha = \Lie n\bU_\alpha n^{-1}$ and $\Ad(a) \Ad(n) X = \alpha(n^{-1} a n) \Ad(n)  X$ so  $  \Lie n \bU_\alpha n^{-1} \subset (\Lie \bG)_{w (\alpha)} $ so by uniqueness $n \bU_\alpha n^{-1} \subset \bU_{w\alpha}$. The same argument on $n^{-1}\bU_{w \alpha}n$ gives equality. 
\end{proof} 
\qed

 \begin{lemma} \label{lemma: opposite parabolic} 
     Let $n \in  N_\bG(\bA_0)(F) $ be a lift of $w_0 w_\Theta$. Then 
 $n \bP_\Theta^\op n^{-1} = \bP_{\Theta^*}$ and $n \bM_\Theta n^{-1} = \bM_{\Theta^*}$. In particular the unique standard parabolic conjugate to $\bP_\Theta^\op$ is $\bP_{\Theta^*}$ with standard Levi $\bM_{\Theta^*}$.
 \end{lemma}
 \begin{proof}
The conjugate $n \bP_\Theta^\op n^{-1}$ is a parabolic in $\bG$ admitting Levi decomposition $n \bP_\Theta^\op n^{-1} = n \bM_\Theta n^{-1} n \bN_\Theta^\op n^{-1} $.
%Let $a \in A_{\Theta^*} = (\bigcap_{\alpha \in \Theta} \ker w_0 w_\Theta (\alpha))^0_{\textrm{red}}  $ and $g \in M_\Theta  = C_G(A_\Theta) $. % $\alpha \in \Theta$.
%The action of  $W(G, A_0)$ on $A_0$ is by definition the conjugation action of $N_G(A_0)$, hence 
Using Lemma \ref{lemma: action on tori}, $n \bM_\Theta n^{-1} = n Z_\bG(\bA_\Theta)n^{-1} = Z_\bG(n \bA_{ \Theta} n^{-1}) = \bM_{\Theta^*}$.
The same lemma shows the unipotent radical $n \bN_\Theta^\op n^{-1}$ is generated by the subgroups $ \bU_{-w_0 w_\Theta \alpha} $ for $\alpha \in \Sigma_0^+ \backslash  \Z \Theta$. As $w_\Theta$ restricts to an involution on $\Z \Theta$ with length $| \Sigma_0^+ \cap \Z \Theta |$ it follows that $w_\Theta \alpha \in \Sigma_0^+ \backslash \Z \Theta$. Similarly $-w_0$ is an involution preserving $\Sigma_0^+$ and interchanging $\Theta$ with $\Theta^*$ so $-w_0w_\Theta  \alpha \in \Sigma_0^+ \backslash  \Z \Theta^*$ hence $n \bN_\Theta^\op n^{-1} = \bN_{\Theta^*}$. 
 \end{proof}
\qed

\begin{lemma} \label{lemma: w0 on afr+}
    Let $n \in  N_\bG(\bA_0)(F) $ be a lift of $w_0 w_\Theta$ and $\mu \in \afr_{\bM_\Theta}^{*}$. Then the conjugation action of $n$ induces an isomorphism
    \[
    \afr_{\bM_\Theta}^{*} \to \afr_{\bM_{\Theta^*}}^{*}, \qquad \nu \mapsto n \cdot \nu = w_0\nu
    \]
    and furthermore $ \afr_{\Theta^*}^{*+}  = -w_0(\afr_{\Theta}^{*+}).$
  %  \[
  %  \afr_\Theta^{*+} = w_0 w_\Theta(\afr_{\Theta^*}^{*+}) = -w_0(\afr_{\Theta^*}^{*+}).
 %   \]
\end{lemma}
\begin{proof}
    Using Lemma \ref{lemma: W(Theta) action trivial} gives $n \cdot \nu = w_0 w_\Theta \nu = w_0\nu$. For the second claim, if $\alpha \in \Delta_0 \backslash \Theta^*$ then $-w_0 \alpha \in \Delta_0 \backslash \Theta$ so if $\nu \in \afr_\Theta^{*+}$ then $\la \nu , -w_0 \alpha \ra > 0 $ hence $\la -w_0 \nu, \alpha \ra > 0$ so $-w_0 \nu \in \afr_{\Theta^*}^{*+}$.
\end{proof}
\qed

\begin{lemma}
    Let $\bP$ be an $F$-parabolic with $F$-Levi $\bM$. Then there is $g\in \bG(F)$ and a unique $\Theta \subset \Delta_0$ such that $g\bP g^{-1} = \bP_\Theta$ and $g\bM g^{-1} = \bM_\Theta$. Furthermore the positive cone
\[
\afr_\bP^{*+} = \{\nu \in \afr_\bM^* : g \cdot \nu \in \afr_{\Theta}^{*+}\}
\]
does not depend on $g$ and satisfies
$\afr_{\bP^\op}^{*+} = -\afr_\bP^{*+}$.
\end{lemma}
\begin{proof}
The first claim is \cite[Theorem 4.13c]{Borel1965}. If $g$ and $g'$ both have the property then $g'g^{-1}$ normalises $\bP_\Theta$ and
$\bM_\Theta$ so it lies in $\bM_\Theta$ and acts trivially on $\afr_{\bM_\Theta}^*$, so the set $\afr_\bP^{*+}$ does not depend on the choice of $g$.

The final line of \cite[4.8]{Borel1965} states $g\bP^\op g^{-1}=\bP^\op_\Theta$. Let $n \in \bG(F)$ be a lift of $w_0 w_\Theta$. By Lemma~\ref{lemma: opposite parabolic},
$ng$ conjugates the pair $(\bP^\op,\bM)$ to $(\bP_{\Theta^*},\bM_{\Theta^*})$, so $\nu \in \afr_{\bP^\op}^{*+}$ if and
only if $ng \cdot \nu \in \afr_{\Theta^*}^{*+}$. By Lemmata \ref{lemma: W(Theta) action trivial} and \ref{lemma: w0 on afr+}, $n \cdot  \afr_{\Theta}^{*+} = w_0\afr_{\Theta}^{*+} = - \afr_{\Theta^*}^{*+}$,
so this is equivalent to
 $g\cdot\nu \in -\afr_{\Theta}^{*+}$, hence equivalent to $\nu \in -\afr_{\bP}^{*+}$.
\end{proof}
\qed

\begin{lemma} \label{f* positivity P}
   Any $F$-isomorphism $f \colon \bG \to \bG'$ induces an isomorphism
 \[
 f_* \colon \afr_{\bM}^* \to \afr_{f(\bM)}^*, \qquad \nu \mapsto \nu \circ f^{-1}
 \]
 satisfying $f_*(\afr_{\bP}^{*+}) = \afr_{f(\bP)}^{*+}$.
\end{lemma}

\begin{proof}
Fix  $\bA_0'$, $\bM_0' = Z_{\bG'}(\bA_0')$ and $\bP_0'$ in $\bG'$. It follows from \cite[Theorem 25.6c]{Milne_2017} and \cite[Theorem 4.13c]{Borel1965} that there exists $g \in \bG'(F)$ such that  $gf(\bP_0)g^{-1} = \bP_0'$ and $g f(\bA_0)g^{-1} = \bA_0'$. Conjugate parabolics have conjugate positive cones %$\afr_\bP^{*+}$ 
so we may suppose $f(\bP_0) = \bP_0'$ and $f(\bA_0) = \bA_0'$, hence also $f(\bM_0) = \bM_0'$. 

These subgroups determine the relative bases $\Delta_0$ and $\Delta_0'$
so $f$ induces an isomorphism of relative root systems carrying $\Delta_0$ to $\Delta'_0$. Standard parabolics are defined using the minimal $F$-Levi and the relative root subgroups,  so $f(\bP_\Theta)=\bP'_{f(\Theta)}$ hence $\nu \mapsto \nu \circ f^{-1}$ determines a map  $f_* \colon \afr_{\bM}^* \to \afr_{f(\bM)}^*$.
\end{proof}
\qed

\begin{definition}[{\cite[\S1.3]{SilZink}}]
    A \emph{standard triple} $(\Theta, \pi, \nu)$ consists of a subset $\Theta \subset \Delta_0$,
 an irreducible  tempered representation $\pi \in \Pi_\temp(\bM_\Theta)$ of the standard Levi $\bM_\Theta(F)$,
and a real parameter $\nu\in \afr_{\Theta}^{*+}$, where we identify $ \afr_{M_\Theta}^*  = X_\hyp(M_\Theta)$ using (\ref{eq: characters}).
The set of standard triples is $\ST$. % is taken modulo $(\Theta, \pi, \nu) = (\Theta, \pi', \nu')$ if  $\pi \otimes \nu \cong \pi' \otimes \nu'$ where we have 

For an $F$-parabolic $\bP$  with $F$-Levi $\bM$, a \emph{Langlands quadruple} is $(\bP, \bM, \pi, \nu)$ where $\pi \in \Pi_\temp(\bM)$ and $\nu \in \afr_\bP^{*+}$. 
\end{definition}

\begin{lemma}[{\cite{SilZink}, see also \cite{taibi}}] \label{lemma: langlands class reps}
For a Langlands quadruple $(\bP, \bM, \pi, \nu)$ the representation $\nind{\bP(F)}{\bG(F)}(\pi \otimes \nu)$ has a unique irreducible quotient $J(\bP, \bM, \pi, \nu)$. This is isomorphic to the unique simple subrepresentation of $\nind{\bP^\op(F)}{\bG(F)} (\pi \otimes \nu) $.
   For $(\bP_\Theta, \bM_\Theta, \pi, \nu)$ we write $J(\Theta, \pi, \nu)$, %  $\nind{\bP_\Theta(F)}{\bG(F)} (\pi \otimes \nu)  $ has a unique irreducible quotient  and %Every irreducible representation of $G$ has this form % for a unique standard  $P$. 
    % and if $J(P, \pi, \nu) \cong J(P', \pi', \nu')$ then $P = P$ and $\pi \otimes \nu \cong \pi' \otimes \nu'$. 
and this determines a bijection
    \[
    \mathsf{ST}\to \Pi(\bG).
    \]
     %Furthermore  $J(\Theta, \pi, \nu)$ is isomorphic to the unique simple submodule of $\nind{\bP_\Theta^\op(F)}{\bG(F)} (\pi \otimes \nu) $.
\end{lemma}

\begin{lemma}
    Suppose $g \bP g^{-1} = \bP_\Theta$ and   $g\bM g^{-1} = \bM_\Theta$ for some $g \in \bG(F)$. Then $(\Theta, {}^g \pi, g \cdot \nu) \in \ST$ and
    \[
    J(\bP, \bM, \pi, \nu) = J(\Theta, {}^g \pi, g \cdot \nu)
    \]
    where ${}^g \pi = \pi \circ \Ad(g)^{-1}$ and $g \cdot \nu = \nu \circ \Ad(g)^{-1}$.
\end{lemma}
\begin{proof}
By definition if $\nu \in \afr_\bP^{*+}$ then $g \cdot \nu \in \afr_\Theta^{*+}$, so $(\Theta, {}^g \pi, g \cdot \nu) \in \ST$.
    Conjugation by $g \in \bG(F)$ gives an isomorphism
   $ \nind{\bP(F)}{\bG(F)}(\pi \otimes \nu) \to \nind{\bP_\Theta(F)}{\bG(F)}({}^g \pi \otimes g \cdot \nu)$. 
\end{proof}
\qed

\begin{lemma}
    Let $f \colon \bG \to \bG'$ be an $F$-isomorphism. Then
    \[
    J(\bP, \bM, \pi, \nu) \circ f^{-1} = J(f(\bP), f(\bM), \pi \circ f^{-1}, \nu \circ f^{-1}).
    \]
\end{lemma}
\begin{proof}
As $f$ is an $F$-isomorphism, $\pi \circ f^{-1} \in \Pi_\temp(f(\bM))$, and by Lemma \ref{f* positivity P}  $\nu \circ f^{-1} \in \afr_{f(\bP)}^{*+}$. Hence  $(f(\bP), f(\bM), \pi \circ f^{-1}, \nu \circ f^{-1})$   is a Langlands quadruple so the induced representation has a unique irreducible quotient, and it is clear that 
\[
\nind{\bP(F)}{\bG(F)}(\pi \otimes \nu) \circ f^{-1} = \nind{f(\bP)}{\bG'(F)}(\pi \circ f^{-1} \otimes \nu \circ f^{-1}).
\]
\end{proof}
\qed

A representation  is hermitian if it admits an invariant nondegenerate sesquilinear form. For an irreducible representation $\pi$ this is equivalent to an isomorphism $\pi \to \pi^h$ where $\pi^h$ is the space of smooth conjugate-linear maps $\pi \to \C$ with action 
\[
(\pi^h(g)(f))(v) = f(\pi(g^{-1})(v))  \qquad g \in G, f \in \pi^h, v \in \pi.
\]%If the form is positive definite then the representation is unitary. The classification of unitary representations of an arbitrary group is an open problem in general.

The following is presumably well-known  although a reference in the literature appears absent for $p$-adic groups. The analogous result for affine Hecke algebras can be deduced from \cite{opdamsolHermitian}.

\begin{proposition} \label{prop: + of simple}

The hermitian dual of a simple module $J(\Theta, \pi, \nu)$ is 
\[
J(\Theta, \pi, \nu)^h  = J(\Theta^* , {}^{n}\pi , - w_0  \nu)
\]
where $n \in N_\bG(\bA_0)(F) $ is a lift of $w_0 w_\Theta$ and the isomorphism class of ${}^{n}\pi = \pi \circ \Ad(n^{-1})$ is independent of the choice of $n$. 
\end{proposition}
\begin{proof}
The hermitian dual functor $\pi \mapsto \pi^h$ is exact contravariant and commutes with parabolic induction. Tempered representations are hermitian (indeed they are unitary) so $\pi \mapsto \pi^h$ is the identity on $\Pi_\temp(\bM_\Theta)$. Hence %$(\nind{P}{G}(\pi \otimes \nu))^h =  \nind{P}{G}((\pi \otimes \nu)^h)$ and 
$J(\Theta, \pi, \nu)^h$ is the unique simple submodule of  $\nind{\bP_\Theta(F)}{\bG(F)}(\pi \otimes \nu)^h = \nind{\bP_\Theta(F)}{\bG(F)} (\pi \otimes {-\nu})$.

By Lemma \ref{lemma: opposite parabolic}, conjugation by $n $ maps $\bP_\Theta$ and $\bM_\Theta$ to $\bP_{\Theta^*}^\op$ and $\bM_{\Theta^*}$, and by  Lemma~\ref{lemma: w0 on afr+} $-n \cdot \nu = -w_0\nu \in \afr_{\Theta^*}^{*+}$.
Hence
\[
\nind{\bP_\Theta(F)}{\bG(F)} (\pi \otimes -\nu) %\cong \nind{n\bP_\Theta(F) n^{-1}}{\bG\textbf{}}({}^{n}\pi \otimes -w_0 w_\Theta \nu) = \nind{P_{\Theta^*}^\op}{G}({}^{n}\pi \otimes -w_0 w_\Theta \nu) 
= \nind{\bP_{\Theta^*}^\op(F)}{\bG(F)}({}^{n}\pi \otimes -w_0  \nu).
\]
This choice of $n$ is up to an element of $m \in Z_\bG (\bA_0)(F) = \bM_0(F) \subset \bM_\Theta(F)$ and ${}^{m}\pi \cong \pi$ so ${}^n\pi$ is independent of this choice. 
%Let $\beta \in \Delta_0 \backslash \Theta^*$. Then $-w_0 \beta \in \Delta_0 \backslash \Theta$ so $\la \nu , -w_0 \beta \ra > 0 $ hence $\la -w_0 \nu, \beta \ra > 0$ so $-w_0 \nu \in \afr_{\Theta^*}^{*+}$.
%It now follows from the Langlands classification that the unique simple submodule of $\nind{P_{\Theta^*}^\op}{G}({}^{n}\pi \otimes -w_0  \nu)$ is $J(\Theta^* , {}^{n}\pi , -w_0\nu) $.
\end{proof}
\qed

\subsection{L-parameters}
In this subsection $\bG$ is quasisplit.

The literature offers multiple definitions for the Weil-Deligne group suitable for a local Langlands correspondence for complex representations. In the second volume of the Corvallis proceedings \cite{Corvallis1979}  
 $W_F' = W_F \ltimes \C$ and
     $\WD =W_F \times \SL_2(\C)$ are proposed by Tate and Langlands respectively. The latter is also used by \cite{SilZink}. The group $L_F = W_F \times \SU_2(\Re)$ is used in \cite{Arthur, KalethaLL}. Each comes with a definition of L-parameter.  The equivalence between $W_F'$ and $\WD$ formulations is \cite[Proposition 2.2]{GrossReeder}, and $\WD$ and $L_F$ formulations is sketched in \cite[\S5.2]{taibi}. It shall be convenient for us to use the  $L_F$ formulation.

An L-\emph{parameter} $[\phi]$ is a $\Gv$-conjugacy class of continuous homomorphism $\phi \colon L_F \to {}^LG$  which is compatible with the projection maps $L_F \to W_F$ and $\LG \to \Gamma_{E/F}$, and has  semisimple image. % including commuting with the projections to $W_F$ in the source and target, hence $ \phi(\SU_2(\Re)) \subset G^\vee$. 
The set of L-parameters is $\Phi(\bG)$ and we  write $[\phi]_\Theta$ for elements of $\Phi(\bM_\Theta)$.
An L-parameter $[\phi]$ is 
 \emph{bounded} 
if the projection of $\im \phi$ to $G^\vee$ is bounded for any (equivalently all) $\phi \in [\phi]$.
%An L-\emph{homomorphism} $\phi$ is  homomorphism $\phi \colon L_F \to {}^LG$ which commutes with the projections to $W_F$ in the source and target, hence $ \phi(\SU_2(\Re)) \subset G^\vee$. We say $\phi$ is 
%\begin{enumerate}
    %\item \emph{continuous} if there is an open subgroup $U \subset I_F$ acting trivially on $G^\vee$ such that $\rho|_{W_F} (U) = (U,1)$,
%    \item an L-\emph{parameter} if it is continuous and satisfies a semisimplicity condition which we omit, and %\emph{admissible} if it is continuous and the image of $W_F$ consists of semisimple elements. 
%    \item \emph{bounded} (or \emph{tempered}) if it is an L-parameter and $\im \phi$ is contained in a compact subset of ${}^LG$.
%\end{enumerate}
    The set of bounded L-parameters is $\Phi_{\bdd}(\bG)$.

The following proposition shows that we can (and  will) choose  representatives for  bounded L-parameters $ [\phi_c] \in \Phi_{\bdd}(\bG)$ satisfying $\im \phi_c \subset (\LG)^\sigma$. %If the image of $\phi$ is contained in a Levi ${}^LM_\Theta$ and $\im \phi_c \in ({}^LM_\Theta)^\sigma$ then 
By Lemma \ref{lemma: commute with iota} $({}^LM_\Theta)^\sigma \subset (\LG)^\sigma$ so the inclusion $i_\Theta \colon {}^LM_\Theta \to \LG$ induces a map $\Phi(\bM_\Theta) \to \Phi(\bG)$ which restricts to $\Phi_\bdd(\bM_\Theta) \to \Phi_\bdd(\bG)$.

\begin{proposition} \label{prop: tempered params}
For $\phi \in [\phi] \in \Phi(G)$ let $\phi^\sigma = \sigma \circ \phi$. Then $[\phi]^\sigma = [\phi^\sigma] \in \Phi(\bG)$ is well-defined and furthermore $[\phi] \in \Phi_\bdd(\bG)$  if and only if there is some $\phi_c \in [\phi]$ satisfying $\im \phi_c \subset (\LG)^\sigma$, equivalently  $\phi_c = \phi_c^\sigma$ so $[\phi] = [\phi]^\sigma$. 
  %  Suppose the properties in \S\ref{sec: conjectures} are satisfied by an irreducible tempered representation $\pi \in \Irr G$ .  Then . If  $G$ is quasisplit and $\pi_{\phi, \rho}$ then in addition .
\end{proposition}
\begin{proof}
 As $\sigma(\Gv) \subset \Gv$, composition with $\sigma$ is well-defined on $\Gv$-conjugacy classes. The compact real form fixes $\Gamma_{E/F}$ so  $\sigma \circ \phi$ remains compatible with the projections, and $\sigma$ is an isomorphism so preserves semisimplicity. 
 
For the second claim, the closure of a bounded subgroup is compact hence lies inside some maximal compact subgroup. Apply  the final statement of Lemma \ref{lemma: bounded}.
\end{proof}
     \qed

     \begin{remark}
     As observed by \cite{AntorOkada}, 
         for L-parameters as maps $\phi \colon \SL_2(\C) \times W_F \to \LG$ the definition of $\phi^\sigma$ is the composite $\sigma \circ \phi \circ (\sigma_{\SL_2(\C)} \times \id)$ where $\sigma_{\SL_2(\C)}(A) = \overline{A^\tr}^{-1}$ is a compact real form on $\SL_2(\C)$. This preserves holomorphicity on $\SL_2(\C)$. 
     \end{remark}

Let $\phi = (\phi_1 , \phi_2) \colon \SU_2(\Re) \times W_F \to \LG$ and $z \in Z(\LG)^0$. The \emph{twist of $\phi$ by $z$}  is  $\phi_z \colon (A, \gamma) \mapsto \phi_1(A) \phi_2(\gamma) z^{d(\gamma)}$  where  $d\colon W_F \to W_F / I_F \cong \Z$ is a fixed choice of normalisation. %(\mathrm{Frob}^n) = n$
\begin{lemma} \label{lemma: twist is L parameter}
    Let $\phi \in [\phi] \in \Phi(G)$ and $z$ be as above. Then $[\phi]_z = [\phi_z] $  is a well-defined L-parameter. 
\end{lemma}
\begin{proof}
    Continuity follows from $d$ being locally constant. As $z \in Z(\LG)^0 = (Z(\Gv)^{\Gamma_{E/F}})^0$, the twisted map is still a homomorphism and compatible with the projections. Also $z$ is semisimple so the image of $W_F$ remains semisimple.
    As $z \in Z(\LG)^0$, twisting commutes with conjugation by $\Gv$.
\end{proof}
\qed

Identify $W(\bG, \bA_0) = W(\Gv, T^\vee)^{\mu^\vee(\Gamma_{E/F})}$ using Lemma \ref{lemma: Weyl group iso} .
\begin{lemma} \label{lemma: conj LM}
  %  Let $n \in N_G ( A_0)$ be a  lift of  $w_0 w_\Theta \in  W(\bG , \bA_0)$ as in Lemma \ref{lemma: opposite parabolic} so $n\bM_\Theta n^{-1} =M_{\Theta^*}$. Then  via equation (\ref{eq: rational Weyl group rep})
   % \[
   %  W(\bG , \bA_0) \cong N_{W(\Gv , T^\vee)}(W_{I_0^\vee})^{\mu^\vee(\Gamma_{E/F})} / W_{I_0^\vee}^{\mu^\vee(\Gamma_{E/F})}\]
    Let $n^\vee \in N_{\Gv}(T^\vee) $  be a lift of $w_0 w_\Theta \in W(\Gv, T^\vee)^{\mu^\vee(\Gamma_{E/F})}$. Then
    \[
    n^\vee {}^LM_\Theta {n^\vee}^{-1} = {}^LM_{\Theta^*} \quad \text{ and } \quad n^\vee z(\nu) {n^\vee}^{-1} = z(w_0 \nu)
    \]
    for $\nu \in \afr_{M_{\Theta}}^*$. 
    The map $[\phi]_\Theta \mapsto {}^{n^\vee}[\phi]_{\Theta} = [\Ad(n^\vee) \circ \phi]_{\Theta^*} $ is a well-defined   bijection $ \Phi(\bM_\Theta) \to \Phi(\bM_{\Theta^*})$ restricting to $\Phi_\bdd(\bM_\Theta) \to \Phi_\bdd(\bM_{\Theta^*})$ with inverse given by any lift of $w_0 w_{\Theta^*}$. 
   % Furthermore 
   % there exists a canonical $\Gamma_{E/F}$-stable choice of lift $n_\Theta^\vee \in N_\Gv(T^\vee)^{\mu^\vee(\Gamma_{E/F})}$ hence 
   % \begin{equation*} 
   %     \Ad(n_\Theta^\vee) \circ \mu^\vee(\gamma) = \mu^\vee(\gamma) \circ \Ad(n_\Theta^\vee) \in \Aut(\Gv) \text{ for any } \gamma \in \Gamma.
   % \end{equation*}
\end{lemma}
\begin{proof}
%Using Lemma \ref{lemma: relative W} the lift $n^\vee$ exists via
%\begin{equation} \label{eq: lift Weyl Tv}
%N_{\Gv}(T^\vee) \to W(\Gv, T^\vee) \supset N_{W(\Gv , T^\vee)}%(W_{I_0^\vee})^{\mu^\vee(\Gamma_{E/F})} \to W(G, A_0).
%\end{equation}
    By \cite[2.5.4 Proposition]{SilZink} the correspondence $M_\Theta \leftrightarrow {}^LM_\Theta$ is $
    W(\bG , \bA_0) \cong {W(\Gv , T^\vee)}^{\mu^\vee(\Gamma_{E/F})}$-equivariant giving the first displayed formula. % so the displayed formulae follow from Lemmata \ref{lemma: opposite parabolic} and \ref{lemma: W(Theta) action trivial}.
The second formula follows from equivariance of the map (\ref{eq: twist param}) in Lemma \ref{lemma: SilZink afr to hyp},  and Lemma \ref{lemma: W(Theta) action trivial}.

    The choice of $n^\vee$ is up to an element of $ m^\vee \in T^\vee \subset M_\Theta^\vee$ and $[{}^{m^\vee} \phi]_{\Theta} = [\phi]_{\Theta}$. It is clear that the conjugate of a bounded L-parameter remains bounded. 
For the inverse, observe that $ w_0 w_\Theta w_0^{-1}$ has the same length as $w_\Theta$ and preserves $\Z (w_0 \Theta) = \Z \Theta^*$ hence $w_0 w_\Theta w_0^{-1} = w_{\Theta^*}$ so $w_0 w_\Theta = w_{\Theta^*} w_0$  and so $(w_0 w_\Theta)^{-1} = w_\Theta w_0 = w_0 w_{\Theta^*}$ using the standard property that long elements are self-inverse. Hence any lift of $w_0 w_\Theta$ composed with any lift of $w_0 w_{\Theta^*}$ will give an element ${m^\vee} \in M_\Theta^\vee$ and $[{}^{m^\vee} \phi]_{\Theta} = [\phi]_{\Theta}$ so this is the identity on $\Phi(M_\Theta)$. 
%    The final claim is \cite[\S2]{AdamsHe}, we repeat the details. Let $n^\vee_\alpha $ be the canonical lift of $s_\alpha$ defined by equation (\ref{eq: Tits lift}).
%    Then $\mu^\vee(\gamma) (n^\vee_\alpha) = n^\vee_{\gamma(\alpha)}$ hence extends to $\mu^\vee(\gamma) (n^\vee_w) = n^\vee_{\gamma(w)}$. As $w_0 w_\Theta$ is $\Gamma_{E/F}$-fixed the result follows by setting $n_\Theta^\vee = n_{w_0 w_\Theta}^\vee$. 
\end{proof}
\qed

\begin{definition}[{\cite[1.3]{SilZink}}]
    An \emph{L-parameter standard triple} $(\Theta, [\phi_c]_\Theta, \nu)$ consists of a subset $\Theta \subset \Delta_0$,
 a bounded L-parameter $[\phi_c]_\Theta \in \Phi_\bdd(\bM_\Theta)$,
and a  parameter $\nu\in \afr_{\Theta}^{*+}$.
The set of L-parameter standard triples is $\mathsf{PST}$.
\end{definition}

\begin{lemma}[{\cite[4.6]{SilZink}}] \label{lemma: Langlands class L params}
     Let $(\Theta, [\phi_c]_\Theta, \nu) \in \mathsf{PST}$ and  $j(\Theta, [\phi_c]_\Theta, \nu) = [i_\Theta \circ (\phi_c)_{z(\nu)}] \in \Phi(G)$ where $z(\nu) \in Z({}^LM_\Theta)^\circ_\hyp$ is defined by equation (\ref{eq: twist param}). %Every irreducible representation of $G$ has this form % for a unique standard  $P$. 
    % and if $J(P, \pi, \nu) \cong J(P', \pi', \nu')$ then $P = P$ and $\pi \otimes \nu \cong \pi' \otimes \nu'$. 
    This determines a bijection
    \[
   j \colon \mathsf{PST}\to \Phi(\bG).
    \]
    An element of the form $i_\Theta \circ (\phi_c)_{z(\nu)}$ is a  \emph{standard representative} of $  j(\Theta, [\phi_c]_\Theta, \nu)$.
\end{lemma}

\begin{proposition} \label{prop: + of param}
Composing with the compact real form satisfies 
\[
 j(\Theta, [\phi_c]_\Theta, \nu)^\sigma  = j(\Theta^* ,{}^{n^\vee}[ \phi_c]_{\Theta} , - w_0  \nu)
\]
where  $n^\vee \in N_{\Gv}(T^\vee)$ is a lift of $w_0 w_\Theta$.
\end{proposition}
\begin{proof}
    %Recall $[\phi]^\sigma = [\sigma \circ \phi] \in \Phi(G)$ is well-defined and we may choose a representative 
      By Lemma \ref{lemma: commute with iota} $\sigma \circ i_\Theta  = i_\Theta \circ \sigma $ and by Proposition \ref{prop: tempered params}  $[\sigma \circ \phi_c]_\Theta = [\phi_c]_\Theta$.  
      Evaluating $\sigma \circ i_\Theta \circ (\phi_c)_{z(\nu)}$ at $(A  , \gamma) \in \SU_2(\Re)  \times W_F$  gives
      \[
   \left(  (A  , \gamma) \mapsto   i_\Theta ( \phi_c(A  , \gamma) \sigma(z(\nu)^{d(\gamma})) \right) \in j(\Theta, [\phi_c]_\Theta, \nu)^\sigma.
      \]
      As in the proof of Lemma \ref{lemma: sigma on afr}, $\sigma$  acts on $Z({}^LM)^0_\hyp $ by $t \mapsto t^{-1}$ hence
        $\sigma(z(\nu)^{d(\gamma)}) =    z(-\nu)^{d(\gamma)}$
      so 
      \begin{equation} \label{eq: + of param}
      ( i_\Theta \circ (\phi_c)_{z(\nu)} )^\sigma =  \sigma \circ i_\Theta \circ (\phi_c)_{z(\nu)} =  i_\Theta \circ (\phi_c)_{z(-\nu)}.
      \end{equation}
%The image of $i_\Theta \circ \phi_{z(-\nu)}$ lies in ${}^LM_\Theta$. 
Conjugating $ i_\Theta \circ (\phi_c)_{z(-\nu)}$ by $n^\vee$ gives  
\[
\Ad(n^\vee) \circ i_\Theta \circ (\phi_c)_{z(-\nu)} =  i_{\Theta^*} \circ ({}^{n^\vee}\phi_c)_{z(-w_0 \nu)} \in [i_\Theta \circ (\phi_c)_{z(-\nu)}]
\]
with $[{}^{n^\vee}\phi_c]_{\Theta^*} \in \Phi_\bdd(M_{\Theta^*})$  by Lemma \ref{lemma: conj LM}  and $-w_0 \nu \in \afr_{\Theta^*}^{*+}$ by Lemma \ref{lemma: w0 on afr+}. Hence
\[
 j(\Theta, [\phi_c]_\Theta, \nu)^\sigma = [i_\Theta \circ (\phi_c)_{z(-\nu)}] = j(\Theta^* , [{}^{n^\vee}(\phi_c)]_{\Theta^*} , - w_0  \nu).
\]
\end{proof}
\qed

\subsection{Hermitian duals and the local Langlands correspondence}
\begin{theorem} \label{thm: simplified}
    Suppose for $\bG$ quasisplit there is a surjective map
$\LL \colon \Pi(\bG) \to \Phi(\bG)$
   and for every $\Theta \subset \Delta_0$ (including $\Theta = \Delta_0$)  a surjective map
   $ \LL_\Theta \colon \Pi_{\temp}(\bM_\Theta) \to \Phi_{\bdd}(\bM_\Theta)$
    such that 
    \[
    \LL(J(\Theta, \pi, \nu)) = j(\Theta , \LL_\Theta(\pi), \nu)\]
    for $(\Theta, \pi, \nu) \in \ST$. Then the following are equivalent:
    \begin{enumerate}
    \item $\LL_{\Theta^*}({}^n \pi) = {}^{n^\vee} \LL_\Theta(\pi)$ for all $\Theta \subset \Delta_0$ and $\pi \in \Pi_\temp(\bM_\Theta)$, where $n \in N_\bG(\bA_0)(F)$ and $n^\vee \in N_{\Gv}(T^\vee)$ are lifts of $w_0 w_\Theta$
        \item $\LL(\pi^h) = \LL(\pi)^\sigma$ for all $\pi \in \Pi(\bG)$.
    \end{enumerate}
\end{theorem}
\begin{proof}
%If $\pi = J(\Delta_0, \pi, 0)$ is tempered then $\LL(\pi) = \LL_{\Delta_0}(\pi) \in \Phi_\bdd(\bG)$. In this case
    By Proposition \ref{prop: + of simple}
    \[
    \LL(J(\Theta, \pi, \nu)^h) = j(\Theta^*, \LL_{\Theta^*}({}^n \pi), -w_0\nu)
    \]
    and by Proposition \ref{prop: + of param}
    \[
   \LL(J(\Theta, \pi, \nu))^\sigma  = j(\Theta^* ,{}^{n^\vee}\LL_\Theta(\pi) , - w_0  \nu).
    \]
    Hence the first condition implies the second, and conversely as $ \afr_\Theta^{*+}$ is a positive cone defined by finitely many hyperplanes, it is nonempty for all $\Theta \subset \Delta_0$ so we can choose $\nu \in  \afr_\Theta^{*+}$ arbitrarily and the result now follows from the bijection $\PST \to \Phi(\bG)$ of Lemma  \ref{lemma: Langlands class L params}.
\end{proof}
\qed

\section{Rigid inner twists}
We follow \cite[\S\S 3,5]{Kaletha2016Rigid} (see also \cite[\S6.3]{taibi}). 

\subsection{Cocycles}
Let $W$ be a topological group acting on a discrete group $A$. An action of $W$ on $A$ is continuous if the stabiliser of every $a \in A$ is open in $W$.

      A 1-cocycle of $W$ on $A$ is a continuous map $c \colon W \to A$ such that $c(w_1 w_2) = c(w_1) w_1 ( c(w_2))$. The set of these is $Z^1(W,A)$. The trivial cocycle is $\triv \colon w \mapsto 1$. There is an action of $A$ on $Z^1(W,A)$ by $(a \cdot c)(w) = a c(w) w(a^{-1})$. The set of $A$-orbits  is $H^1(W,A)$. Write $[c] \in H^1(W,A)$ for the class of $c \in Z^1(W,A)$. A 1-coboundary is any element of $[\triv]$, equivalently any cocycle of the form $w \mapsto a w(a^{-1})$.  If a cocycle $z \in Z^1(W, B)$ takes values in $A \subset B$, we write $z|^{A} \in Z^1(W, A)$ for the corestricted map.

      Let $c \in Z^1(W,A)$. The $c$-twisted action
    \[
    w \cdot_c a = \Ad(c(w))( w(a))
    \]
    gives a continuous action of $W$ on $A$. Write ${}_cA$ for $A$ with this $W$-action.

\begin{lemma} \label{lemma: twisted cocycles}
\begin{enumerate} 
\item A $W$-equivariant homomorphism $f \colon A \to B$  induces
      \[
      f_* \colon Z^1(W, A) \to Z^1(W,B), \qquad z \mapsto f \circ z
      \]
      which descends to $[f_*] \colon H^1(W, A) \to H^1(W,B)$ preserving $[\triv]$. Furthermore if $z \in Z^1(W, A)$ then $f \colon {}_cA \to {}_{f(c)}B$ is $W$-equivariant and induces corresponding maps $f_*$ and $[f_*]$.
    \item For $c_1 ,c_2 \in Z^1(W,A)$ let $c_1c_2 (w) = c_1(w) c_2(w)$ and $c_1c_2^{-1} (w) = c_1(w) c_2(w)^{-1}$. Then there is a bijection
    \[
    Z^1(W,{}_cA) \to Z^1(W, A), \qquad c' \mapsto c' c
    \]
    which descends to a bijection $H^1(W,{}_cA) \to H^1(W, A)$ mapping $[\triv]$ to $[c]$.
    \item  Let $A \subset B$ be  $W$-groups. 
    The kernel of  $H^1(W,A) \to H^1(W,B)$ is in bijection with the $B^W$-orbits in $(B/A)^W$.
    \item Let $N \subset W$ be a closed normal subgroup acting trivially on $A$. Then inflation 
    \[
    H^1(W/N ,A) \to H^1(W,A)
    \]
    is injective.
\end{enumerate}
\end{lemma}
\begin{proof}
    The first is a short calculation, the rest are in {\cite[I \S5]{Serre1997GaloisCohomology}}.
\end{proof}
\qed

%  \begin{lemma} \label{lemma: stable subgroup twisted cocycle}
 %     Let $A' \subset A$ be a $W$-stable subset containing $c(W)$. Then it is stable as a subset of ${}_cA$.
%  \end{lemma}
%  \begin{proof}
 %     Clear.
%  \end{proof}
%\qed

\begin{lemma} \label{lemma: cN depends only on [c]}
    Let $c \in Z^1(W,A)$ and $N \subset W$ a closed normal subgroup acting trivially on $A$ with $c(N) \subset Z(A)$. Then $c|_N$ is a homomorphism depending only on $[c]$ and %$(a \cdot c)|_u = \Ad(a) \circ c|_u$.
    $c(wxw^{-1}) = w (c(x))$. If $c|_N = 1$ then $c$ is  inflated from $Z^1(W/N,A)$.
\end{lemma}
\begin{proof}
If  $c(N) \subset Z(A)$ then $
(a\cdot c)(n) =ac(n)n(a^{-1}) =ac(n)a^{-1} =c(n).$ The $W$-equivariance is \cite[I \S5.8 a]{Serre1997GaloisCohomology}.   For the final claim if $c|_N = 1$ then it follows that $c$ is constant on cosets of $N$.
\end{proof}
\qed

Now let $\Gamma$ be a topological group acting continuously on an abelian group $B$. A 2-cocycle is a continuous map $c \colon \Gamma \times \Gamma \to B$ such that
\[
\gamma_1(c(\gamma_2, \gamma_3)) c(\gamma_1, \gamma_2 \gamma_3) = c(\gamma_1 \gamma_2, \gamma_3) c(\gamma_1, \gamma_2).
\]
These form an abelian group. The set of 2-cocycles of the form $(\gamma_1, \gamma_2) \mapsto b(\gamma_1) \gamma_1(b(\gamma_2))b(\gamma_1 \gamma_2)^{-1}$ for some continuous $b \colon \Gamma \to B$ form the subgroup of 2-coboundaries. The quotient group is $H^2(\Gamma,B)$. This is in bijection with isomorphism classes of extensions of $\Gamma$ by $B$.

\subsection{Inner twists}
Let $\bG$ be a connected reductive group over $F$. Then the Galois group $\Gamma$ acts  continuously on the discrete group $\bG(\overline{F})$. An $\overline{F}$-group $\bold H$ is defined over $F$ if $\bold H(\overline{F})$ is stable as a set under the action of $\Gamma$. We write $Z^1(\Gamma, \bG)$ for $Z^1(\Gamma, \bG(\overline{F}))$ and similarly for $H^1$ and $H^2$. 

\begin{lemma} \label{lemma: injection cohomology Levi}
    Let $\bM \subset \bP$ be an $F$-Levi and  $F$-parabolic in $\bG$. Then
    \[
    H^1(\Gamma, \bM) \to H^1(\Gamma , \bG)
    \]
    has trivial kernel.
\end{lemma}
\begin{proof}
The following proof is sketched in \cite[III \S2.1]{Serre1997GaloisCohomology}.
%The $\Gamma$-equivariant maps $\bM(\overline{F}) \to \bP(\overline{F}) \to \bM(\overline{F})$ composing to the identity, 
The inclusion $\bM(\overline{F}) \to \bP(\overline{F})$ is a split monomorphism 
hence the map  $H^1(\Gamma,\bM) \to H^1(\Gamma, \bP)$ given in Lemma \ref{lemma: twisted cocycles} (1)  has trivial kernel.
    By Lemma \ref{lemma: twisted cocycles} (3), the kernel of $H^1(\Gamma,\bP) \to H^1(\Gamma, \bG)$ is in bijection with $\bG(F)$-orbits in $(\bG/\bP)(F)$. By \cite[Theorem 4.13c]{Borel1965} this action is transitive.
\end{proof}
\qed

\begin{definition}
    An \emph{inner twist} $(\bG', \psi)$ of $\bG$ is a connected reductive  $F$-group $\bG'$ with isomorphism $\psi \colon \bG_{\overline{F}} \to (\bG')_{\overline{F}}$ such that for every $\gamma \in \Gamma$ 
the automorphism $\psi^{-1} \circ \gamma(\psi) = \Ad (g_\gamma)$ for some $g_\gamma \in \bG_\ad (\overline{F})$, where $\gamma(\psi) = \gamma \circ \psi \circ \gamma^{-1}$. This defines a 1-cocycle $ \overline{z}_\psi \colon \Gamma \to \bG_\ad(\overline{F}), \gamma \mapsto g_\gamma$.  

An isomorphism of inner twists $f \colon (\bG_1, \psi_1) \to (\bG_2, \psi_2)$ is an $F$-isomorphism $f \colon \bG_1 \to \bG_2$ such that $\psi_2^{-1} \circ f_{\overline{F}}\circ  \psi_1 = \Ad(g)$ for some $g \in \bG(\overline{F})$.
\end{definition}
The map $\psi \to [\overline{z}_\psi]$ is a bijection from isomorphism classes of inner twists  to  $H^1(\Gamma, \bG_\ad)$.
Write $\gamma \cdot_\psi g$ for the $\overline{z}_\psi$-twisted $\Gamma$-action $ \gamma \cdot_{\overline{z}_\psi} g = \Ad(\overline{z}_\psi(\gamma))(\gamma ( g))$.

\begin{lemma} \label{lemma: inner twists are Gamma equivariant (twist)}
    Let $(\bG', \psi)$ be an inner twist of $\bG$ and let $\gamma \in \Gamma$ and $g \in \bG(\overline{F})$. The $\overline{z}_\psi$-twisted $\Gamma$-action
   % \[
   % \gamma \cdot_{\overline{z}_\psi} g = \Ad(\overline{z}_\psi(\gamma))(\gamma ( g))
   % \]
    is a continuous action of $\Gamma$ on $\bG(\overline{F})$ satisfying $\psi(\gamma \cdot_\psi g) = \gamma (\psi(g))$, %Write
   % \[
   % {}_{\overline{z}_\psi}\bG(\overline{F})
  %  \]
  %% Then 
  so $\psi$ is an isomorphism of $\Gamma$-sets ${}_{\overline{z}_\psi}\bG(\overline{F}) \to \bG'(\overline{F})$. % under the $\psi$-twisted action to the fixed points in $\bG'(\overline{F})$ with the usual action.
\end{lemma}
\begin{proof}
    Follows from the definition $\psi^{-1} \circ \gamma(\psi) = \Ad (\overline{z}_\psi(\gamma))$.
\end{proof}
\qed

Kaletha  constructs  $F$-groups $\bu_{n}$ and a pro-algebraic group $\bu  = \varprojlim \bu_{n}$ such that $\bu(\overline{F})$ is profinite abelian with continuous $\Gamma$-action. There are canonical isomorphisms $H^1(\Gamma, \bu) = 0$  and $H^2(\Gamma, \bu) = \widehat{\Z}$.
 Let $\xi \in H^2(\Gamma, \bu)$ correspond to $-1$ and fix an extension corresponding to $\xi$
\[
1 \to \bu(\overline{F}) \to W \to \Gamma \to 1.
\]
A continuous action of $\Gamma$ on a set $X$ can be inflated to a continuous $W$-action such that $\bu(\overline{F})$ acts trivially. 

For $\bZ$  a finite central $F$-subgroup of $\bG$ the set of algebraic morphisms $\Hom(\bu, \bZ)$
is the set of homomorphisms $\bu(\overline{F}) \to \bZ(\overline{F})$ which factor through an algebraic map $\bu_{n}(\overline{F}) \to \bZ(\overline{F})$.
 Let 
 \[
 Z^1(\bu \to W, \bZ \to \bG) = \{ z \in Z^1( W , \bG) : z |_{\bu(\overline{F})} \in \Hom(\bu, \bZ) \}.
 \]
 This is stable under the action of $\bG(\overline{F})$ on $Z^1( W , \bG)$. The set of equivalence classes is  $H^1(\bu \to W, \bZ \to \bG)$. Write $[z] \in H^1(\bu \to W, \bZ \to \bG)$ for the class of $z \in Z^1(\bu \to W, \bZ \to \bG) $.  %Write $\overline{g}$ for the image of $g\in \bG(\overline{F})$ in $\bG_\ad(\overline{F})$. 

 \begin{lemma}  \label{lemma: f*}
     Fix finite central $F$-subgroups $\bZ_1 \subset \bG_1$ and $\bZ_2 \subset \bG_2$. An $F$-homomorphism $f \colon \bG_1 \to \bG_2$ with $f(\bZ_1) \subset \bZ_2$ induces
     \[
     f_* \colon Z^1(\bu \to W, \bZ_1 \to \bG_1) \to Z^1(\bu \to W, \bZ_2 \to \bG_2)
     \]
     which descends to $[f_*] \colon H^1(\bu \to W, \bZ_1 \to \bG_1) \to H^1(\bu \to W, \bZ_2 \to \bG_2)$.
 \end{lemma}
 \begin{proof}
     The map $f_*$ is the restriction of
      $f_* \colon Z^1(W, \bG_1) \to Z^1(W,\bG_2)$, and for $z \in Z^1(\bu \to W, \bZ_1 \to \bG_1)$ the image $f_*(z)|_{\bu(\overline{F})}$ factors through $ \bu_{n}(\overline{F}) \to \bZ_1(\overline{F}) \to \bZ_2(\overline{F})$ so  $f_*(z) \in Z^1(\bu \to W, \bZ_2 \to \bG_2)$. The second claim follows from Lemma \ref{lemma: twisted cocycles} (1).
 \end{proof}
 \qed

 Composing $z \in Z^1(\bu \to W, \bZ \to \bG)$ with $\bG \to \bG_\ad$ gives the cocycle $ z_\ad \colon W \to \bG(\overline{F}) \to  \bG_\ad$ which is trivial on $\bu(\overline{F})$ because $z(\bu (\overline{F})) \subset \bZ(\overline{F})$, hence by Lemma \ref{lemma: cN depends only on [c]} this composition is inflated from a cocycle $\overline{z} \in Z^1(\Gamma, \bG_\ad)$ so 
\begin{equation} \label{eq: zad}
    z_\ad(w) = \overline{z}(\gamma)
\end{equation}
for
 $w \in W$ with image $\gamma \in \Gamma = W / \bu(\overline{F})$.

  \begin{definition}
     A \emph{rigid inner twist realised by $\bZ$} is a triple $(\bG', \psi, z)$  consisting of  an inner twist $(\bG', \psi)$ and an element $z \in Z^1(\bu \to W, \bZ \to \bG)$ such that $\overline{z} = \overline{z}_\psi \in Z^1(\Gamma, \bG_\ad)$. 
     
     An isomorphism of rigid inner twists $(f,g) \colon (\bG_1, \psi_1, z_1) \to (\bG_2, \psi_2, z_2)$ is an $F$-isomorphism $f \colon \bG_1 \to \bG_2$ and an element $g \in \bG(\overline{F})$ such that $z_2 = g \cdot z_1$ and $f \circ \psi_1 = \psi_2 \circ \Ad(g)$.  

     Let $RI_\bZ(\bG)$ be the category whose objects are rigid inner twists of $\bG$ realised by $\bZ$ and morphisms are isomorphisms of rigid inner twists.
 \end{definition}

 The map $(\bG', \psi, z) \to [z]$ is a bijection from the set of isomorphism classes in $RI_\bZ(\bG)$ to  $H^1(\bu \to W, \bZ \to \bG)$  \cite[5.1]{Kaletha2016Rigid}.

\begin{lemma} \label{lemma: W twisted action inflated}
      Let $(\bG', \psi, z) \in RI_\bZ(\bG)$. The  $W$-action on ${}_z \bG(\overline{F})$ is inflated from the $\Gamma$-action on ${}_{\overline{z}_\psi} \bG(\overline{F})$, and 
      \[
      \psi(w \cdot_z g) = \psi(\gamma \cdot_{\overline{z}_\psi} g)  = \gamma(\psi(g)) = w(\psi(g))
      \]
      for  $w \in W$ with image $\gamma \in \Gamma = W / \bu(\overline{F})$ and $W$ acting on $\bG'(\overline{F})$ inflated from $\Gamma$. 
\end{lemma}
\begin{proof}
     It follows from equation (\ref{eq: zad}) and the identity $\overline{z} = \overline{z}_\psi$ that, for $g \in {}_z\bG(\overline{F})$, 
 \[
 w \cdot_z g = \Ad(z(w))(w(g))   = \Ad(\overline{z}_\psi (\gamma))(\gamma(g)) = \gamma \cdot_{\overline{z}_\psi} g
 \]
 giving the first part. 
  Now $
\gamma(\psi) = \psi \circ \Ad(\overline{z}_\psi(\gamma)) $ so the second claim follows by
\[
\psi(w \cdot_z g) = \psi (\Ad(\overline{z}_\psi (\gamma))(\gamma(g))) = \gamma(\psi)(\gamma(g)) = \gamma(\psi(g))
\]
which inflates to a $W$-action.
\end{proof}
\qed

 \begin{lemma} \label{lemma: stable subgroup z-twisted action}
     Let $(\bG', \psi, z) \in RI_\bZ(\bG)$. If $\bold H \subset \bG$ is an $F$-subgroup with $z(W) \subset \bold H(\overline{F})$ then %$\bold H(\overline{F}) \subset {}_z \bG(\overline{F})$ is $W$-stable %under the $z$-twisted $W$-action ${}_z \bG(\overline{F})$
     %and %this action  factors through $\Gamma$ and 
     $\psi(\bH)$ is an $F$-group.
      Furthermore   $g \cdot z = z$ if and only if $\psi(g) \in \bG'(F)$.
 \end{lemma}
 \begin{proof}
 As $\bold H$ is an $F$-group and the untwisted $W$-action is inflated from the usual $\Gamma$-action, $\bH(\overline{F})$ is $W$-stable. Using $z(W) \subset \bold H(\overline{F})$ gives 
 \[
 w \cdot_z h = \Ad(z(w))(w(h)) \in \bH(\overline{F})
 \]
 so we have a $W$-stable subgroup ${}_z \bold H(\overline{F})$, and by Lemma  \ref{lemma: W twisted action inflated} the set  $\psi(\bH)(\overline{F}) $ is $\Gamma$-stable.

 For the final claim, $(g \cdot z) (w) = g z(w) w(g)^{-1}$ so $g \cdot z = z$ is equivalent to $w \cdot_z g = g$. The same lemma shows this is equivalent to $\gamma (\psi(g)) = \psi(g)$.
 \end{proof}
\qed

 \begin{lemma}[{\cite[Corollary 3.8]{Kaletha2016Rigid}}] \label{lemma: Zder has all RIz}
  Let $\overline{\bG} = \bG / \bZ$ where  $\bZ = \bZ(\bG_\der)$. Then the natural maps
 \[
 H^1(\bu \to W, \bZ \to \bG) \to H^1(\Gamma, \overline{\bG}) \to H^1(\Gamma, \bG_\ad )
 \]
are surjective. In particular every inner twist lifts to a rigid inner twist realised by $\bZ = \bZ(\bG_\der)$.
 \end{lemma}

\begin{lemma} \label{lemma: iso of inner twist to RI}
  Let $(\bG_1, \psi_1, z_1) \in RI_\bZ(\bG)$ and let $f \colon (\bG_1, \psi_1) \to (\bG_2, \psi_2)$ be an isomorphism of inner twists, so $\psi_2^{-1} \circ f_{\overline{F}}\circ  \psi_1 = \Ad(g)$ for some $g \in \bG(\overline{F})$. Then $(\bG_2, \psi_2, g \cdot z_1) \in  RI_\bZ(\bG)$  and there is an isomorphism of rigid inner twists %$\overline{z}_{\psi_2} = g \cdot \overline{z}_{\psi_1}$ so 
  \[
  (f,g) \colon (\bG_1, \psi_1, z_1) \to (\bG_2, \psi_2, g \cdot z_1).
  \]
\end{lemma}
\begin{proof} %HERE
    As $f$ is defined over $F$, $\gamma(f) = f$ so a computation shows $f_{\overline{F}} \circ \psi_1$ is an inner twist of $\bG$ with the same cocycle $\overline{z}_{\psi_1}$. Write $\psi_2 = f_{\overline{F}}\circ  \psi_1 \circ \Ad(g)^{-1}$. It suffices to show $\overline{z}_{\psi_1 \circ \Ad(g)^{-1}} = g \cdot \overline{z}_{\psi_1}$. This follows from expanding the definition of $\overline{z}_{\psi_1 \circ \Ad(g)^{-1}}$ and injectivity of  $\Ad \colon \bG_\ad(\overline{F}) \to \Aut(\bG_{\overline{F}})$.
\end{proof}
\qed

\subsection{Levi subgroups}
Many results in this section are shown for $F= \Re$ by Kaletha \cite[\S5.6]{Kaletha2016Rigid}.

 For an inner twist $(\bG',\psi)$ and an $F$-subgroup $\bM \subset \bG$, we write $\psi(\bM)$ to mean the $\overline{F}$-group $\psi(\bM_{\overline{F}})$. 

 If a cocycle $z \in Z^1(W, \bG)$ takes values in $\bM_\Theta(\overline{F})$, we write $z|^{\bM_\Theta} \in Z^1(W, \bM_\Theta)$ for the corestricted map.

\begin{lemma} \label{lemma: parabolics and levis of RI}
    Let $(\bG', \psi, z) \in RI_\bZ(\bG)$. Then
    \begin{enumerate}
        \item the subgroups $\psi(\bP_\Theta)$ and $\psi(\bM_\Theta)$ are defined over $F$ if and only if %  $z \in Z^1(\bu \to W, \bZ \to \bM_\Theta)$
        $z$ takes values in $\bM_\Theta(\overline{F})$. In this case $\psi(\bP_\Theta)$ and $\psi(\bM_\Theta)$ are an $F$-parabolic and  $F$-Levi in $\bG'$ and $(\psi(\bM_\Theta), \psi|_{\bM_\Theta}, z|^{\bM_\Theta}) \in RI_\bZ(\bM_\Theta)$,
       \item if $\psi(\bM_\Theta)$ is defined over $F$ and $(\psi(\bM_\Theta), \psi|_{\bM_\Theta})$ is an inner twist of $\bM_\Theta$ then $z$ takes values in $\bM_\Theta(\overline{F})$, and
         \item if $(\id_{\bG'} , g) \colon (\bG', \psi_1, z_1) \to (\bG', \psi_2, z_2)$ is an isomorphism of rigid inner twists with $\psi_1(\bP_\Theta) = \psi_2(\bP_\Theta)$ and $\psi_1(\bM_\Theta) = \psi_2(\bM_\Theta)$  defined over $F$, then $g \in \bM_\Theta(\overline{F})$ so $(\id_{\bG'} , g)$ restricts to an isomorphism in $RI_\bZ(\bM_\Theta)$.
    \end{enumerate}
\end{lemma}
\begin{proof}
    %By Lemma \ref{lemma: restriction E to F} $\widetilde{\Theta}$ is stable under $\mu(\Gamma)$.
    As the groups are defined over $F$ they are invariant under the action of $\Gamma$, hence $\psi^{-1} \circ \gamma(\psi) = \Ad (\overline{z}_\psi(\gamma))$ restricts to an automorphism of $\bP_\Theta$ and $\bM_\Theta$. So $\Ad (\overline{z}_\psi(\gamma)$ is the conjugation action of some element of $N_{\bG(\overline{F})}(\bP_\Theta) \cap N_{\bG(\overline{F})}(\bM_\Theta) = \bP_\Theta(\overline{F}) \cap N_{\bG(\overline{F})}(\bM_\Theta)$. From the Levi decomposition we can write an element in this group as $mn$ with $n \in \bN_\Theta(\overline{F}) \cap N_{\bG(\overline{F})}(\bM_\Theta)$. As  $\bN_\Theta(\overline{F})$ acts simply transitively on Levi subgroups of $\bP_\Theta$ this intersection is trivial so by equation (\ref{eq: zad}) $z$ takes values in $N_{\bG(\overline{F})}(\bP_\Theta) \cap N_{\bG(\overline{F})}(\bM_\Theta) = \bM_\Theta(\overline{F})$. %so 
    %\[
  %  z \in Z^1(\bu \to W, \bZ \to \bG) \cap Z^1(W , \bM_\Theta) =  Z^1(\bu \to W, \bZ \to \bM_\Theta).
  %  \]
The converse is Lemma \ref{lemma: stable subgroup z-twisted action}. 
As $\psi$ is an $\overline{F}$-isomorphism, $\psi(\bP_\Theta)$ and $\psi(\bM_\Theta)$ are a parabolic and its Levi in $\bG'$. Also since $\bZ \subset Z(\bM_\Theta)$, $z|^{\bM_\Theta} \in Z^1(\bu \to W, \bZ \to \bM_\Theta)$.
%\[
%    z \in Z^1(\bu \to W, \bZ \to \bG) \cap Z^1(W , \bM_\Theta) =  Z^1(\bu \to W, \bZ \to \bM_\Theta).
%    \]

    For the second claim, %on $\bM_\Theta$  there is the identity 
    the inner twist $\psi|_{\bM_\Theta}$ gives $\Ad (z(w))|_{\bM_\Theta} = \Ad(m_w)$ for some $m_w \in \bM_\Theta(\overline{F})$. Hence $m_w^{-1} z(w) \in \bZ_\bG(\bM_\Theta) \subset \bM_\Theta$ so $z(w) \in \bM_\Theta(\overline{F})$. % and so $z \in Z^1(\bu \to W, \bZ \to \bM_\Theta)$.

    For the final claim, $\psi_2^{-1} \circ \psi_1 = \Ad(g)$ preserves $\bP_\Theta$ and $\bM_\Theta$ so as before $g \in \bM_\Theta(\overline{F})$.
\end{proof}
\qed

%\begin{lemma} \label{lemma: rational Levis of RI}
%    Let $\Theta \subset \Delta_0$ and $i \colon \bM_\Theta(\overline F) \to \bG(\overline F)$ be the canonical inclusion. Let $z \in Z^1(\bu \to W, \bZ \to \bM_\Theta)$ and $(\bG',\psi,i_*(z)) \in RI_\bZ(\bG)$. Then $\psi(\bP_\Theta)$ and $\psi(\bM_\Theta)$ are an $F$-parabolic and  $F$-Levi in $\bG'$.
%\end{lemma}
%\begin{proof}
%    By Lemma \ref{lemma: inner twists are Gamma equivariant (twist)} $\psi$ is an isomorphism of $\Gamma$-sets ${}_{\overline{z}}\bG(\overline{F}) \to \bG'(\overline{F})$.  As $z(W) \subset \bM_\Theta(\overline{F})$, Lemma \ref{lemma: stable subgroup z-twisted action} gives that $\bM_\Theta(\overline{F})$ and $\bP_\Theta(\overline{F})$ are stable as $\Gamma$-subsets of ${}_{\overline{z}}\bG(\overline{F})$, hence $\psi(\bM_\Theta)$ and $\psi(\bP_\Theta)$ are %$\Gamma$-stable subsets of $\bG'$ so are 
 %  defined over $F$. As $\psi$ is an $\overline{F}$-isomorphism, $\psi(\bP_\Theta)$ and $\psi(\bM_\Theta)$ are a parabolic and its Levi in $\bG'$.
%\end{proof}
%\qed

Let $\Theta \subset \Delta_0$ and $i \colon \bM_\Theta(\overline F) \to \bG(\overline F)$ be the canonical inclusion. %This induces an injection  $  Z^1 (W, \bM_\Theta) \to Z^1(W, \bG)$ which restricts to
%\[
%i_* \colon Z^1(\bu \to W, \bZ \to \bM_\Theta) \to Z^1(\bu \to W, \bZ \to \bG).
%\]
By Lemma \ref{lemma: f*}  this induces
\[
    [i_*] \colon H^1(\bu \to W, \bZ \to \bM_\Theta) \to H^1(\bu \to W, \bZ \to \bG).
    \]
\begin{lemma} \label{[lemma: image of i* transfer]}
%     The map $ [i_*] \colon H^1(\bu \to W, \bZ \to \bM_\Theta) \to H^1(\bu \to W, \bZ \to \bG)$ is injective, and 
    The following are equivalent:
    \begin{enumerate}
        \item $[z] \in H^1(\bu \to W, \bZ \to \bG)$ is in the image of $[i_*]$,
         \item $[z]$ is associated to the isomorphism class of a rigid inner twist $(\bG', \psi, z) \in RI_\bZ(\bG)$ with  $\psi(\bP_\Theta)$   
     defined over $F$, and
       \item $[z]$ is associated to the isomorphism class of a rigid inner twist $(\bG', \psi, z) \in RI_\bZ(\bG)$ with  $\psi(\bP_\Theta)$   and $\psi(\bM_\Theta)$ 
     defined over $F$.
    \end{enumerate}
    Furthermore $ [i_*]$
    is injective. 
\end{lemma}
\begin{proof}
The equivalence class of $[i_*(z)]$ contains $i_*(z)$, and by the previous lemma $(\bG',\psi,i_*(z)) \in RI_\bZ(\bG)$ has $\psi(\bP_\Theta)$ and  $\psi(\bM_\Theta)$  
defined over $F$. Hence  by Lemma \ref{lemma: parabolics and levis of RI} the first condition implies the second and third. %\marginpar{\raggedright How to make notation clearer for restriction of image?}

Let  $(\bG', \psi, z) \in RI_\bZ(\bG)$ with $\psi(\bP_\Theta)$ defined over $F$. Choose an $F$-Levi $\bM \subset \psi(\bP_\Theta)$. As $\psi$ is an isomorphism of $\overline{F}$-groups, $\psi^{-1}(\bM)$ is a Levi of $(\bP_\Theta)_{\overline{F}}$. Hence $\psi^{-1}(\bM) = \Ad(u) ((\bM_\Theta)_{\overline{F}})$ for some unipotent $u \in \bN_\Theta(\overline{F}) \subset  \bP_\Theta(\overline{F})$. There is an isomorphism of rigid inner twists 
\[
(\id , u^{-1}) \colon (\bG' , \psi ,z ) \to (\bG' , \psi \circ \Ad(u), u^{-1} \cdot z)
\]
and by construction $\psi \circ \Ad(u)(\bM_\Theta) = \bM$ and $\psi \circ \Ad(u)(\bP_\Theta) = \psi(\bP_\Theta)$ are defined over $F$. By Lemma \ref{lemma: parabolics and levis of RI} (1), $u^{-1} \cdot z \in Z^1(\bu \to W, \bZ \to \bM_\Theta)$ so $[z] = [i_*(u^{-1} \cdot z)]$. Hence the second and third conditions individually imply the first.
%
%If $\bM_\Theta$ transfers to $(\bG', \psi, z) \in RI_\bZ(\bG)$ then  there is some isomorphic rigid inner twist $(\bG', \psi', z')$ and $F$-Levi $ \bM' = \psi'(\bM_\Theta) \subset \bG'$ such that $(\bM',\psi'|_{\bM_\Theta})$ is an inner twist of $\bM_\Theta$ with $[z'] = [z]$.
%By Lemma \ref{lemma: parabolics and levis of RI} (2)   $z' \in Z^1(\bu \to W, \bZ \to \bM_\Theta)$.
%, and on $\bM_\Theta$ $\Ad (z'(w)) = \Ad(m_w)$ for some $m_w \in \bM_\Theta(\overline{F})$. Hence $m_w^{-1} z'(w) \in \bZ_\bG(\bM_\Theta) \subset \bM_\Theta$ so $z'(w) \in \bM_\Theta(\overline{F})$ takes values

  For injectivity, let $z, z' \in Z^1(\bu \to W, \bZ \to \bM_\Theta)$ and suppose $[i_*(z)] = [i_*(z')] \in H^1(W, \bG)$, so $i_*(z')= g \cdot i_*(z)$ for some $g \in \bG(\overline{F})$. % We wish to show $g \in \bM_\Theta(\overline{F})$. 
    Let $c = z'z^{-1}$. By Lemma \ref{lemma: twisted cocycles} (1,2) $c \in  Z^1(W, {}_{z}\bM_\Theta)$ and $[i_*(c)] = [i_*(z') i_*(z)^{-1}] = [\triv] \in H^1(W, {}_{i_*(z)}\bG)$. %So
    %$c = i_*(z'z^{-1}) = i_*((g \cdot z)z^{-1})$.  By Lemma \ref{lemma: twisted cocycles} (2) %$c \in Z^1(W, {}_{z}\bM_\Theta)$ and 
   % $[c] = [\triv] \in H^1(W, {}_{i_*(z)}\bG)$. This cocycle ta comes from $ Z^1(W, {}_{z}\bM_\Theta)$, and to show $[z]=[z']$.
   By Lemma \ref{lemma: cN depends only on [c]}, %$c|_{\bu(\overline{F})} = \triv|_{\bu(\overline{F})} = 1$ and   
   %the $c$-twisted $W$-action factors through the $c$-twisted $\Gamma$-action. 
   $c$ is inflated from some %$c_\Gamma \in Z^1(\Gamma, {}_z \bM_\Theta)$.
  % So $c$ is inflated from some 
  $\overline{c} \in Z^1(\Gamma, {}_{z} \bM_\Theta)$, and then $[i_*(\overline{c})]  \in H^1(\Gamma, {}_{i_*(z)} \bG)$ inflates to $[i_*(c)] = [\triv] \in H^1(W, {}_{i_*(z)}\bG)$.
   By Lemma \ref{lemma: twisted cocycles} (4) inflation is injective so %$[i_*(\overline{c})]$ inflating to $[i_*(c)] = [\triv] \in H^1(W, {}_{i_*(z)}\bG)$ implies 
   $[i_*(\overline{c})] = [\triv] \in H^1(\Gamma, {}_{i_*(z)}\bG)$.
We can choose a rigid inner twist $(\bG', \psi, i_*(z)$ with $\psi(\bM_\Theta)$ defined over $F$. Then by Lemma \ref{lemma: W twisted action inflated} $\psi$ identifies $H^1(\Gamma, {}_{i_*(z)}\bG) = H^1(\Gamma, \bG')$ and  $H^1(\Gamma, {}_{z}\bM_\Theta) = H^1(\Gamma, \psi(\bM_\Theta))$ so by Lemma \ref{lemma: injection cohomology Levi} $[\overline{c}] = [\triv] \in H^1(\Gamma, {}_z \bM_\Theta)$.
Inflating gives $[c] = [\triv] \in H^1(W, {}_z \bM_\Theta)$ so by Lemma \ref{lemma: twisted cocycles} (2)  $[z]=[z'] \in H^1(W, \bM_\Theta)$.
\iffalse
  Fix $(\bG', \psi, i_*(z)) \in RI_\bZ(\bG)$ with $\bP = \psi(\bP_\Theta)$ and $\bM = \psi(\bM_\Theta)$  an $F$-parabolic and $F$-Levi. By Lemma \ref{lemma: W twisted action inflated} $\psi \colon {}_{i_*(z)}\bG(\overline{F}) \to \bG'(\overline{F})$ is an isomorphism of $W$-sets, hence also for its restriction $\psi|_{{}_{z}\bM_\Theta(\overline{F})} \colon {}_{z}\bM_\Theta(\overline{F}) \to \bM(\overline{F})$. 
  By Lemma \ref{lemma: twisted cocycles} (1) the induced vertical arrows in the commuting square
   \[
\begin{tikzcd}
H^1(\Gamma, {}_z \bM_\Theta) \arrow[r, "{[i_*]}"] \arrow[d , "{[{\psi}_*]}"'] & H^1(\Gamma, {}_{i_*(z)} \bG)  \arrow[d, "{[\psi_*]}"] \\
H^1(\Gamma,  \bM) \arrow[r, "{[i_*]}"']               & H^1(\Gamma,  \bG')
\end{tikzcd}
\]
 preserve $[\triv]$, and considering $\psi^{-1}$ shows they are bijections. By Lemma \ref{lemma: injection cohomology Levi} the bottom arrow has trivial kernel hence also for the top arrow, so $[\overline{c}] = [\triv] \in H^1(\Gamma, {}_z \bM_\Theta)$.
  \fi
   %Choose $(\bG', \psi, i_*(z)) \in RI_\bZ(\bG)$ associated to $[i_*(z)] \in H^1(\bu \to W, \bZ \to \bG)$. 
  % as $\bZ \subset \bZ(\bG(\overline{F})) \subset \bM_\Theta(\overline{F})$, 
  % and by calculation 
 %   \[
  %  c(w) = g z(w) w(g^{-1})z(w)^{-1} =  g(w \cdot_z g)^{-1}.
  %  \]
  %    Choose $(\bG', \psi, z) \in RI_\bZ(\bG)$  associated to $[i_*(z)] \in H^1(\bu \to W, \bZ \to \bG)$. 
\end{proof}
\qed

\begin{corollary} \label{cor: RI}
    Any $(\bG',\psi,z) \in RI_\bZ(\bG)$ with $\psi(\bP_\Theta)$ defined over $F$  is isomorphic to $(\bG',\psi',z') \in RI_\bZ(\bG)$ with $\psi'(\bP_\Theta)$ and $\psi'(\bM_\Theta)$ defined over $F$. %, equivalently by Lemma~\ref{lemma: parabolics and levis of RI}~(1) $z' \in i_*(Z^1(\bu \to W, \bZ \to \bM_\Theta))$.
\end{corollary}

\begin{remark}
    If $(f,g) \colon (\bG_1, \psi_1, z_1) \to (\bG_2, \psi_2, z_2) $ is an isomorphism and  $\psi_1(\bP_\Theta)$ and $\psi_1(\bM_\Theta)$ are defined over $F$ then so are $\psi_2(g\bP_\Theta g^{-1})$ and $\psi_2(g\bM_\Theta g^{-1})$. However if the adjoint action of $g$ is not defined over $F$, that is, $g \in \bG_\ad(\overline{F}) \backslash \bG_\ad(F)$,  then $(\id_{\bG_1},g) \colon (\bG_1, \psi_1, z_1) \to (\bG_1, \psi_1 \circ \Ad(g^{-1}), g \cdot z_1) = (\bG_2, \psi_2, z_2)$ is an isomorphism but $\psi_2(\bP_\Theta)$ and $\psi_2(\bM_\Theta)$ need not be defined over $F$.
\end{remark}

%\begin{lemma}
%    If $(\bG_1, \psi_1, z_1) \in RI_\bZ(\bG)$ has $\psi(\bP_\Theta)$ and $\psi(\bM_\Theta)$ are defined over $F$ then the same holds for any isomorphic $(\bG_2, \psi_2, z_2) \in RI_\bZ(\bG)$ %False
%\end{lemma}
%\begin{proof}
%    Let $(f,g)$ be the isomorphism of rigid inner twists. Then
%\end{proof}

%The following is stated by Kaletha  for $F = \Re$.

%\begin{lemma} \label{lemma: injection levi to G RI}
   % Let $\Theta \subset \Delta_0$ and $i \colon \bM_\Theta(\overline F) \to \bG(\overline F)$ be the canonical inclusion. Then 
%   The map
%    \[
 %    [i_*] \colon H^1(\bu \to W, \bZ \to \bM_\Theta) \to H^1(\bu \to W, \bZ \to \bG)
%    \]
    %induced by the inclusion $i_* \colon  Z^1 (W, \bM_\Theta) \to Z^1(W, \bG)$
%    is injective. 
%\end{lemma}

\begin{definition} %\marginpar{\raggedright  Kaletha uses this terminology without definition. I think this is equivalent?} %[{\cite[p.617]{Kaletha2016Rigid}}] 
The standard Levi $\bM_\Theta \subset \bG$ \emph{transfers to}  a class $[z] \in H^1(\bu \to W, \bZ \to \bG)$  if $[z]$ lies in the image of $[i_*]$. 
 \end{definition}

%The results of this subsection give the $p$-adic version of a statement of Kaletha \cite[p.618]{Kaletha2016Rigid}:
\begin{corollary}
    The isomorphism classes in $RI_\bZ(\bG)$ to which $\bM_\Theta$ transfers are in bijection with the isomorphism classes in $RI_\bZ(\bM_\Theta)$.
\end{corollary}

\subsection{Standard rigid inner twists}
We now fix $\bG$ quasisplit and $\bZ = \bZ(\bG_\der)$. There is a maximal $F$-split torus $\bA_0$, $F$-Borel $\bB$ with $F$-Levi $\bM_0$ and based root system $\Delta_0 \subset \Sigma_0 \subset \afr_{\bM_0}^*$. Note that a Levi of a quasisplit group is also quasisplit; for a standard Levi $\bM_\Theta$ we choose the Borel $\bB_\Theta = \bM_\Theta \cap \bB$.

%For an $F$-subgroup $\bM \subset \bG$, we write $\psi(\bM)$ to mean the $\overline{F}$-group $\psi(\bM_{\overline{F}})$ and similarly with $\psi^{-1}$. 

Let $(\bG', \psi, z) \in RI_\bZ(\bG)$ and choose $\bA_0', \bM_0', \bP_0', \Delta_0' \subset \Sigma_0' \subset {\afr_{\bM_0'}^*}$ for $\bG'$. 
The rigid inner twist is 
\emph{standard} if $\psi(\bP_{\Theta_0}) = (\bP_0')_{\overline{F}}$ and $\psi(\bM_{\Theta_0}) = (\bM_0')_{\overline{F}}$ for some $\Theta_0 \subset \Delta_0$. %By the following lemma this is equivalent to having this property for all standard $F$-parabolics and Levis in $\bG'$.
%We write $\bP_{\Theta_0} = \psi^{-1}(\bP_0')$ to mean the restriction to $F$ of $(\bP_{\Theta_0})_{\overline{F}}$.

\begin{lemma} \label{lemma: standard RIZ}
 %   Let $(\bG', \psi, z) \in RI_\bZ(\bG)$. Then there exists $g \in \bG(\overline{F})$ such that $(\id, g) \colon (\bG', \psi, z) \to (\bG', \psi \circ \Ad(g)^{-1}, g \cdot z)$ is an isomorphism with $(\bG', \psi \circ \Ad(g)^{-1}, g \cdot z)$ standard.
 Every rigid inner twist $(\bG', \psi, z) \in RI_\bZ(\bG)$ is isomorphic to a standard rigid inner twist.
\end{lemma}
\begin{proof}
  As $\bP_0'$ is $\Gamma$-stable and  $\psi^{-1} \gamma\psi \gamma^{-1} = \Ad (g_\gamma) $ it follows that $\gamma \psi^{-1}(\bP_0') = \Ad g_\gamma^{-1} \psi^{-1}(\bP_0')$ so $\psi^{-1}(\bP_0') $ is $\Gamma$-stable up to $\bG(\overline{F})$-conjugacy.

 Let $ \bP_{\Theta_0} \supset \bB$ be the unique  standard parabolic in $\bG$ which is conjugate to  $\psi^{-1}(\bP_0') $, so 
 %Then $\bB_{\overline{F}} \subset \gamma (\bP_I)$, and $\gamma (\bP_I)$ remains conjugate to $\psi^{-1}(\bP_0') $. By uniqueness $\gamma (\bP_I) = \bP_I$, hence $\bP_I$ is defined over $F$ so $\bP_I = (\bP_{\Theta_0})_{\overline{F}}$ for some $\Theta_0 \subset \Delta_0$. 
  there is  $g \in \bG(\overline{F})$ such that $(\bP_{\Theta_0})_{\overline{F}}= \Ad(g)(\psi^{-1}(\bP_0')) $ with $\overline{F}$-Levi  $\Ad(g)(\psi^{-1}(\bM_0')) = \Ad(u)((\bM_{\Theta_0})_{\overline{F}})$ for some $u \in \bN_{\Theta_0}(\overline{F}) \subset \bP_{\Theta_0}(\overline{F})$.   
  By Lemma \ref{lemma: iso of inner twist to RI} the isomorphism of inner twists $\id \colon (\bG', \psi) \to (\bG', \psi \circ \Ad(g^{-1} u))$  upgrades to an isomorphism of rigid inner twists
  \[
  (\id, u^{-1} g) \colon (\bG', \psi, z) \to (\bG', \psi \circ \Ad(g^{-1} u) , u^{-1} g \cdot z).
  \]
 % Let $ \bP_I \supset \bB_{\overline{F}}$ be the unique absolutely standard parabolic in $\bG_{\overline{F}}$ which is conjugate to  $\psi^{-1}(\bP_0') $. Then $\bB_{\overline{F}} \subset \gamma (\bP_I)$, and $\gamma (\bP_I)$ remains conjugate to $\psi^{-1}(\bP_0') $. By uniqueness $\gamma (\bP_I) = \bP_I$, hence $\bP_I$ is defined over $F$ so $\bP_I = (\bP_{\Theta_0})_{\overline{F}}$ for some $\Theta_0 \subset \Delta_0$. So there is some $g \in \bG(\overline{F})$ such that $(\bP_{\Theta_0})_{\overline{F}}= \Ad(g)(\psi^{-1}(\bP_0')) $ with $\overline{F}$-Levi  $\Ad(g)(\psi^{-1}(\bM_0')) = \Ad(u)((\bM_{\Theta_0})_{\overline{F}})$ for some $u \in \bN_{\Theta_0}(\overline{F}) \subset \bP_{\Theta_0}(\overline{F})$. By Lemma \ref{lemma: iso of inner twist to RI}, $(\id, u^{-1} g)$
 % gives the isomorphism.
\end{proof}
\qed

\begin{lemma} \label{lemma: standard parabolic tower}
    Let $(\bG', \psi, z) \in RI_\bZ(\bG)$ be standard. Then
    \begin{enumerate}
        \item $z$ takes values in $\bM_{\Theta_0}$ so $z|^{\bM_{\Theta_0}} \in Z^1(\bu \to W, \bZ \to \bM_{\Theta_0})$. Furthermore $\psi$ gives a bijection from the set of standard parabolics containing $\bP_{\Theta_0}$, with standard Levis, %contain $\bP_{\Theta_0} = \psi^{-1}(\bP'_{0})$ and $\bM_{\Theta_0} = \psi^{-1}(\bM'_{0})$, % for all $\Theta' \subset \Delta_0'$, $\psi^{-1}(\bM_\Theta') $ and $\psi^{-1}(\bP_\Theta')$ are defined over $F$ and are a standard $F$-Levi and $F$-parabolic of $\bG$ .
    to the set of standard parabolics with standard Levis in $\bG'$, and
    \item for all $\Theta \supset \Theta_0$ the map $\chi \mapsto \chi \circ \psi$ is an isomorphism $\afr_{\psi(\bM_\Theta)}^* \to \afr_{\bM_\Theta}^*$
restricting to a bijection of positive cones $\afr_{\psi(\Theta)}^{*+} \to \afr_{\bM_\Theta}^{*+}$.
    \end{enumerate}
\end{lemma}
\begin{proof}
The first claim follows from Lemma \ref{lemma: parabolics and levis of RI} (1) and that for all $\Theta \supset \Theta_0$ the map $i \colon \bM_{\Theta_0} \to \bM_\Theta$ gives $i_* \colon Z^1(\bu \to W, \bZ \to \bM_{\Theta_0}) \to Z^1(\bu \to W, \bZ \to \bM_{\Theta})$ which satisfies $i_*(z|^{\bM_{\Theta_0}}) = z|^{\bM_\Theta}$, hence the image under $\psi$ of a standard parabolic containing $\bP_{\Theta_0}$ will be a standard parabolic in $\bG'$ and similarly for standard Levis. % so by Lemma \ref{lemma: rational Levis of RI} $\psi(\bM_\Theta)$ and $\psi(\bP_\Theta)$ are defined over $F$. Hence for every intermediate $\Delta \supset \Theta \supset \Theta_0$, the associated standard $F$-parabolic and $F$-Levi have image defined over $F$ which are standard in $\bG'$. 
Any standard parabolic $\bP'$  in $\bG'$ has $\psi^{-1}(\bP') \supset \psi^{-1}(\bP_0') = \bP_{\Theta_0} $, so its preimage is a standard parabolic in $\bG$ hence $\bP'$ arrises as the image of a standard parabolic in $\bG$. Similarly for $\bM'$. Hence $\psi$ gives the bijection.

  For the second claim, recall $\afr_{\bM}^* = X^*(\bM)\otimes \Re$ where $X^*(\bM)$ is the group of $F$-rational characters. Now  $\psi^{-1} \gamma\psi \gamma^{-1} = \Ad (m_\gamma)$ for some $m_\gamma \in \bM_{\Theta_0}(\overline{F})$, so if $\chi$ is defined over $F$ then for $\gamma \in \Gamma$
  \[
  \gamma (\chi \circ \psi) = \gamma \circ \chi \circ \psi \circ \gamma^{-1} =  \chi \circ \gamma \circ \psi \circ \gamma^{-1} = \chi \circ \psi \circ  \Ad (m_\gamma) = \chi \circ \psi 
  \]
  as characters are trivial on commutators. Hence $\chi \circ \psi$ is defined over $F$. Similarly for $\psi^{-1}$, so the map is an isomorphism. 
  
  The same argument shows $\psi$ restricts to an $F$-isomorphism
  \[
  \psi \colon Z(\bM_\Theta) \to Z(\psi(\bM_\Theta))
  \]
  and hence also restricts to an $F$-isomorphism between the maximal central $F$-split tori $\bA_\Theta \to \bA_{\psi(\bM_\Theta)}'$.
We also have $\psi(\bN_{\bP_\Theta}) = (\bN_{\psi(\bP_\Theta}))_{\overline{F}}$ where $\bN_{\bP_\Theta}$ is the unipotent radical of $\bP_\Theta$. 
   As
   \[
   \diff \psi(\Ad(a)X) = \Ad(\psi(a)) \diff \psi(X),
   \]
   the roots of $\bA'_{\psi(\bM_\Theta)}$ on $\Lie \bN_{\psi(\bP_\Theta)}$ are $\alpha \circ \psi^{-1}$ for $\alpha$ in the roots of $\bA_\Theta$ on $\Lie \bN_{P_\Theta}$  
%   The set  $\afr_{\Theta}^{*+}$ is determined by the set of simple roots $\Delta(\bP_\Theta)$ occurring in the action of $\bA_\Theta(F)$ on $\Lie \bN_\Theta$. 
%   it follows that $\Delta(\psi(\bP_\Theta)) = \{ \alpha \circ \psi^{-1} : \alpha \in \Delta(\bP_\Theta) \}$ 
hence the isomorphism restricts to a bijection of positive cones.
\end{proof}
\qed

\begin{lemma} \label{lemma: rigid opposite parabolics}
Let $(\bG', \psi, z) \in RI_\bZ(\bG)$ be standard and $\Theta \supset \Theta_0$. Then $\psi(\bP_\Theta^\op) =  \psi(\bP_\Theta)^\op$ and this is defined over $F$.
\end{lemma}
\begin{proof}
    The opposite parabolic $\psi(\bP_\Theta)^\op$ is uniquely determined by having the same Levi $\psi(\bM_\Theta)$ and $\psi(\bP_\Theta)^\op \cap \psi(\bP_\Theta) = \psi(\bM_\Theta)$.  %Now $\psi(\bP_\Theta^\op \cap \bP_\Theta) = \psi(\bM_\Theta)$ and 
    As $\psi$ is an $\overline{F}$-isomorphism, the image of $\bP_\Theta^\op$ is $ (\psi(\bP_\Theta)^\op)_{\overline{F}}$. Furthermore the opposite of an $F$-parabolic is also defined over $F$.
\end{proof}
\qed

\begin{proposition} \label{prop: standard reps RI}
    Every isomorphism class in $RI_\bZ(\bM_\Theta)$ has a representative of the form $(\psi(\bM_\Theta), \psi|_{\bM_\Theta} , z)$ for a standard $(\bG', \psi,i_*(z)) \in RI_\bZ(\bG)$. %In particular $\psi(\bP_\Theta) \subset \bG'$ is a standard parabolic.
\end{proposition}
\begin{proof}
    Fix $(\bM, \psi_{\bM}, z_\bM) \in RI_\bZ(\bM_\Theta)$ and $(\bG', \psi', i_*(z_\bM)) \in RI_\bZ(\bG)$ where $i \colon \bM_\Theta \to \bG$ the canonical inclusion. %There is an isomorphism class in $RI_\bZ(\bG)$ associated to $[i_*(z_\bM)] \in H^1(\bu \to W, \bZ \to \bG)$. 
    By Lemma \ref{lemma: parabolics and levis of RI} (1)  $\bM' = \psi'(\bM_\Theta)$ and $\bP' = \psi'(\bP_\Theta)$ are defined over $F$ so there is some rational $g \in \bG'(F)$ such that $\Ad(g)(\bP')$ and $\Ad(g)(\bM')$ are standard, and $\Ad(g)$ commutes with the action of $\Gamma$ hence we can replace $\psi'$ with $\Ad(g)  \psi'$ without changing $i_*(z_\bM)$. Hence  $(\psi'(\bM_\Theta), \psi'|_{\bM_\Theta}, i(z_\bM)|^{\bM_\Theta}) = (\bM', \psi'|_{\bM_\Theta}, z_\bM)$ is isomorphic to $(\bM, \psi_{\bM}, z_\bM)$ and we can assume $\bP'$ and $ \bM'$ are a standard $F$-parabolic and $F$-Levi in $\bG'$.
   %By Lemma \ref{lemma: parabolics and levis of RI} (1) $(\bM', \psi'|_{\bM_\Theta}, z_\bM) \in RI_\bZ(\bM_\Theta)$. 
    %the isomorphism class in $RI_\bZ(\bM_\Theta)$ is determined by 
   % $z_\bM = i(z_\bM)|^{\bM_\Theta}$ so 
  
    %Indeed 
    %\[
   %\gamma (\psi' \psi_\bM^{-1}) = \gamma (\psi') \gamma( \psi_\bM^{-1}) = \psi' \Ad(z_\bM(\gamma)) \Ad(z_\bM(\gamma))^{-1} \psi^{-1} = \psi' \psi_\bM^{-1}
   %\]
   % so  $\psi' \psi_\bM^{-1} \colon \bM \to \psi'(\bM_\Theta) $ is an $F$-isomorphism, so 
   % \[
   % (\psi' \psi_\bM^{-1}, 1) \colon (\bM, \psi_{\bM}, z_\bM) \to (\bM', \psi'|_{\bM_\Theta}, z_\bM)
   % \]
   % is an isomorphism in $RI_\bZ(\bM_\Theta)$.

  The Levi $\bM_\Theta$ is a quasisplit reductive group with simple roots $\Theta$. In $\bM'$ fix the minimal $F$-parabolic and Levi $\bP_0'\cap \bM'$ and $\bM_0'$.
  By Lemma \ref{lemma: standard RIZ}  applied to $(\bM', \psi'|_{\bM_\Theta}, z_\bM)$ there is an $m \in \bM_\Theta(\overline{F})$ such that $(\id, m) \colon (\bM', \psi'|_{\bM_\Theta}, z_\bM) \to (\bM', \psi'|_{\bM_\Theta} \circ \Ad(m)^{-1}, m\cdot z_\bM)$ is an isomorphism in  $RI_\bZ(\bM_\Theta)$ with $(\bM', \psi'|_{\bM_\Theta} \circ \Ad(m)^{-1}, m\cdot z_\bM)$ standard. 
  Let $\psi = \psi' \circ \Ad(m)^{-1}$ and $z = m \cdot z_\bM $ so $i_*(z) =  i_*(m \cdot z_\bM) = m \cdot i_*(z_\bM) $. Then \[
  (\id, m) \colon  (\bG', \psi', i_*(z_\bM)) \to (\bG', \psi, i_*(z))
  \] 
  is an isomorphism in $RI_\bZ(\bG)$ restricting to $(\id, m) \colon (\bM', \psi'|_{\bM_\Theta}, z_\bM) \to (\bM', \psi|_{\bM_\Theta} , z)$ with $(\bM', \psi|_{\bM_\Theta} , z)$ standard. Since $m \in \bM_\Theta(\overline{F})$, conjugation preserves $\bP_\Theta$ and $\bM_\Theta$ so $\psi(\bP_\Theta) = \bP'$, $\psi(\bN_\Theta) = \bN'$ and $\psi(\bM_\Theta) = \bM'$  where $\bP' = \bM' \bN'$.
  
  By Lemma \ref{lemma: standard parabolic tower} (1) for $(\bM', \psi|_{\bM_\Theta} , z)$ there is a $\Theta_0 \subset \Theta$ such that $\psi^{-1}(\bM_0') = \bM_{\Theta_0}$. For the parabolics we have
  \[
  \bP_{\Theta_0} = (\bP_{\Theta_0} \cap \bM_\Theta) \bN_\Theta, \qquad \bP_0' = (\bP_0'\cap \bM') \bN'
  \]
 and again from $(\bM', \psi|_{\bM_\Theta} , z)$ being standard  we get $\psi(\bP_{\Theta_0} \cap \bM_\Theta) = \bP_0'\cap \bM'$. Combined with $\psi(\bN_\Theta) = \bN'$ gives that $\psi(\bP_{\Theta_0}) = \bP_0'$ so $(\bG', \psi, i_*(z))$ is standard.
   % and
    %by Lemma \ref{lemma: standard RIZ} there exists an isomorphic standard $(\bG', \psi , z)$  with $z = g \cdot i_*(z_\bM)$ for some $g \in \bG(\overline{F})$. As $\psi'(\bM_\Theta), \psi'(\bP_\Theta) \subset \bG'$ are defined over $F$, the minimal $F$-parabolic and $F$-Levi in $\bG'$ come from some $\Theta_0 \subset \Theta$ so $\psi(\bM_\Theta)$ and $\psi(\bP_\Theta)$ remain defined over $F$ by Lemma \ref{lemma: standard parabolic tower}. 
    %By Lemma \ref{lemma: parabolics and levis of RI} (1) $z \in H^1(\bu \to W, \bZ \to \bM_{\Theta_0}) \subset H^1(\bu \to W, \bZ \to \bM_\Theta)$ and by Lemma \ref{lemma: parabolics and levis of RI} (3) $g \in \bM_\Theta(\overline{F})$ so 
    %$(\id_{\bG'} , g)$ restricts to an isomorphism in $RI_\bZ(\bM_\Theta)$.
    %$[z] = [z_\bM] \in H^1(\bu \to W, \bZ \to \bM_\Theta)$. So
%    \[
  %  \gamma (\psi \psi_\bM^{-1}) = \gamma (\psi) \gamma( \psi_\bM^{-1}) = \psi \Ad(z(\gamma)) \Ad(z_\bM(\gamma))^{-1} \psi^{-1}
%    \]
 %   and $\Ad(z(\gamma)) \Ad(z_\bM(\gamma))^{-1} \in \Aut (\bM_\Theta)_{\overline{F}}$ so 
\end{proof}
\qed

\subsection{Representations of rigid inner twists} 
As in the previous section fix   $\bG$ quasisplit,   $\bZ = Z(\bG_\der)$,   maximal $F$-split torus $\bA_0$, $F$-Borel $\bB$ with $F$-Levi $\bM_0$ and based root system $\Delta_0 \subset \Sigma_0 \subset \afr_{\bM_0}^*$. %Note that a Levi of a quasisplit group is also quasisplit; in the case of a standard Levi $\bM_\Theta$ we can choose the Borel $\bB_\Theta = \bM_\Theta \cap \bB$. 

\begin{definition}
    A \emph{representation of a rigid inner twist of $\bG$ realised by $\bZ$} is $\dot{\pi}_1 = (\bG_1, \psi_1, z_1, \pi_1)$ where $(\bG_1, \psi_1, z_1) \in RI_\bZ(\bG)$  and $\pi_1$ is an irreducible representation of $\bG_1(F)$. 
    
    An isomorphism of representations of rigid inner twists is a triple $(f,g,h)$ consisting of an isomorphism of rigid inner twists $(f,g) \colon (\bG_1, \psi_1, z_1) \to (\bG_2, \psi_2, z_2)$, hence $z_2 \in [z_1] \in  H^1(\bu \to W, \bZ \to \bG)$, and an isomorphism $h \colon \pi_1 \to \pi_2 \circ f$ of $\bG_1$-representations. 
    
    The set of isomorphism classes of representations of rigid inner twists of $\bG$ realised by $\bZ$ is $\Pi^\rig(\bG, \bZ)$. The subset where $\pi$ is tempered is $\Pi^\rig_\temp(\bG, \bZ)$. %When $\bZ = \bZ(\bG_\der)$ we write simply  $\Pi^\rig(\bG)$ and $\Pi^\rig_\temp(\bG)$.
\end{definition}

%We call $(\bG', \psi,i_*(z)) \in RI_\bZ(\bG)$  a \emph{lift} of  %$(\psi(\bM_\Theta), \psi|_{\bM_\Theta} , z) \in RI_\bZ(\bG)$. 
%  $(\psi(\bM_\Theta), \psi|_{\bM_\Theta} , z) \in RI_\bZ(\bM_\Theta)$.
%The previous proposition shows every rigid inner twist of a standard Levi has a lift. In Lemma \ref{lemma: standard lift} we show the lift can always be chosen to be standard and in Lemma \ref{lemma: standard rep} we show the lift is unique up to isomorphism.

 It follows from \cite[Fact 5.1]{Kaletha2016Rigid} that $(\bG_1, \psi, z, \pi_1)$ and $(\bG_1, \psi, z, \pi_2)$ are isomorphic as representations of rigid inner twists of $\bG$ realised by $\bZ$ if and only if $\pi_1$ and $\pi_2$ are isomorphic representations of $ \bG_1(F)$. Observe also that
the class $[z] \in H^1(\bu \to W, \bZ \to \bG)$ is an invariant of the isomorphism class of $\dot \pi$,  determining the rigid inner twist.

\begin{proposition} \label{prop: rep of rigid lift to quasisplit}
  Let $\bG'$ be an $F$-group and $\pi$ an irreducible representation of $\bG'(F)$. Then there is a unique quasisplit $F$-group $\bG$ such that $\bG'$ and $\pi$ form $\dot \pi = (\bG', \psi,z, \pi) \in \Pi^\rig(\bG, \bZ). $ %, a representation of a rigid inner twist of $\bG$ realised by $\bZ = \bZ(\bG_\der)$.
\end{proposition}
\begin{proof}
     Every $F$-group $\bG'$ is an inner twist of a unique quasisplit $F$-group $\bG$.  From Lemma \ref{lemma: Zder has all RIz},  every inner twist of $\bG$ lifts to a rigid inner twist realised $\bZ = \bZ(\bG_\der)$. 
\end{proof}
\qed

%We can now rigidify the results of Section \ref{sec: Langlands class reps}.

\begin{definition}
    A \emph{lift} $[\bG', \psi, i_*(z), \pi']$ of $\dot \pi \in \Pi^\rig_\temp(\bM_\Theta, \bZ)$ consists of $(\bG', \psi, i_*(z)) \in RI_\bZ(\bG)$ with $z \in Z^1(\bu \to W,\bZ \to \bM_\Theta)$ and $\pi' \in \Pi_\temp(\psi(\bM_\Theta))$ such that
    $\dot \pi \cong (\psi(\bM_\Theta), \psi|_{\bM_\Theta}, z, \pi').$
      By Lemma \ref{lemma: parabolics and levis of RI} (1) the subgroups $\psi(\bP_\Theta)$ and $\psi(\bM_\Theta)$ are then an $F$-parabolic and $F$-Levi in $\bG'$.

    %A lift of $\dot \pi$
    The lift is \emph{standard} if $(\bG', \psi, i_*(z))$ is standard.
\end{definition}

\begin{lemma} \label{lemma: standard lift}
    Any $ \dot \pi = (\bM, \psi , z, \pi) \in \Pi_\temp^\rig(\bM_\Theta, \bZ)$ is isomorphic to some $\dot \pi' = (\psi'(\bM_\Theta), \psi'|_{\bM_\Theta} , z', \pi')$ for a standard  $(\bG', \psi', i_*(z')) \in RI_\bZ(\bG)$  with standard parabolic and Levi $\psi(\bP_\Theta) \supset \psi(\bM_\Theta)$, and $\pi' \in \Pi_\temp(\psi(\bM_\Theta))$. Hence every $\dot \pi \in \Pi^\rig_\temp(\bM_\Theta, \bZ)$ admits a standard lift.
\end{lemma}
\begin{proof}
By Proposition \ref{prop: standard reps RI} there is an isomorphism $(f,g) \colon (\bM, \psi , z) \to (\psi'(\bM_\Theta), \psi'|_{\bM_\Theta} , z')$. %By Lemma \ref{lemma: standard parabolic tower} (1) $\psi(\bP_\Theta) \subset \bG'$ is a standard parabolic with standard Levi $\psi(\bM_\Theta)$.
Then  $f \colon \bM(F) \to \psi(\bM_\Theta)(F)$ so letting $\pi' = \pi \circ f^{-1} \in \Pi_\temp(\psi(\bM_\Theta)$ gives $\dot \pi \cong \dot \pi'$.
\end{proof}
\qed

 %where $ (\psi(\bM_\Theta), \psi|_{\bM_\Theta} , z) \in RI_\bZ(\bM_\Theta)$ is restricted from 
%for a standard $(\bG', \psi, i_*(z)) \in RI_\bZ(\bG)$;  % so $\pi \in \Pi_\temp(\psi(\bM_\Theta)(F))$.  

\iffalse
We call $(\bG', \psi,i_*(z)) \in RI_\bZ(\bG)$  a \emph{lift} of  %$(\psi(\bM_\Theta), \psi|_{\bM_\Theta} , z) \in RI_\bZ(\bG)$. 
  $(\psi(\bM_\Theta), \psi|_{\bM_\Theta} , z) \in RI_\bZ(\bM_\Theta)$.
The previous proposition shows every rigid inner twist of a standard Levi has a lift. In Lemma \ref{lemma: standard lift} we show the lift can always be chosen to be standard and in Lemma \ref{lemma: standard rep} we show the lift is unique up to isomorphism.
\fi

\begin{lemma} \label{lemma: standard rep}
    %If $\dot \pi_1, \dot \pi_2$ are  standard representatives of $\dot \pi \in RI_\bZ(\bM_\Theta)$ then there is an  isomorphism 
      %be a representation of the rigid inner twist $ \in RI_\bZ(\bM_\Theta)$ 
    Suppose $ [\bG_1, \psi_1, i_*(z_1), \pi_1]$ and $\dot  [\bG_2, \psi_2, i_*(z_2), \pi_2] $ %have $\psi_i(\bM_\Theta), \psi_i(\bP_\Theta)$ defined over $F$ and
    are lifts of $\dot \pi  = (\bM, \psi, z, \pi) \in \Pi^\rig_\temp(\bM_\Theta, \bZ)$. %Then
    %\[
   % (\psi_1(\bM_\Theta), \psi_1|_{\bM_\Theta}, z_1|^{\bM_\Theta}) \cong (\psi_2(\bM_\Theta), \psi_2|_{\bM_\Theta}, z_2|^{\bM_\Theta}) \cong (\bM, \psi, z).
   % \]
    Then there is an  isomorphism
    \[
    (f,m) \colon (\bG_1, \psi_1, i_*(z_1)) \to (\bG_2, \psi_2, i_*(z_2))
    \]
    with $m \in \bM_\Theta(\overline{F})$, satisfying $f(\psi_1(\bP_\Theta)) = \psi_2(\bP_\Theta)$,  $f(\psi_1(\bM_\Theta)) = \psi_2(\bM_\Theta)$, and $\pi_1 \cong \pi_2 \circ f|_{\psi_1(\bM_\Theta)}$.
\end{lemma}
\begin{proof}
  Let $\dot \pi_i = (\psi_i(\bM_\Theta), \psi_i|_{\bM_\Theta}, z_i, \pi_i)$.  The composite $\dot \pi_1 \cong \dot \pi \cong \dot \pi_2$ gives an isomorphism $(f',m,h') \colon \dot \pi_1 \to \dot \pi_2$, that is,  an $F$-isomorphism $f' \colon \psi_1(\bM_\Theta) \to \psi_2(\bM_\Theta)$ and $m \in \bM_\Theta(\overline{F})$ giving isomorphism in $RI_\bZ(\bM_\Theta)$
    \[
    (f',m) \colon (\psi_1(\bM_\Theta), \psi_{1}|_{\bM_\Theta}, z_1) \to (\psi_2(\bM_\Theta), \psi_{2}|_{\bM_\Theta}, z_2)
    \]
    with $h' \colon \pi_1 \to \pi_2 \circ f'$,  $z_2 = m \cdot z_1$, and $f' \circ \psi_{1}|_{\bM_\Theta} = \psi_{2}|_{\bM_\Theta} \circ \Ad(m)$. So $f'$ extends to $ f = \psi_2 \circ \Ad(m) \circ \psi_1^{-1} \colon \bG_1 \to \bG_2$ which clearly remains $F$-rational, giving isomorphism in $RI_\bZ(\bG)$ % map $(\bG'_1, \psi_1, i_*(z_1)) \to (\bG'_2, \psi_2, i_*(z_2))$. 
    \[
    (f,m) \colon (\bG_1, \psi_{1}, i_*(z_1)) \to (\bG_2, \psi_{2}, i_*(z_2))
    \]
    mapping $f(\psi_1(\bM_\Theta)) = \psi_2(\bM_\Theta)$ and  $f(\psi_1(\bP_\Theta)) = \psi_2(\bP_\Theta)$.
\end{proof}
\qed

\begin{definition}
    A \emph{rigid standard triple} $(\Theta, \dot \pi, \nu)$ consists of a subset $\Theta \subset \Delta_0$,  %irreducible tempered representation of a rigid inner twist of $\bM_\Theta$ realised by $\bZ = \bZ(\bG_\der)$ 
     $ \dot \pi \in \Pi_\temp^\rig(\bM_\Theta, \bZ)$, %which we can assume is a standard representative, % $\dot \pi = (\psi(\bM_\Theta), \psi|_{\bM_\Theta}, z, \pi)$
       and a real parameter $\nu \in \afr_\Theta^{*+}$. The set of rigid standard triples is $\ST^\rig$.
\end{definition}

\begin{lemma} \label{lemma: construction Jrig}
 Fix $(\Theta, \dot \pi, \nu) \in \ST^\rig$ with  lift $[\bG', \psi, i_*(z), \pi]$. Then $\nu \circ \psi^{-1} \in \afr_{\psi(\bP_\Theta)}^{*+}$, and the isomorphism class of
 \[
 J^\rig(\Theta, \dot \pi, \nu) = \left(\bG' , \psi , i_*(z), J(\psi(\bP_\Theta) , \psi(\bM_\Theta),  \pi, \nu \circ \psi^{-1}) \right) \in \Pi^\rig(\bG, \bZ)
 \]
 does not depend on the lift.
\end{lemma}
\begin{proof}
First suppose the lift $[\bG', \psi, i_*(z), \pi]$ is standard. Then the first part is Lemma \ref{lemma: standard parabolic tower} (2), and then $J^\rig(\Theta, \dot \pi, \nu)$ exists by Lemma \ref{lemma: langlands class reps}. If the lift is not standard then by Lemma \ref{lemma: standard rep} there is an isomorphism $(f,m)$ of rigid inner to a standard lift and by Lemma \ref{f* positivity P} this transports positive cones.

Now suppose we have lifts $[\bG_i, \psi_i, i_*(z_i), \pi_i]$. By Lemma \ref{lemma: standard rep} there is an isomorphism $(f,m) \colon (\bG_1, \psi_1, i_*(z_1)) \to (\bG_2, \psi_2, i_*(z_2))$ with $m \in \bM_\Theta(\overline{F})$. Let $J_i = J(\psi_i(\bP_\Theta), \psi_i(\bM_\Theta, \pi_i, \nu_i)$ where $\nu_i = \nu \circ \psi_i^{-1}$. Then $\nu \circ \Ad(m) = \nu$ as $\nu$ is a character of $\bM_\Theta$ so by the definition of $f$
\[
    \nu_2 \circ f = \nu \circ \Ad(m) \circ \psi_1^{-1} = \nu  \circ \psi_1^{-1} = \nu_1.
    \]
    The conditions in Lemma \ref{lemma: standard rep} show $ J_2 \circ f \cong J_1$ so $(f, m, J_2 \circ f \cong J_1)$ is an isomorphism in $\Pi^\rig(\bG, \bZ)$.
\end{proof}
\qed

\begin{theorem}[Langlands classification for representations of rigid inner twists] \label{thm: Langlands class rep of RI}
    % Let $(\Theta, \dot \pi, \nu) \in\ST^\rig$.  Then  $\nind{P_\Theta}{G} (\pi \otimes \nu)  $ has a unique irreducible quotient $J(\Theta, \pi, \nu)$. %Every irreducible representation of $G$ has this form % for a unique standard  $P$. 
    % and if $J(P, \pi, \nu) \cong J(P', \pi', \nu')$ then $P = P$ and $\pi \otimes \nu \cong \pi' \otimes \nu'$. 
    There is a bijection
    \[
    \ST^\rig \to \Pi^\rig(\bG, \bZ), \qquad (\Theta, \dot \pi, \nu) \to J^\rig(\Theta, \dot \pi, \nu).
    \]
   % Furthermore the invariant $[z] \in H^1(\bu \to W, \bZ \to \bM_\Theta)$ of $\dot \pi$ to $[i_*(z)] \in H^1(\bu \to W, \bZ \to \bG)$
\end{theorem}
\begin{proof} 
    Let  $(\bG', \psi, z, \pi) \in \Pi^\rig(\bG, \bZ)$. We can suppose $(\bG', \psi, z) \in RI_\bZ(\bG)$ is standard. By  Lemma \ref{lemma: standard parabolic tower} (1) every standard parabolic in $\bG'$ has the form $\psi(\bP_\Theta)$ for some $\Theta \subset \Delta_0$ and so by Lemma \ref{lemma: langlands class reps}   $\pi = J(\psi(\bP_\Theta), \psi(\bM_\Theta), \pi', \nu')$ for some $\Theta \subset \Delta_0$, $\nu' \in \afr_{\psi(\bM_\Theta)}^{*+}$, and $\pi' \in \Pi_\temp(\psi(\bM_\Theta)(F))$. In this case $\psi(\bP_\Theta)$ and $\psi(\bM_\Theta)$ are defined over $F$  so by Lemma \ref{lemma: parabolics and levis of RI} (1) $z$ takes values in $\bM_\Theta(\overline{F})$.   By Lemma \ref{lemma: standard parabolic tower} (2) $\nu' = \nu \circ \psi^{-1}$ for some $\nu \in \afr_{\bM_\Theta}^{*+}$, so
    \[
    (\bG', \psi, z, \pi) = J^\rig(\Theta, \dot \pi', \nu)
    \] 
    with $\dot \pi' = (\psi(\bM_\Theta), \psi|_{\bM_\Theta},z|^{\bM_\Theta}, \pi') \in \Pi_\temp^\rig(\bM_\Theta, \bZ)$. Hence the map is surjective.

  Now we show injectivity.
Let $\dot \pi_i = (\psi_i(\bM_{\Theta_i}), \psi_i|_{\bM_{\Theta_i}}, z_i, \pi_i)$ and suppose $J^\rig(\Theta_1, \dot \pi_1, \nu_1) = J^\rig(\Theta_2, \dot \pi_2, \nu_2)$. By Lemmata \ref{lemma: standard lift} and \ref{lemma: construction Jrig} we can suppose the $[\bG_i, \psi_i, i_*(z_i), \pi]$ are standard lifts and by definition there is an isomorphism of rigid inner twists $(f,g) \colon (\bG_1, \psi_1, i_*(z_1)) \to (\bG_2, \psi_2, i_*(z_2))$ and an isomorphism 
    \[
    h \colon J(\psi_1(\bP_{\Theta_1}), \psi_1(\bM_{\Theta_1}), \pi_1, \nu_1 \circ \psi_1^{-1}) \to J(\psi_2(\bP_{\Theta_2}), \psi_2(\bM_{\Theta_2}), \pi_2, \nu_2 \circ \psi_2^{-1}) \circ f
    \]
    of $\bG_1$-representations.   As $f$ is an $F$-isomorphism, $f^{-1}(\psi_2(\bP_{\Theta_2}))$ is an $F$-parabolic in $\bG_1$ with $F$-Levi $f^{-1}(\psi_2(\bM_{\Theta_2}))$ so there is an $x \in \bG_1(F)$ conjugating these to a standard parabolic and Levi in $\bG_1$. So the $F$-isomorphism $f' = f \circ \Ad(x) \colon \bG_1 \to \bG_2$ has $f'^{-1}(\psi_2(\bP_{\Theta_2}))$ and $f'^{-1}(\psi_2(\bM_{\Theta_2}))$ standard in $\bG_1$. 
    Let $y = \psi_1^{-1}(x) \in \bG(\overline{F})$. By the final claim of Lemma~\ref{lemma: stable subgroup z-twisted action} $y \cdot i_*(z_1) = i_*(z_1)$, 
    and also $f' \circ \psi_1 = f \circ \psi_1 \circ \Ad( y) = \psi_2 \circ \Ad(gy)$ 
    so there is an isomorphism of rigid inner twists
    \[
    (f', gy) \colon  (\bG_1, \psi_1, i_*(z_1)) \to (\bG_2, \psi_2, i_*(z_2))
    \]
    with $f'^{-1}(\psi_2(\bP_{\Theta_2}))$ and $f'^{-1}(\psi_2(\bM_{\Theta_2}))$ standard in $\bG_1$ and also as $x \in \bG_1(F)$ there is an isomorphism  $J(\psi_1(\bP_{\Theta_1}), \psi_1(\bM_{\Theta_1}), \pi_1, \nu_1 \circ \psi_1^{-1}) \to J(\psi_2(\bP_{\Theta_2}), \psi_2(\bM_{\Theta_2}), \pi_2, \nu_2 \circ \psi_2^{-1})\circ f \circ \Ad(x)$.  
    %Letting $g' = \psi_2^{-1}(f(x))g$ gives an isomorphism of inner twists $(f',g') \colon (\bG_1, \psi_1) \to (\bG_2, \psi_2)$. Using the equivariance of Lemma \ref{lemma: inner twists are Gamma equivariant (twist)} it follows for  $y = \psi_2^{-1}(f(x))$ that 
    %\[
    %\psi_2(z_2(\gamma)\gamma(y) z_2(\gamma)^{-1}) = \gamma(\psi_2(y)) %= \gamma(f(x)) = f(x)
   % \]
   % as $f(x) \in \bG_2(F)$, and rearranging gives $z_2(\gamma)\gamma(y) z_2(\gamma)^{-1} = y$ and hence $y \cdot z_2 =z_2$. 
   So we may suppose $(f,g)$ is an isomorphism of rigid inner twists
    \[
    (f,g) \colon (\bG_1, \psi_1, i_*(z_1)) \to (\bG_2, \psi_2, i_*(z_2))
    \]
    with $f^{-1}(\psi_2(\bP_{\Theta_2})) $ and $f^{-1}(\psi_2(\bM_{\Theta_2}))$ standard in $\bG_1$. Then 
    \[
    J(\psi_1(\bP_{\Theta_1}), \psi_1(\bM_{\Theta_1}), \pi_1, \nu_1 \circ \psi_1^{-1}) \to J(\psi_2(\bP_{\Theta_2}), \psi_2(\bM_{\Theta_2}), \pi_2, \nu_2 \circ \psi_2^{-1}) \circ f
    \]
    as representations of $\bG_1(F)$ so by Lemma \ref{lemma: langlands class reps}   
    \[
    \pi_1  \cong \pi_2 \circ f|_{\psi_1(\bM_{\Theta_1})}, 
    \; \; \nu_1 \circ \psi_1^{-1} = \nu_2  \circ \psi_2^{-1} \circ f, \; \; f^{-1}(\psi_2(\bP_{\Theta_2})) = \psi_1(\bP_{\Theta_1}), \; \; f^{-1}(\psi_2(\bM_{\Theta_2})) = \psi_1(\bM_{\Theta_1}).
    \]
    %and by Lemma \ref{lemma: standard parabolic tower} %the standard parabolics in $\bG_1$ correspond to certain subsets of $\Delta_0$, and so b
 Now using $f^{-1}\circ \psi_2 = \psi_1 \circ  \Ad(g)^{-1}$  gives 
$\Theta_1  = \Theta_2 = \Theta$ as conjugate standard parabolics are equal, and so $g \in \bN_\bG(\bP_\Theta)(\overline{F}) \cap \bN_\bG(\bM_\Theta)(\overline{F}) = \bM_\Theta(\overline{F})$ hence 
    \[
    (f|_{\psi_1(\bM_\Theta)},g, \pi_1  \cong \pi_2 \circ f|_{\psi_1(\bM_\Theta)}) \colon (\psi_1(\bM_\Theta), \psi_1|_{\bM_\Theta}, z_1, \pi_1) \to (\psi_2(\bM_\Theta), \psi_2|_{\bM_\Theta}, z_2, \pi_2)
    \]
    is an isomorphism in $\Pi^\rig(\bM_\Theta, \bZ)$. Similarly $\nu_1 \circ \psi_1^{-1} = \nu_2 \circ \Ad(g) \circ \psi_1^{-1}$, and  $g \in \bM_{\Theta}(\overline{F}) $ so  %$\nu_2 \circ \Ad(g) = \nu_2$ so 
    $\nu_1 = \nu_2$.
    %By Lemma \ref{lemma: langlands class reps} $\psi_1(\bP_{\Theta_1})$ and $f^{-1}(\psi_2(\bP_{\Theta_2}))$ are conjugate and so by Lemma \ref{lemma: standard parabolic tower} $\Theta_1 = \Theta_2$, similarly $\pi_1 \otimes \nu_1 \cong \pi_2 \otimes \nu_2$ and $\nu_1 = \nu_2$. So From now on we write $\Theta$, $\pi$, $\nu$.   
\end{proof}
\qed

\subsection{Hermitian duals}
For $\dot \pi = (\bG', \psi, z, \pi) \in \Pi^\rig(\bG, \bZ)$ let 
\[
\dot \pi^h = (\bG', \psi, z, \pi^h) \in \Pi^\rig(\bG, \bZ).
\]
For $\Theta \subset \Delta_0$ and $\dot \pi_\bM = (\bM, \psi_\bM, z_\bM, \pi_\bM) \in \Pi_\temp^\rig(\bM_\Theta, \bZ)$ use equation (\ref{eq: rational Weyl group}) to choose a rational $n \in N_{\bG}(\bA_0)(F)$ lifting $w_0 w_\Theta $ and let
\[
{}^n \dot \pi_\bM = (\bM, \psi_\bM \circ \Ad(n)^{-1}, n \cdot z_\bM, \pi_\bM) \in \Pi_\temp^\rig(\bM_{\Theta^*}, \bZ).
\]
\begin{lemma} \label{lemma: n action of Pi rig}
    The map  $ \dot \pi \mapsto {}^n \dot \pi$ is a well-defined bijection $ \Pi^\rig(\bM_\Theta, \bZ) \to \Pi^\rig(\bM_{\Theta^*}, \bZ)$ independent of the choice of $n$.
\end{lemma}
\begin{proof}
Fix $\dot \pi = (\bM, \psi, z, \pi) \in \Pi^\rig(\bM_\Theta, \bZ)$.
  As $n \in \bG(F) $ is rational, $n \cdot z = \Ad(n) \circ z$ so $n \cdot z$ takes values in $\bM_{\Theta^*}(\overline{F})$ and $(\bM, \psi \circ \Ad(n)^{-1}, n \cdot z) \in RI_\bZ(\bM_{\Theta^*})$ so ${}^n \dot \pi \in \Pi^\rig(\bM_{\Theta^*})$.
An isomorphism $(f,m,h) \colon \dot \pi_1 \to \dot \pi_2$ is $(f,m) \colon (\bM'_1, \psi_1, z_1) \to (\bM'_2, \psi_2, z_2)$ and $h \colon \pi_1 \to \pi_2 \circ f$. The isomorphism of rigid inner twists
gives commuting diagram
\[
\begin{tikzcd}
    \bM_\Theta \arrow[r, "\psi_1"] \arrow[d,"\Ad(m)"'] & \bM_1' \arrow[d, "f"] \\
    \bM_\Theta \arrow[r, "\psi_2"'] & \bM_2'
\end{tikzcd}
\]
and conjugating the left side by $n$ shows there is an isomorphism
\[
(f,nmn^{-1}) \colon (\bM'_1, \psi_1 \circ \Ad(n)^{-1}, n \cdot z_1) \to (\bM'_2, \psi_2 \circ \Ad(n)^{-1} ,n \cdot z_2)
\]
giving isomorphism $(f, nmn^{-1}, h) \colon  {}^n \dot \pi_1 \to {}^n\dot \pi_2$, hence this map is well defined on isomorphism classes in $\Pi^\rig(\bM_\Theta, \bZ)$.
The inverse is given the same construction with $n^{-1}$. The choice of $n$ is up to an element $t \in \bM_0(\overline{F}) \subset \bM_\Theta(\overline{F})$ and a similar argument shows there is an isomorphism $(\id, t, \id) \colon  \dot \pi \to {}^t \dot \pi$ in $\Pi^\rig(\bM_\Theta)$.
\end{proof}
\qed

\begin{proposition} \label{prop: + simple RI}
Let $(\Theta, \dot \pi, \nu) \in \ST^\rig$ and $n \in N_{\bG}(\bA_0)(F)$ lift $w_0 w_\Theta $. Then
    \[
    J^\rig(\Theta, \dot \pi, \nu)^h = J^\rig({\Theta^*} , {}^n \dot \pi, -w_0\nu).
    \]
\end{proposition}
\begin{proof}
    %Let $\dot \pi = (\psi(\bM_\Theta), \psi|_{\bM_\Theta} , z, \pi)$  so 
    By Lemma \ref{lemma: standard lift} $\dot \pi$ has  a standard lift giving
    \[
    J^\rig(\Theta, \dot \pi, \nu) = \left(\bG' , \psi , i_*(z), J(\psi(\bP_\Theta) , \psi(\bM_\Theta) , \pi, \nu \circ \psi^{-1}) \right).\] % and $\bM' = \psi(\bM_\Theta)$. 
    %Then 
    %\[
    %J^\rig(\Theta, \dot \pi, \nu)^h = (\bG', \psi, z, J(\psi(\bP_\Theta) , \pi, \nu \circ \psi^{-1})^h).
    %\]
     %Lemmata \ref{lemma: standard parabolic tower}, and the  
     Lemma \ref{lemma: rigid opposite parabolics} and the proof of Proposition \ref{prop: + of simple}   give
     \[
     J(\psi(\bP_\Theta) , \psi(\bM_\Theta) , \pi, \nu \circ \psi^{-1})^h =J(\psi(\bP_{\Theta}^{\op})  , \psi(\bM_\Theta), \pi, - \nu \circ \psi^{-1}). 
     \]
     By Lemma \ref{lemma: opposite parabolic} $\Ad(n) (\bP_{\Theta}^{\op}) = \bP_{\Theta^*}  $ so letting $\psi' = \psi \circ  \Ad(n)^{-1}$ gives $\psi'(\bP_{\Theta^*}) = \psi(\bP_{\Theta}^{\op})$ and $\psi'(\bM_{\Theta^*}) = \psi(\bM_{\Theta})$.
     As $n \in \bG(F) $, $n \cdot z = \Ad(n) \circ z$ and
     \[
     (\id, n) \colon (\bG', \psi, i_*(z)) \to (\bG', \psi', i_*(n \cdot z))
     \]
      is an isomorphism in $RI_\bZ(\bG)$. Combining this isomorphism with the identity on representations above gives isomorphism 
      \[
     J^\rig(\Theta, \dot \pi, \nu)^h = (\bG', \psi', i_*(n \cdot z), J(\psi'(\bP_{\Theta^*}) , \psi'(\bM_{\Theta^*}),  \pi, - \nu \circ \psi^{-1})) .
      \]

      Now ${}^n \dot \pi = (\psi'(\bM_{\Theta^*}), \psi'|_{\bM_{\Theta^*}}, n \cdot z, \pi)  $ and by Lemma~\ref{lemma: w0 on afr+}  $-w_0\nu =  -\nu \circ \Ad(n)^{-1} \in \afr_{\Theta^*}^{*+}$ so $(\Theta^*, {}^n \dot \pi, -w_0\nu) \in \ST^\rig$ and  $ -w_0\nu \circ \psi'^{-1}  = -\nu \circ \psi^{-1}$. 
      We can therefore construct $J^\rig (\Theta^*, {}^n \dot \pi, -w_0\nu)$,  %The proof of Lemma \ref{lemma: Jrig independence} shows this is independent of the choice of lift of $(\psi'(\bM_{\Theta^*}), \psi'|_{\bM_{\Theta^*}}, n \cdot z)$ so we may use the nonstandard $(\bG', \psi', i_*(n \cdot z)) \in RI_\bZ(\bG)$ to construct $ J^\rig (\Theta^*, {}^n \dot \pi, -w_0(\nu))$. By Lemma \ref{lemma: W(Theta) action trivial} 
    and 
     % \[
     % -w_0(\nu) = -w_0w_\Theta(\nu) = -\nu \circ \Ad(n)^{-1}
    %  \]
    %  hence 
   %  $ -w_0(\nu) \circ \psi'^{-1}  = -\nu \circ \psi^{-1}$, so
      \[
      J^\rig (\Theta^*, {}^n \dot \pi, -w_0(\nu)) = (\bG', \psi', i_*(n \cdot z), J(\psi'(\bP_{\Theta^*}) ,\psi'(\bM_{\Theta^*}),  \pi, - w_0\nu \circ \psi'^{-1})) = J^\rig(\Theta, \dot \pi, \nu)^h.
      \]
\end{proof}
\qed

%HERE
\section{Enhancements} \label{sec: enhancements}
Throughout this section $\bG$ is quasisplit so $\bP_0(\overline{F}) = \bB(\overline{F})$ and $\bT(\overline{F}) = \bM_0(\overline{F})$. . % and $\bZ = \bZ(\bG_\der)$.

\subsection{Kaletha's setup}
Recall $\bA_0$ is a fixed maximal $F$-split torus and its centraliser $\bT = \bZ(\bA_0)$ is a torus containing $\bZ(\bG)$. 
Let $\bZ \subset \bZ(\bG)$ be a finite central $F$-subgroup and let $\overline{\bG} = \bG / \bZ$, $\overline{\bM_\Theta} = \bM_\Theta / \bZ$. Then   $\bG \to \overline{\bG}$ is an isogeny so the Levi subgroups are compatible, that is, $\overline{\bT} $ is a torus in $\overline{\bG}$ and in general $\overline{\bM_\Theta} = \overline{\bM}_\Theta$ for any $\Theta \subset \Delta_0$.

Fix a pinning $(\overline{B}^\vee ,\overline{T}^\vee, \{\overline{X}_\alpha \colon \alpha \in \Delta \})$ on the dual group  $\overline{G}^\vee$ such that the $\Gamma$-equivariant isogeny $(\bG, \bM_0) \to (\overline{\bG}, \overline{\bM}_0)$ dualises to a $\Gamma$-equivariant isogeny of pinned groups
\begin{equation} \label{eq: Kaletha dual}
    p \colon \overline{G}^\vee \to \Gv.
\end{equation}
By considering root subgroups it follows that $p^{-1}(M_\Theta^\vee) = \overline{M}^\vee_{\Theta}$, that is, $p^{-1}(M_\Theta^\vee)$ is the standard Levi of $\overline{G}^\vee$ associated to $\widetilde{\Theta}^\vee$. Furthermore the restriction of the isogeny $\bM_\Theta \to \overline{\bM}_\Theta$ dualises to the restriction $p \colon \overline{M}^\vee_{\Theta} \to  M_\Theta^\vee $.

The  following is standard.
\begin{lemma} \label{lemma: isogeny preserves Z}
    The isogeny $p$ satisfies $Z(\overline{M}_\Theta^\vee) = p^{-1}(Z(M_\Theta^\vee))$.
\end{lemma}
\begin{proof}
   For any $x \in p^{-1}(Z(M_\Theta^\vee))$ and $y \in \overline{M}_\Theta^\vee$, the image of the commutator is $p(x y x^{-1} y^{-1}) = 1$ so $x y x^{-1} y^{-1} \in \ker p$. This kernel is finite and  $\overline{M}_\Theta^\vee$ is connected so the continuous map $y \mapsto x y x^{-1} y^{-1} $ is constant. Hence the image of the commutator map is trivial so
    $Z(\overline{M}_\Theta^\vee) = p^{-1}(Z(M_\Theta^\vee))$.
\end{proof}
\qed

Let
\[
Z(\overline{M}_\Theta^\vee)^+ = p^{-1}(Z(M_\Theta^\vee)^\Gamma).
\]
By Lemma \ref{lemma: isogeny preserves Z} this agrees with Kaletha's definition \cite[\S5.3]{Kaletha2016Rigid}, where the preimage is taken in $Z(\overline{M}_\Theta^\vee)$. It is Zariski-closed in $\overline{M}_\Theta^\vee$ and there is an inclusion 
\begin{equation}
i^\vee \colon Z(\overline{G}^\vee)^+ \subset Z(\overline{M}_\Theta^\vee)^+. \label{eq: ZG+}
\end{equation}

\begin{lemma} \label{lemma: sigma  central isogeny}
    The compact real forms associated to the pinnings on $\overline{G}^\vee$ and $\Gv$ commute with $p$. Furthermore for every $\Theta \subset \Delta_0$ the compact real form on $\overline{G}^\vee$ restricts to a compact real form on $\overline{M}_\Theta^\vee$ preserving $Z(\overline{M}_\Theta^\vee)^+$.
\end{lemma}
\begin{proof}
    By Lemma \ref{lemma: isogenous pinnings commute} the isogeny $p$ commutes with the compact real forms associated to the pinnings. By construction the compact real form preserves standard Levis, so  restrict to compact real forms on standard Levis by Proposition \ref{prop: Zariski}. As $\sigma$ is an automorphism commuting with the action of $\Gamma$ it preserves $Z(M_\Theta^\vee)^\Gamma$. As $\sigma$ commutes with $p$ it follows  that $\sigma$ preserves $Z(\overline{M}_\Theta^\vee)^+$.
\end{proof}
\qed

Kaletha \cite[3.2]{Kaletha2016Rigid} defines a category $\R$ whose objects are $F$-monomorphisms $\bZ' \to \bZ(\bG')$ where $\bG'$ is a connected reductive group and $\bZ'$ is a finite multiplicative group. Write $[\bZ' \to \bG']$ for this object.
 The morphisms are pairs of $F$-homomorphisms $\bZ' \to \bZ''$ and $\bG' \to \bG''$ such that the square 
\[
\begin{tikzcd}
\bZ'  \arrow[r] \arrow[d ] &\bZ''  \arrow[d] \\
\bG' \arrow[r]               & \bG''
\end{tikzcd}
\]
commutes. %We are interested in the case when $\bZ \subset \bZ(\bG)$ is fixed. 
Every morphism in $\R$ is determined by its map $\bG' \to \bG''$.
There is a functor
\[
\R \to \mathrm{FinAbGrp}, \qquad [\bZ \to \bG] \mapsto \Hom(\pi_0(Z(\overline{G}^\vee)^+), \Q / \Z).
\]
where $Z(\overline{G}^\vee)^+$ is defined relative to the pair $\bG, \bZ$ \cite[5.3]{Kaletha2016Rigid}. 
%mapping $f \colon (\bZ' \to \bZ(\bG')) \to (\bZ'' \to \bZ(\bG''))$ to 
%\[ 
%\Hom(\pi_0(Z(\overline{G}^\vee)^+), \Q / \Z) \to \Hom(\pi_0(Z(\overline{M_\Theta}^\vee)^+), \Q / \Z), \qquad \rho \mapsto \rho \circ f^\vee
%\]
%where $f^\vee \colon \pi_0(Z(\overline{G}^\vee)^+ \to \pi_0(Z(\overline{M_\Theta}^\vee)^+) $ is the inclusion.
%\begin{lemma}
%    The functor  
%    \[
%\R \to \mathrm{FinAbGrp}, \qquad (\bZ' \to \bZ(\bG')) \mapsto \Hom(\pi_0(Z(\overline{G}^\vee)^+), \Q / \Z)
%\]
% associates the morphism $(\bZ \to \bZ(\bM_\Theta)) \to (\bZ \to \bZ(\bG))$ to the inclusion $Z(\overline{G}^\vee)^+ \subset Z(\overline{M}_\Theta^\vee)^+$. 
%\end{lemma}

\begin{lemma}[{\cite[Corollary 5.4]{Kaletha2016Rigid}}] \label{lemma: kaletha pairing}
    There is a perfect pairing
    \[
    H^1(\bu \to W , \bZ \to \bG) \otimes \pi_0(Z(\overline{G}^\vee)^+) \to \Q / \Z
    \]
    functorial in $[\bZ \to \bG] \in \R$.
\end{lemma}

 Exponentiating this pairing gives a bijection
 \begin{equation} \label{eq: Kaletha}
      H^1(\bu \to W , \bZ \to \bG) \to \Hom( \pi_0(Z(\overline{G}^\vee)^+), \C^\times), \qquad [c] \mapsto \chi_{[c]}
 \end{equation}
functorial in $[\bZ \to \bG] \in \R$. %The definition of funtoriality is not made explicit; \cite[3.2]{Kaletha2016Rigid} states that the functor $(\bZ \to \bZ(\bG)) \mapsto $

Kaletha's functor $[\bZ \to \bG] \mapsto H^1(\bu \to W , \bZ \to \bG)$ acts on morphisms as described in Lemma \ref{lemma: f*} \cite[3.2]{Kaletha2016Rigid}. However it
is not clear to the author that the functor $[\bZ \to \bG] \mapsto \Hom(\pi_0(Z(\overline{G}^\vee)^+), \Q / \Z)$ defined in \cite[5.3]{Kaletha2016Rigid} acts on morphisms in the obvious way, although this appears accepted in the literature. We   sketch a  proof. %\marginpar{\raggedright Is this acceptable? (I'm guessing it's better not to cite the papers that use the result without proof??)}

\begin{lemma} \label{lemma: functor}
    There is a morphism in $\R$ from $[\bZ \to \bM_\Theta]$ to $[\bZ \to \bG]$ determined by $i \colon \bM_\Theta \to \bG$, and corresponding morphisms 
    \[
    [i_*] \colon  H^1(\bu \to W , \bZ \to \bM_\Theta) \to  H^1(\bu \to W , \bZ \to \bG)
    \]
   given by Lemma \ref{lemma: f*},  and
    \begin{equation} \label{eq: iv}
       \Hom( \pi_0(Z(\overline{M_\Theta}^\vee)^+), \C^\times) \to \Hom( \pi_0(Z(\overline{G}^\vee)^+), \C^\times), \quad \chi_{[c]} \to \chi_{[i_*(c)]} = \chi_{[c]} \circ \pi_0(i^\vee)
    \end{equation}
    where $i^\vee  \colon Z(\overline{G}^\vee)^+ \subset Z(\overline{M}_\Theta^\vee)^+$ is the inclusion.
\end{lemma}
%\begin{proof}
%   The finite central subgroup $\bZ \subset \bZ(\bG)$ is contained in every standard Levi $\bM_\Theta$.
%\end{proof}
\begin{proof}
    The finite central subgroup $\bZ \subset \bZ(\bG)$ is a central subgroup of every standard Levi $\bM_\Theta$ so $i \colon \bM_\Theta \to \bG$ determines a morphism in $\R$.
    We  sketch the construction of the associated morphism $i^* \colon \Hom( \pi_0(Z(\overline{M_\Theta}^\vee)^+), \C^\times) \to \Hom( \pi_0(Z(\overline{G}^\vee)^+), \C^\times)$.  
    
Let $\mathcal T \subset \R$ be the full subcategory  whose objects are  $[\bZ \to \bS]$ where $\bS$ is a torus. Let $\overline{\bS} = \bS / \bZ$ and $\overline Y = X_*(\overline \bS)$. Let $I \subset \Z(\Gamma_{E/F})$ be the augmentation ideal where $E/F$ is an extension over which $\bS$ splits. The quotient $\overline{Y}_+ = \overline{Y}/IY$ is independent of  $E$ \cite[4.1]{Kaletha2016Rigid}. Its torsion subgroup is $\overline{Y}_{+,\tor}$.
This determines  a map
\[
\overline{Y}_{+,\tor} \colon \mathcal T \to \mathrm{FinAbGrp}.
\]
A morphism $f \colon [\bZ \to \bS] \to [\bZ' \to \bS']$ gives   $f \colon  \overline{\bS} \to  {\overline{\bS'}}$ and hence an induced map $f_* \colon X_*(\overline{\bS}) \to X_*(\overline{\bS'})$. This makes $\overline{Y}_{+,\tor}$ functorial. Kaletha extends this to a functor
\[
\overline{Y}_{+,\tor} \colon \mathcal R \to \mathrm{FinAbGrp}
\]
as follows: For $[\bZ \to \bG] \in \R$ let $\bS \subset \bG$ be a maximal torus. Then (via \cite[Proof of Proposition 5.3]{Kaletha2016Rigid})
\[
\overline{Y}_{+,\tor}([\bZ \to \bG]) = \left[ \frac{X_*(\overline{\bS}) }{I X_*(\bS) + X_*(\bS_\scon)} \right]_\tor
\]
where $\bS_\scon$ is a maximal torus in $\bG_\scon$ mapping to $\bS$ under $\bG_\scon \to \bG$.
A morphism $f \colon [\bZ \to \bG] \to [\bZ' \to \bG']$ restricts to $f \colon [\bZ \to \bS] \to [\bZ' \to \bS']$ where $\bS \subset \bG$ and $\bS' \subset \bG'$ are maximal tori with $f(\bS) \subset \bS'$. The induced map $f_*$ gives 
\[
\overline{Y}_{+,\tor}(f) \colon \overline{Y}_{+,\tor}([\bZ \to \bG]) \to \overline{Y}_{+,\tor}([\bZ' \to \bG']).
\]

Finally, dualising gives  
$
\frac{X_*(\overline{\bS}) }{I X_*(\bS) + X_*(\bS_\scon)} \cong \Hom(Z(\overline{\bG}^\vee)^+, \C^\times)
$
and so taking torsion elements gives
\[
\overline{Y}_{+,\tor}([\bZ \to \bG]) \cong \Hom(\pi_0(Z(\overline{\bG}^\vee)^+), \C^\times).
\]
 Hence the functor $[\bZ \to \bG] \to \Hom(\pi_0(Z(\overline{\bG}^\vee)^+), \C^\times)$ sends a morphism $f \colon \bG \to \bG'$ to $(\pi_0(f^\vee))_* \colon \chi \mapsto \chi \circ \pi_0(f^\vee)$.
  %  By  there is an identification %of functors $\R \to \mathrm{Set}$   
  %  \[
  %  \overline{Y}_{+,\tor} (\bZ \to \bZ(\bG)) \to \Hom( \pi_0(Z(\overline{G}^\vee)^+), \C^\times)
 %   \]
 %   functorial in $\R$. 
\end{proof}
\qed
    
\subsection{Enhanced L-parameters}

Let $\Theta \subset \Delta_0$.
 For $\phi \in [\phi]_\Theta \in \Phi(\bM_\Theta)$ 
let 
 \[
 S_\phi(\bM_\Theta) = Z_{M_\Theta^\vee}( \im \phi)
 \]
 be the centraliser in $M_\Theta^\vee$ of $\im \phi$.  This 
 is  a reductive subgroup of $M_\Theta^\vee$ \cite[\S6.2]{taibi} containing $Z(M_\Theta^\vee)^{\Gamma}$ as a closed normal central subgroup. Following \cite[\S5.4]{Kaletha2016Rigid} let
 \[
 S_\phi^+(\bM_\Theta) = p^{-1}(S_\phi(\bM_\Theta)), \qquad \cS_\phi^+(\bM_\Theta) = \pi_0( S_\phi^+(\bM_\Theta))
 \]
where $p \colon \overline{G}^\vee \to \Gv$. The first is reductive and the second is finite. %Kaletha observes that in general $\cS_\phi^+(M_\Theta)$ will not agree with the $\cS$-groups introduced by Arthur \cite{arthurLpackets}.
Note the subgroups $Z(\overline{G}^\vee)^+ \subset Z(\overline{M}_\Theta^\vee)^+$ of equation (\ref{eq: ZG+}) are $\sigma$-stable and by the proof of Lemma \ref{lemma: isogeny preserves Z} %$Z(\overline{M}_\Theta^\vee)^+  \subset p^{-1}(Z(M_\Theta^\vee))$ hence
\[
Z(\overline{G}^\vee)^+ \subset Z(\overline{M}_\Theta^\vee)^+  \subset  Z(S_\phi^+(\bM_\Theta)).
\]

An irreducible complex representation $\rho \in \Irr \cS_\phi^+(M_\Theta)$ is an \emph{enhancement} of $\phi$. Let $\rho$ be an enhancement of $\phi$ and inflate to $S_\phi^+(\bM_\Theta)$.
%The identity component $(Z(\overline{M}_\Theta^\vee)^+)^\circ$ has connected image in $\cS_\phi^+(M_\Theta)$, hence 
The restrictions of $\rho$ to $Z(\overline{M}_\Theta^\vee)^+$ and $Z(\overline{G}^\vee)^+ $ factor through the component group. %Similarly for $(Z(\overline{G}^\vee)^+ )^\circ$.
Hence $Z(\overline{G}^\vee)^+$ and $Z(\overline{M}_\Theta^\vee)^+$   act on enhancements of $\phi$ by characters $\chi_\rho^\bG \in \Hom( \pi_0(Z(\overline{G}^\vee)^+), \C^\times)$ and $\chi_\rho^{\bM_\Theta} \in \Hom(\pi_0(Z(\overline{M}_\Theta^\vee)^+), \C^\times)$ of their component groups, with 
\[
\chi_\rho^\bG = \chi_\rho^{\bM_\Theta} \circ \pi_0(i^\vee)
\]
as in equation (\ref{eq: iv}). By equation (\ref{eq: Kaletha}) there are unique $[c] \in H^1(\bu \to W , \bZ \to \bM_\Theta)$ and $[d] = [i_*(c)] \in H^1(\bu \to W , \bZ \to \bG)$ such that $\chi_\rho^{\bM_\Theta} = \chi_{[c]}$  and $\chi_\rho^\bG = \chi_{[d]}$.
    For $[d]_\bG \in H^1(\bu \to W , \bZ \to \bG)$ let 
    \[
    \Irr(\cS_\phi^+(\bM_\Theta), {[d]}_\bG ) = \{\rho \in \Irr(\cS_\phi^+(\bM_\Theta)) :  \chi_\rho^{\bG} = \chi_{[d]_\bG} \}  \qquad
    \]
    and for $[c]_{\bM_\Theta} \in H^1(\bu \to W , \bZ \to \bM_\Theta)$ let
    \[ \Irr(\cS_\phi^+(\bM_\Theta), [c]_{\bM_\Theta} ) = \{ \rho \in \Irr(\cS_\phi^+(\bM_\Theta)) : \chi_\rho^{\bM_\Theta} = \chi_{[c]_{\bM_\Theta}} \}.
    \]
  
The next lemma shows that the map 
$[c]_{\bM_\Theta} \mapsto  \Irr(\cS_\phi^+(\bM_\Theta), [c]_{\bM_\Theta} )$
factors through
$[i_*] \colon H^1(\bu \to W , \bZ \to \bM_\Theta)  \to
H^1(\bu \to W , \bZ \to \bG)$
%\Irr(\cS_\phi^+(M_\Theta), [c]_{M_\Theta} ) =\Irr(\cS_\phi^+(M_\Theta), [i_*(c)]_{G} ),
and so may drop the subscripts.

\begin{lemma} \label{lemma: central characters of irr levi exchange}
  There is an equality \[
\Irr(\cS_\phi^+(\bM_\Theta), [c]_{\bM_\Theta} ) =\Irr(\cS_\phi^+(\bM_\Theta), [i_*(c)]_{\bG} ),
\]
    and if $\Irr(\cS_\phi^+(\bM_\Theta), {[d]}_\bG ) $ is nonempty then ${[d]}_\bG$ is in the image of $[i_*]$, that is, $\bM_\Theta$ transfers to $[d]_\bG \in H^1(\bu \to W , \bZ \to \bG)$.
\end{lemma}
\begin{proof}
Clearly $\Irr(\cS_\phi^+(\bM_\Theta), [c]_{\bM_\Theta} ) \subset \Irr(\cS_\phi^+(\bM_\Theta), [i_*(c)]_{\bG} )$. For the converse if $\rho \in \Irr(\cS_\phi^+(\bM_\Theta), [i_*(c)]_{\bG} )$ and $Z(\overline{M}_\Theta^\vee)^+$ acts by the character $\chi_{[c']_{\bM_\Theta}}$ then  by Lemma \ref{lemma: functor}
\[
\chi_{[i_*(c)]_{\bG}} =  \chi_{[c']_{\bM_\Theta}} \circ \pi_0(i^\vee) = \chi_{[i_*(c')]_{\bG}}.
\]
By Lemma \ref{[lemma: image of i* transfer]} $[c]_{\bM_\Theta} = [c']_{\bM_\Theta}$. %The second claim is Lemma \ref{[lemma: image of i* transfer]}.
   For the second claim, let $\rho \in \Irr(\cS_\phi^+(\bM_\Theta), {[d]_\bG})$. Then $\chi_{[d]} = \chi_\rho^{\bG} = \chi_\rho^{\bM_\Theta} \circ \pi_0(i^\vee)$ so $[d]$ is in the image of $[i_*]$. 
\end{proof}
\qed

\begin{corollary}
There is a decomposition
\[
    \Irr \cS_\phi^+(\bM_\Theta)  = \bigsqcup_{[c] \in H^1(\bu \to W , \bZ \to \bM_\Theta)} \Irr \left(\cS_\phi^+(\bM_\Theta), [c] \right).
\]
\end{corollary}

For $g \in M_\Theta^\vee$ let  $\overline{g} \in p^{-1}(g)$. As $\ker p$ is central, $\Ad(\overline{g}) \in \Aut \overline{M}_\Theta^\vee$ is independent of the choice of $\overline{g}$. % and $p \circ \Ad(\overline{g}) = \Ad(g) \circ p$. 

\begin{lemma}  \label{lemma: pi0Adg}
Let ${}^g \phi \in [\phi]_{\bM_\Theta}$ for $g \in M_\Theta^\vee$. Then $\Ad(g) \colon   S_\phi(\bM_\Theta) \cong S_{{}^g \phi}(\bM_\Theta)$
    %Up to isomorphism $S_\phi(M_\Theta)$ is independent of the choice of $\phi \in [\phi]_\Theta$. Furthermore for $\phi'  \in [\phi]_\Theta$  
    and if ${}^g \phi = {}^{g'} \phi$ for $g' \in M_\Theta^\vee$ then $\Ad(g^{-1}) \Ad(g')$ is an inner automorphism of $S_\phi(\bM_\Theta)$. 
    
    Similarly for $\Ad(\overline{g}) \colon   S_\phi^+(\bM_\Theta) \cong S_{{}^g\phi}^+(\bM_\Theta)$. This isomorphism fixes $Z(\overline{G}^\vee)^+$ and $Z(\overline{M}_\Theta^\vee)^+$ pointwise and descends to an isomorphism
    \[
    \pi_0(\Ad(\overline{g})) \colon   \cS_\phi^+(\bM_\Theta) \cong \cS_{{}^g\phi}^+(\bM_\Theta).
    \]
    If ${}^g\phi = {}^h\phi$ then the  induced maps coincide modulo inner automorphism.
 %   \[
 %\Ad(g') \colon   S_\phi(M_\Theta) \cong S_{{}^g\phi}(M_\Theta)
 %   \]
 %for $g' \in M_\Theta^\vee$   is unique 
\end{lemma}
\begin{proof}
%  Let $\phi'= {}^g \phi$.  An isomorphism $S_\phi(M_\Theta) \to S_{\phi'}(M_\Theta)$ is $\Ad(g)$. %This stabilises $Z(G^\vee)^{\Gamma}$ and is continuous hence descends to $\overline{S_\phi(G)}$ and $\cS_\phi(G)$.
    If ${}^g \phi  = {}^{g'} \phi $ then ${}^{g^{-1}g'} \phi = \phi$ so $g^{-1}g' \in  Z_{M_\Theta^\vee}(\im \phi) = S_\phi(\bM_\Theta)$. The second statement now follows from $p \circ \Ad(\overline{g}) = \Ad(g) \circ p$ and  $Z(\overline{G}^\vee)^+ \subset Z(\overline{G}^\vee) = p^{-1} (Z(G^\vee))$  by Lemma \ref{lemma: isogeny preserves Z} so this is fixed pointwise by conjugation. The third statement follows from functoriality of $\pi_0$ \cite[Proposition 2.37a]{Milne_2017} 
\end{proof}
 \qed

 Fix $[\phi] \in \Phi(M_\Theta)$ and $[c] \in H^1(\bu \to W , \bZ \to \bM_\Theta)  \cup
H^1(\bu \to W , \bZ \to \bG)$. The previous lemma shows that  $M_\Theta^\vee$ acts on the set of pairs $(\phi, \rho)_\Theta$ where $\rho \in \Irr (\cS_\phi^+(\bM_\Theta),[c])$ is taken up to isomorphism via
    \[
    g \cdot (\phi, \rho)_\Theta = ({}^g\phi, \rho \circ \pi_0(\Ad(\overline{g})^{-1}))_\Theta.
    \]
An \emph{enhanced L-parameter} $[\phi, \rho]_\Theta$ is the $ M_\Theta^\vee$-orbit of a pair $ (\phi, \rho)_\Theta$. Write $\mathcal E(\bM_\Theta) $ for the set of enhanced L-parameters, $\mathcal E_\bdd (\bM_\Theta)$ for the subset associated to bounded L-parameters, and 
\[
\mathcal E_{[\phi]_\Theta}(\bM_\Theta) = \{[\phi,\rho]_\Theta : \rho \in \Irr \cS_\phi^+(\bM_\Theta) \}, \qquad \mathcal E_{[\phi]_\Theta}(\bM_\Theta,{[c]}) = \{[\phi,\rho]_\Theta :  \rho \in \Irr (\cS_\phi^+(\bM_\Theta),[c])\}.
\]

\begin{corollary} \label{cor: enhancement bijection}
    The map $\rho \mapsto [\phi, \rho]_\Theta$  is a bijection $\Irr \cS_\phi^+(\bM_\Theta) \to   \mathcal E_{[\phi]_\Theta}(\bM_\Theta)$ restricting to a bijection $\Irr (\cS_\phi^+(\bM_\Theta),[c]) \to \mathcal E_{[\phi]_\Theta}(\bM_\Theta, [c]) $. %A class $[\phi,\rho]_\Theta$ has a well-defined character $\chi_[\rho]^G = \chi_\rho^G$ for any representative $\rho$.
\end{corollary}
%\begin{proof}
%    Follows from Lemma \ref{lemma: pi0Adg}.
%\end{proof}
%\qed

\begin{corollary}
    There is a decomposition
    \[
    \mathcal E_{[\phi]_\Theta}(\bM_\Theta) =  \bigsqcup_{[c] \in H^1(\bu \to W, \bZ \to \bM_\Theta)}  \mathcal E_{[\phi]}(\bM_\Theta, {[c]}).
    \]
\end{corollary}

\subsection{Induction of enhancements}

    \begin{lemma} \label{lemma: ind enh}
Let $\phi = i_\Theta \circ (\phi_c)_{z(\nu)} \in [\phi] \in \Phi(\bG)$ be a standard representative of $j(\Theta, [\phi_c], \nu)$.    Then
\[
S_{\phi}(\bG)  = S_{\phi_c}(\bM_\Theta),  \quad S_{\phi}^+(\bG)  = S_{\phi_c}^+(\bM_\Theta).
\]
%so these groups are stable under $\sigma$. 
The same holds for $\phi' = i_\Theta \circ (\phi_c)_{z(-\nu)}$
%Furthermore $\sigma$ descends to the identity map $\pi_0(\sigma) = \id$ on   %$\pi_0(S_\phi(G))$ and  
%\[
%{\cS}_\phi^+(G) = \cS_{\phi_c}^+(M_\Theta).
%\]
\end{lemma}
\begin{proof}
%We may suppose $\phi = i_\Theta \circ (\phi_c)_{z(\nu)}$ so $\im \phi \subset {}^LM_\Theta$. 
By definition $\phi(\Frob) = \phi_c(\Frob)z(\nu) \in \im \phi$ and as $z(\nu)\in Z({}^LM_\Theta)_\hyp^0$ these factors commute. Furthermore by \cite[5.2 Lemma]{SilZink} $\phi_c(\Frob)$ is elliptic, so this is the polar decomposition of
$\phi(\Frob)$. By
\cite[6.1 Proposition]{SilZink}
$Z_{\LG}(z(\nu)) = {}^LM_\Theta$
hence
$
Z_{\Gv}(z(\nu)) = M_\Theta^\vee.
$ 
By \cite[Lemma 2.1]{AntorOkada}
\[
Z_{\Gv}(\phi(\Frob)) \subset Z_{\Gv}(\phi_c(\Frob)) \cap Z_{\Gv}(z(\nu))
\]
so 
$
S_\phi(\bG) \subset S_{\phi_c}(\bM_\Theta).
$
Conversely $S_{\phi_c}(\bM_\Theta) \subset M_\Theta^\vee = Z_{\Gv}(z(\nu))$ so from the definition of $\phi = i_\Theta \circ (\phi_c)_{z(\nu)}$ it follows that $S_{\phi_c}(\bM_\Theta) \subset S_\phi(\bG)  $.
%Combining with $S_\phi(\bG)  \subset Z_{\Gv}(\phi(\Frob))$ gives
%\begin{equation*} %\label{eq: stabiliser identity}
Hence $S_\phi(\bG) =  S_{\phi_c}(\bM_\Theta)$.
%\end{equation*}
%$\sigma \circ i_\Theta \circ (\phi_c)_{z(\nu)} = i_\Theta \circ \sigma \circ (\phi_c)_{z(\nu)}$. 
 Taking preimage under $p$ gives $S_{\phi}^+(\bG)  = S_{\phi_c}^+(\bM_\Theta) $. % and by Lemma \ref{lemma: sigma  central isogeny}, $p$ intertwines the compact real forms on $\overline{G}^\vee$ and $\Gv$ so $\sigma (S_{\phi}^+(G)) = S_{\phi^\sigma}^+(G) = S_{\phi}^+(G)$ is also stable under $\sigma$.

%such that the following  commutes:
%\[
%\begin{tikzcd}
%S_\phi(G)  \arrow[r, "\sigma"] \arrow[d] & S_{\phi^+}(G) \arrow[d]  \\  % \arrow[r,"="] & S_{\phi}(G)  
%S_{\phi,\ad}(G) \arrow[r, "\overline{\sigma}"]               & %S_{\phi^+,\ad}(G) \\ % & \arrow[l, "="'] S_{\phi,\ad}(G).
%\end{tikzcd}
%\]
%By \cite[Proposition 2.37a]{Milne_2017} $\pi_0$ is functorial so 
%As $\sigma $ is a homeomorphism, $\pi_0({\sigma})$ is well-defined.  As $S_{\phi}(G) = S_{\phi_c}(M_\Theta)$ is $\sigma$-stable and Zariski-closed $\pi_0(\sigma)$ is the identity on $\pi_0(S_\phi(G))$ by Proposition \ref{prop: Zariski}. Hence also for $\cS_{\phi}^+(G) = \cS_{\phi_c}^+(M_\Theta)$.
The same argument holds for $\phi'$ as $ Z_{\Gv}(z(\nu)) =  Z_{\Gv}(z(-\nu))$
\end{proof}
\qed

\begin{lemma} \label{lemma: enh parabolic lift}
    For  $\nu \in \pm \afr_\Theta^{*+}$ and $\phi_c \in [\phi_c]_\Theta \in \Phi_\bdd(\bM_\Theta)$ let
\[
{}_\nu \nind{\bM_\Theta}{\bG} \colon \Irr \cS_\phi^+(\bM_\Theta) \to \Irr \cS_\phi^+(\bG) \qquad (\phi_c, \rho)_\Theta \mapsto (i_\Theta \circ (\phi_c)_{z(\nu)}, \rho).
\]
    This intertwines the conjugation action of $M_\Theta^\vee$ and  descends to a bijection
    \[
    {}_\nu \nind{\bM_\Theta}{\bG} \colon \mathcal E_{[\phi_c]_\Theta}(\bM_\Theta) \to \mathcal E_{j(\Theta, [\phi_c]_\Theta, \nu)}(\bG) \] %, \qquad [\phi_c, \rho]_\Theta \mapsto [i_\Theta \circ (\phi_c)_{z(\nu)}, \rho].
     which for all $[c] \in H^1(\bu \to W , \bZ \to \bM_\Theta)  \cup
H^1(\bu \to W , \bZ \to \bG)$  restricts to a bijection
    \[
    {}_\nu \nind{\bM_\Theta}{\bG} \colon \mathcal E_{[\phi_c]_\Theta}(\bM_\Theta, {[c]}) \to \mathcal E_{j(\Theta, [\phi_c]_\Theta, \nu)}(\bG,{[c]}).
    \]
    
    Furthermore these are empty for $[c] \in H^1(\bu \to W , \bZ \to \bG)$ such that $\bM_\Theta$ does not transfer to $[c]$.
\end{lemma}
\begin{proof}
 By the previous lemma  the map exists and it suffices to consider $\nu \in \afr_\Theta^{*+}$. By construction $z(\nu)$ commutes with $M_\Theta^\vee$ and so $\Ad(m) \circ {}_\nu \nind{M_\Theta}{G} = {}_\nu \nind{M_\Theta}{G} \circ \Ad(m)$, hence the map is well-defined on $M_\Theta^\vee$-orbits. The bijection can now be seen by choosing standard representatives and applying Corollary \ref{cor: enhancement bijection} %  and Lemma \ref{lemma: sigma to pi0}
 \[
 \mathcal E_{[\phi_c]_\Theta}(M_\Theta, [c]) \cong \Irr \cS_{\phi_c}^+(M_\Theta, [c])  =  \Irr {\cS}_{i_\Theta \circ (\phi_c)_{z(\nu)}}^+(G, [c]) \cong  \mathcal E_{j(\Theta, [\phi_c]_\Theta, \nu)}(G,{[c]}).
 \]

The final claim follows from Lemma \ref{lemma: central characters of irr levi exchange}.
\end{proof}
\qed

\begin{definition}
    An \emph{enhanced L-parameter standard triple} $(\Theta, [\phi_c, \rho]_\Theta, \nu)$ consists of a subset $\Theta \subset \Delta_0$, an enhanced bounded L-parameter $[\phi_c, \rho]_\Theta \in \cE_\bdd (M_\Theta)$, and a parameter $\nu \in \afr_\Theta^{*+}$. The set of enhanced L-parameter standard triples is $\PST^e$.
\end{definition}

\begin{theorem}[Langlands classification for enhanced L-parameters] \label{thm: Langlands class enh L params}
    The map 
    \[
 j^e \colon  \PST^e \to \cE(G), \qquad (\Theta, [\phi_c, \rho]_\Theta, \nu) \mapsto {}_\nu \nind{M_\Theta}{G}([\phi_c, \rho]_\Theta)
    \]
    is a bijection.
\end{theorem}
\begin{proof}
    Follows from Lemmata \ref{lemma: Langlands class L params} and \ref{lemma: enh parabolic lift}.
\end{proof}
\qed

\subsection{The compact real form on enhanced L-parameters}
\begin{lemma} \label{lemma: sigma enh bij}
    Let $\phi \in [\phi] \in \Phi(\bG)$. Then the compact real form on $\LG$ %and 
    %$\overline{G}^\vee$ given by Lemma \ref{lemma: sigma  central isogeny} 
    restricts to a bijection
$    S_{\phi}^+(\bG) \cong S_{\phi^\sigma}^+(\bG)
$    and induces
    $\pi_0(\sigma)  \colon \cS_\phi^+(\bG) \to \cS_{\phi^\sigma}^+(\bG)$. 
    
    Hence the map
    \[
    \sigma[\phi, \rho] = [\phi^\sigma , \rho \circ \pi_0(\sigma)]
    \]
    is an involution on $\mathcal E(\bG) $ and restricts to bijections
    \[
    \mathcal E_{[\phi]}(\bG) \to \mathcal E_{[\phi^\sigma]}(\bG), \qquad  \mathcal E_{[\phi]}(\bG,[c]) \to \mathcal E_{[\phi^\sigma]}(\bG,[c]).
    \]
\end{lemma}
\begin{proof}
The compact real form on $\LG$ restricts to the compact real form given by Lemma \ref{lemma: sigma  central isogeny}. This preserves $\Gv$ and commutes with $p$ so $\sigma(S_{\phi}^+(\bG)) = S_{\phi^\sigma}^+(\bG)$.
As $\sigma$ a homeomorphism it descends to  $\pi_0(\sigma) \colon \cS_\phi^+(\bG) \to \cS_{\phi^\sigma}^+(\bG)$.

The map on enhanced parameters is well-defined as  %$\psi = {}^g \phi$ gives $\psi^\sigma = {}^{\sigma(g)} (\phi^\sigma)$.
$\Ad(\sigma(g)) \circ \sigma = \sigma \circ \Ad(g)$.
    This is clearly involutive, and $Z(\overline{G}^\vee)^+$ a $\sigma$-stable closed subgroup hence by Proposition \ref{prop: Zariski} it is fixed pointwise by $\pi_0(\sigma)$  so $\chi_\rho^\bG = \chi_{\rho \circ \pi_0(\sigma)}^\bG$.   
\end{proof}
\qed

    \begin{lemma}  \label{lemma: sigma to pi0}
Let $\phi = i_\Theta \circ (\phi_c)_{z(\nu)} \in [\phi] \in \Phi(\bG)$ be a standard representative of $j(\Theta, [\phi_c], \nu)$.    Then
\[
\phi^\sigma = i_\Theta \circ (\phi_c)_{z(-\nu)}, \quad S_{\phi}(\bG) = S_{\phi^\sigma}(\bG),  \quad S_{\phi}^+(\bG) = S_{\phi^\sigma}^+(\bG),
\]
and $\sigma$ descends to the identity map $\pi_0(\sigma) = \id$ on   %$\pi_0(S_\phi(G))$ and  
${\cS}_\phi^+(\bG) = \cS_{\phi^\sigma}^+(\bG)$.
\end{lemma}
\begin{proof}
The first equality is equation (\ref{eq: + of param}). The second and third follow from Lemma \ref{lemma: ind enh}. Hence $S_{\phi}^+(\bG)$ is a $\sigma$-stable closed subgroup of $\overline{G}^\vee$ so  finish with Proposition \ref{prop: Zariski}.
\end{proof}
\qed 

\subsection{Aside: The Tits group}
Let $C$ be an algebraically closed field of characteristic zero and $\mathbb G$ a connected reductive $C$-group. Fix a pinning $\cP = (\mathbb B, \mathbb T, \{X_\alpha \colon \alpha \in \Delta \}) $ on   $\mathbb{G}$. 
The root group $\mathbb U_\alpha$ is the unique $\mathbb T$-stable algebraic subgroup of $\mathbb G$ which is isomorphic to the additive group $\mathbb G_a$  and such that  $\mathbb T$ acts through the character $\alpha$ \cite[21.19]{Milne_2017}, that is, for any isomorphism $u \colon \mathbb G_a \to \mathbb U_\alpha$,
\[
\Ad(t)(u(a)) = u(\alpha(t) a).
\]

Let $X_{-\alpha} \in \Lie \mathbb G$ be the $-\alpha$ weight vector satisfying $\alpha([X_\alpha , X_{-\alpha}])= 2$ and for $\alpha \in \Delta \cup -\Delta$ let $u_\alpha \colon \mathbb G_a \to \mathbb U_\alpha \subset \mathbb G$ be the isomorphism uniquely determined by $\diff u_\alpha(1) = X_\alpha$. Then 
\begin{equation}\label{eq: Tits lift}
n_\alpha = u_\alpha(1) u_{-\alpha}(-1) u_\alpha(1) \in  N_{\mathbb G}(\mathbb T)(C)
\end{equation}
  is a lift of $s_\alpha$ \cite[Theorem 21.11]{Milne_2017}.  For a reduced expression $w = s_{\alpha_1} \dots s_{\alpha_n}$ let 
  \begin{equation*} 
  n_w = n_{\alpha_1} \dots n_{\alpha_n}.
  \end{equation*}
This is a well-defined set map $W(\mathbb G , \mathbb T) \to N_{\mathbb G}(\mathbb T)(C)$ which is a section for the surjection $N_{\mathbb G}(\mathbb T)(C) \to W(\mathbb G , \mathbb T)$  \cite{AdamsHe, Tits66}.   We call $n_w$ the \emph{canonical lift} of $w$.

\begin{lemma} \label{lemma: canonical lift fixed by sigma}
 Suppose $C = \C$ and let $\sigma$ be the compact real form associated to $\cP$ and $w \in W$. Then $\sigma(n_w) = n_w$. 
\end{lemma}
\begin{proof}
% There is a a homomorphism $\phi \colon \SL_2(C) \to \mathbb G(C)$ such that $X_\alpha, X_{-\alpha},[X_\alpha, X_{-\alpha}] $ is the image of the standard $\frak{sl}_2(C)$-triple $(E,F,H)$ under $\diff \phi$. The  standard $\SL_2(C)$-triple $(e,f,h)$ satisfies $ef^{-1} e = f^{-1} e f^{-1}$ hence so does its image under $\phi$. 
By definition $\sigma(n_\alpha) =  u_{-\alpha}(-1) u_{\alpha}(1) u_{-\alpha}(-1) = \exp -X_{-\alpha} \exp X_\alpha \exp -X_{-\alpha}$. There is a homomorphism $\phi \colon \SL_2(C) \to \mathbb G(C)$ such that $X_\alpha, X_{-\alpha},[X_\alpha, X_{-\alpha}] $ is the image of the standard $\frak{sl}_2(C)$-triple $(E,F,H)$ under $\diff \phi$. 
Their exponentials $(e,f,h)$  in $\SL_2(C)$ satisfy $ef^{-1}e = f^{-1} e f^{-1}$ hence $\sigma(n_\alpha) = n_\alpha$ from which the result follows.
%Now
%\[
%\exp -X_{-\alpha} \exp X_\alpha \exp -X_{-\alpha} = \exp \diff \phi(-F) \exp \diff \phi(E) \exp  \diff \phi(-F) = \phi(\exp(-F)\exp(E)\exp(-F))
%\]
\end{proof}
\qed

\subsection{The action of the Weyl group}
We use canonical lifts to extend Lemma \ref{lemma: conj LM} to an action of the Weyl group on enhanced L-parameters.

For $\Theta \subset \Delta_0$ let $n_\Theta^\vee = n_{w_0w_\Theta} \in N_{\Gv}(T^\vee)$ be the canonical lift of $w_0w_\Theta \in W(G^\vee,T^\vee)^{\mu^\vee(\Gamma_{E/F})}$ (see Lemma \ref{lemma: Weyl group iso}).

\begin{lemma} \label{lemma: canonical lift conj sigma fixed}
   The canonical lift $n_\Theta^\vee$ is fixed under $\sigma$ and $\mu^\vee(\Gamma_{E/F})$. %Hence $\Ad(n_\Theta^\vee)$
   Hence if $\phi_c \in \Phi_\bdd(\bM_\Theta)$ then $\Ad(n_\Theta^\vee) \circ \phi_c \in \Phi_\bdd(\bM_{\Theta^*})$ and $( \Ad(n_\Theta^\vee) \circ \phi_c)^\sigma =  \Ad(n_\Theta^\vee)  \circ \phi_c$.
\end{lemma}
\begin{proof}
    The first part is Lemma \ref{lemma: canonical lift fixed by sigma} and the second claim follows from $\Gamma_{E/F}$ acting by pinned automorphisms so $\mu^\vee(\gamma)(n_\alpha) = n_{\gamma(\alpha)}$, and $w_0w_\Theta \in W(G^\vee,T^\vee)^{\mu^\vee(\Gamma_{E/F})}$. Finish with Lemma \ref{lemma: conj LM}. 
\end{proof}
\qed

\begin{lemma} \label{lemma: enh action n}
    Let $\phi\in [\phi]_\Theta \in \Phi(\bM_\Theta)$ and  %$n_\Theta^\vee \in N_{\Gv}(T^\vee)^{\mu^\vee(\Gamma_{E/F})}$ be the canonical  lift of $w_0 w_\Theta$ as in Lemma \ref{lemma: conj LM}. C
    choose $\overline{n_\Theta^\vee} \in p^{-1}(n_\Theta^\vee)$ where $p \colon \overline{G}^\vee \to \Gv$ is given by (\ref{eq: Kaletha dual}). Then $\Ad(\overline{n_\Theta^\vee})$ restricts to an isomorphism
    \[
\Ad(\overline{n_\Theta^\vee}) \colon   S_{\phi}^+(\bM_\Theta) \to S_{{}^{n_\Theta^\vee}\phi}^+(\bM_{\Theta^*})
    \]
    independent of the choice of $\overline{n_\Theta^\vee}$, fixing $Z(\overline{G}^\vee)^+$ pointwise and descending to an isomorphism
    \[
    \pi_0(\Ad(\overline{n_\Theta^\vee})) \colon   \cS_\phi^+(\bM_\Theta) \to \cS_{{}^{n_\Theta^\vee}\phi}^+(\bM_{\Theta^*}).
    \]
\end{lemma}
\begin{proof}
Conjugation by $n_\Theta^\vee$ is an isomorphism $M_\Theta^\vee \to M_{\Theta^*}^\vee$ which commutes with the $\Gamma_{E/F}$-action by Lemma \ref{lemma: canonical lift conj sigma fixed} so restricts to isomorphisms $ S_{ \phi}(\bM_\Theta) \to S_{ {}^{n^\vee} \phi}(\bM_{\Theta^*})$ and
    $ Z(M_\Theta^\vee)^{\Gamma_{E/F}} \to Z(M_{\Theta^*}^\vee)^{\Gamma_{E/F}}$. As $p \circ \Ad(\overline{n_\Theta^\vee}) = \Ad(n_\Theta^\vee) \circ p$ this lifts to $S_{\phi}^+(\bM_\Theta) \to S_{{}^{n_\Theta^\vee}\phi}^+(\bM_{\Theta^*})$. Using Lemma \ref{lemma: isogeny preserves Z}  $Z(\overline{G}^\vee)^+ \subset Z(\overline{G}^\vee) = p^{-1} (Z(G^\vee))$   so this is fixed pointwise by conjugation. 
    By \cite[Proposition 2.37a]{Milne_2017} $\pi_0$ is functorial so preserves isomorphisms.
\end{proof}
\qed

\begin{corollary} \label{cor: vertical 1}
With the notation as above, let
     \[
    n_\Theta^\vee \colon (\phi, \rho)_\Theta \mapsto ({}^{n_\Theta^\vee}\phi, \rho \circ \pi_0(\Ad(\overline{n_\Theta^\vee})^{-1}))_{\Theta^*}.
    \]
    This descends to a bijection
    \[
    n_\Theta^\vee \colon \mathcal E_{[\phi]_\Theta}(\bM_\Theta) \to \mathcal E_{[{}^{n_\Theta^\vee}\phi]_{\Theta^*}}(\bM_{\Theta^*}), \qquad [\phi, \rho]_\Theta \mapsto [{}^{n_\Theta^\vee}\phi, \rho \circ \pi_0(\Ad(\overline{n_\Theta^\vee})^{-1})]_{\Theta^*}
    \]
    with inverse induced by
    $n_{\Theta^*}^\vee $.  For $[d] \in H^1(\bu \to W, \bZ \to \bG)$ this restricts to a bijection $\mathcal E_{[\phi]_\Theta}(\bM_\Theta,[d]) \to  \mathcal E_{[{}^{n_\Theta^\vee}\phi]_{\Theta^*}}(\bM_{\Theta^*}, [d])$. % restricting to a bijection $\Irr (\cS_\phi^+(M_\Theta),[c]) \to \mathcal E_{[\phi]_\Theta}(M_\Theta, [c]) $.
    
    Hence for $[c] \in H^1(\bu \to W, \bZ \to \bM_\Theta)$ and $[c'] \in H^1(\bu \to W, \bZ \to \bM_{\Theta^*})$ with $[i_*(c)] = [i_*(c')]$ it is a bijection
    \[
    \mathcal  E_{[\phi]_\Theta}(\bM_\Theta,[c]) \to   \mathcal E_{[{}^{n_\Theta^\vee}\phi]_{\Theta^*}}(\bM_{\Theta^*}, [c']).
    \]
\end{corollary}

\subsection{Compatibility of operations}

\begin{proposition} \label{prop: commuting n sigma induction}
   Let $[\phi] = j(\Theta, [\phi_c]_\Theta, \nu) \in \Phi(\bG)$. The following squares of bijections commute:
      \[
\begin{tikzcd}
\mathcal E_{[\phi_c]_\Theta}(\bM_\Theta)  \arrow[r, "{{}_\nu \nind{\bM_\Theta}{\bG}}"] \arrow[d , "n_\Theta^\vee"'] & \mathcal E_{[\phi]_\bG}(\bG)  \arrow[d, "\sigma"] \\
\mathcal E_{[{}^{n_\Theta^\vee}\phi_c]_{\Theta^*}}(\bM_{\Theta^*})  \arrow[r, "{{}_{-w_0 \nu} \nind{\bM_{\Theta^*}}{\bG}}"]               & \mathcal E_{[\phi^\sigma]_\bG}(\bG)
\end{tikzcd}
\qquad 
\begin{tikzcd}
\mathcal E_{[\phi_c]_\Theta}(\bM_\Theta,[d]_{\bG})  \arrow[r, "{{}_\nu \nind{\bM_\Theta}{\bG}}"] \arrow[d , "n_\Theta^\vee"'] & \mathcal E_{[\phi]_\bG}(\bG,[d]_\bG)  \arrow[d, "\sigma"] \\
\mathcal E_{[{}^{n_\Theta^\vee}\phi_c]_{\Theta^*}}(\bM_{\Theta^*},[d]_\bG)  \arrow[r, "{{}_{-w_0\nu} \nind{\bM_{\Theta^*}}{\bG}}"]               & \mathcal E_{[\phi^\sigma]_\bG}(\bG,[d]_\bG).
\end{tikzcd}
\]
\end{proposition}
\begin{proof}
    The horizontal arrows are bijections by Lemma \ref{lemma: enh parabolic lift} and the vertical arrows are bijections by Lemma \ref{lemma: sigma enh bij} and Corollary \ref{cor: vertical 1}. These all preserve the actions of $Z(\overline{G}^\vee)^+$ so it suffices to show the diagrams commute.

    %Choose a representative $(\phi_c, \rho)_\Theta \in [\phi_c, \rho]_\Theta \in \mathcal E_{[\phi_c]_\Theta}(M_\Theta)$ with $\phi_c^\sigma = \phi_c$. 
     The lower path evaluated at  $[\phi_c, \rho]_\Theta \in \mathcal E_{[\phi_c]_\Theta}(\bM_\Theta)$ gives
    \begin{align*}
         {}_{-w_0\nu} \nind{\bM_{\Theta^*}}{\bG} \circ n_\Theta^\vee ([\phi_c, \rho]_\Theta) &=  {}_{-w_0\nu} \nind{\bM_{\Theta^*}}{\bG}([{}^{n_\Theta^\vee}\phi_c, \rho \circ \pi_0(\Ad(\overline{n_\Theta^\vee})^{-1})]_{\Theta^*}) \\
         &= [i_{\Theta^*} \circ ({}^{n_\Theta^\vee}\phi_c)_{z(-w_0\nu)}, \rho \circ \pi_0(\Ad(\overline{n_\Theta^\vee})^{-1})]_\bG.
    \end{align*}
By Lemma \ref{lemma: conj LM}
    $
    i_{\Theta^*} \circ ({}^{n_\Theta^\vee}\phi_c)_{z(-w_0\nu)} = %i_{\Theta^*} \circ {}^{n_\Theta^\vee}((\phi_c)_{z(-\nu)}) = 
    {}^{n_\Theta^\vee} (i_{\Theta} \circ (\phi_c)_{z(-\nu)})
    $ 
    so %, ,
\[
[i_{\Theta^*} \circ ({}^{n_\Theta^\vee}\phi_c)_{z(-w_0\nu)}, \rho \circ \pi_0(\Ad(\overline{n_\Theta^\vee})^{-1})]_\bG = n_\Theta^\vee ([i_{\Theta} \circ (\phi_c)_{z(-\nu)}, \rho]_\bG) = [i_{\Theta} \circ (\phi_c)_{z(-\nu)}, \rho]_\bG
\]
as $n_\Theta^\vee \in G^\vee$.
From the proof of Proposition \ref{prop: + of param}  $i_{\Theta} \circ (\phi_c)_{z(-\nu)} = (i_{\Theta} \circ (\phi_c)_{z(\nu)})^\sigma$ and by Lemma \ref{lemma: sigma to pi0} $\pi_0(\sigma) = \id$ on ${\cS}_\phi^+(\bG) = \cS_{\phi^\sigma}^+(\bG)$ so this agrees with the upper path.
 %   \begin{align*}
 %       \sigma \circ {}_{\nu} \nind{M_{\Theta}}{G} ([\phi_c, \rho]_\Theta) &=  \sigma ([i_\Theta \circ (\phi_c)_{z(\nu)}, \rho]_G) \\
 %        &= [i_\Theta \circ (\phi_c)_{z(-\nu)}, \rho]_G
 %   \end{align*}
\end{proof}
\qed

\section{Hermitian duals and the enhanced local Langlands correspondence}
By Proposition \ref{prop: rep of rigid lift to quasisplit} for every connected reductive $F$-group $\bG'$ and $\pi \in \Pi(\bG'(F))$ there is a unique quasisplit group
 $\bG$ such that $(\bG',\psi,z) \in RI_\bZ(\bG)$ and  $\dot \pi = (\bG', \psi, z, \pi) \in \Pi^\rig(\bG, \bZ)$ where $\bZ = Z(\bG_\der)$. 

%By Proposition \ref{prop: rep of rigid lift to quasisplit} for every $F$-group $\bG'$ and  tempered representation $\pi$ of $\bG'(F)$ there is a quasisplit $F$-group $\bG$ such that $(\bG',\psi,z) \in RI_\bZ(\bG)$, and $\dot \pi = (\bG',\psi,z,\pi) \in \Pi_\temp^\rig(\bG)$. 
We adapt Kaletha's conjectural formulation   of the tempered  local Langlands correspondence \cite[(5.7)]{Kaletha2016Rigid} as follows: For  all $\Theta \subset \Delta_0$ and $ [\phi_c] \in \Phi_\bdd(\bM_\Theta)$ there exist
%Let $\bG$ be a quasisplit $F$-group and recall $\Pi_\temp^\rig(G)$ is the set of isomorphism classes of representations of rigid inner twists of  $\bG$ realised by $\bZ(\bG_\der)$. 
 finite subsets $ \Pi_{[\phi_c]}^\rig(\bM_\Theta, \bZ) \subset \Pi_\temp^\rig(\bM_\Theta, \bZ)$   giving commutative diagram
\begin{equation} \label{eq: LLC}
\begin{tikzcd}
    \Pi_{[\phi_c]}^\rig(\bM_\Theta, \bZ) \arrow[r, "{\LL_{\Theta}}"] \arrow[d] & \mathcal E_{[\phi_c]}  (\bM_\Theta)  \arrow[d] \\
    H^1(\bu \to W, \bZ \to \bM_\Theta) \arrow[r] & \Hom( \pi_0(Z(\overline{M_\Theta}^\vee)^+, \C^\times)
\end{tikzcd}
\end{equation}
where the top arrow is a bijection, the bottom arrow is $[c] \mapsto \chi_{[c]}$ defined in (\ref{eq: Kaletha}), the left arrow is $(\bM,\psi,z,\pi) \mapsto [z]$ and the right arrow assigns the $Z(\overline{M}_\Theta^\vee)^+$ character $\rho \mapsto \chi_\rho^{\bM_\Theta} $. % satisfying $\chi_\rho^G = \chi_{[z]}$. 
 %As the class $[z]$ determines the isomorphism class of rigid inner twist $(\bG',\psi,z)$, this fibre is the set of irreducible tempered representations of the group $\bG'(F)$.

  We take the following desiderata as our local Langlands conjectures, based on \cite{SilZink,BorelCorvallis, Kaletha2016Rigid}.
  
\begin{conjecture}[Local Langlands correspondence] \label{conj: LLC}
There are bijections
\[
\LL \colon \Pi^\rig(\bG, \bZ) \to \mathcal E(\bG)  \quad \text{ and } \quad \LL_{\Theta} \colon \Pi^\rig_{\temp}(\bM_\Theta, \bZ) \to \mathcal E_{\bdd}(\bM_\Theta)
\]
for all $\Theta \subset \Delta_0$
such that for $\dot \pi = (\bM, \psi, z, \pi) \in \Pi_\temp^\rig(\bM_\Theta, \bZ)$ and $\nu \in \afr_\Theta^{*+}$ the following conditions hold:
\begin{enumerate} 
 %   \item   the composite $\Irr \cS_\phi(M_\Theta)  \to \Pi_{[\phi]_\Theta} \to \Irr \cS_\psi(M_\Theta)$ is  $t(\phi, \psi)$ for every $\phi, \psi \in [\phi]_\Theta$. 
% \item $\LL|_{\Pi^\rig_{\temp}(G)} = \LL_{\Delta_0}$
 \item $\LL(J^\rig(\Theta, \dot \pi, \nu)) = {}_\nu \nind{\bM_\Theta}{\bG}(\LL_\Theta(\dot \pi))$
  \item  if $\LL_\Theta(\dot \pi) = [\phi_c, \rho]_\Theta$ then $\chi_{[z]} = \chi_\rho^{\bM_\Theta} $
 \item $\LL_{\Theta^*}({}^n \dot \pi) = n_\Theta^\vee (\LL_\Theta(\dot \pi))$ where  $n \in N_{\bG}(\bA_0)(F)$ is any lift of $w_0 w_\Theta $.
 %\item  $\pi[i_\Theta \circ (\phi_c)_{z(\nu)} , \rho] = J(\Theta , \pi[\phi_c ,t(\phi_c, \phi) \rho]_\Theta , \nu)$, and %HERE rephrase as compatibility with E_{[\phi]} ?
%     \item ${}^n  \pi[\phi_c ,\rho ]_\Theta = \pi [{}^{n_\Theta^\vee}\phi_c, t{(\phi_c, {}^{n_\Theta^\vee}\phi_c)}(\rho) ]_{\Theta^*}$ for $\phi_c \in [\phi_c]_\Theta \subset \Phi_\bdd(M_\Theta)$ where $n_\Theta^\vee \in N_{\Gv}(T^\vee)$ is the canonical lift of $w_0 w_\Theta$.
\end{enumerate}
\end{conjecture}

The first condition is compatibility with the Langlands classification and specialises to $\LL|_{\Pi^\rig_{\temp}(\bG, \bZ)} = \LL_{\Delta_0}$, recovering the tempered local Langlands correspondence for rigid inner twists of $\bG$. The second condition is that $\LL_\Theta$ is compatible with the bottom arrow of  (\ref{eq: LLC}) for the quasisplit group $\bM_\Theta$. % for Kaletha's tempered local Langlands conjecture. 
The third condition is compatibility with the $F$-isomorphism $\Ad(n) \colon \bM_\Theta \to \bM_{\Theta^*}$.  

For unipotent representations, the local Langlands correspondence is known, first for adjoint groups by Lusztig \cite{lusztigUnipotent1} and then extended by Solleveld \cite{Solleveld2023ALL}. In this case condition 3 follows from \cite[Theorem 4.1 (iii)]{Solleveld2023ALL}.

\begin{definition}
    Assume Conjecture \ref{conj: LLC}. For $[\phi] \in \Phi(\bG)$ let $\Pi^\rig_{[\phi]}(\bG, \bZ) = \LL^{-1}(\mathcal E_{[\phi]}(\bG))$. %For $[z] \in H^1(\bu \to W, \bZ \to \bG)$, 
     %\emph{the L-packet of $\bG'$ associated to  $[\phi]$}, written 
     Then $\Pi_{[\phi]}(\bG, [z])$ be the  fibre over $[z] \in H^1(\bu \to W, \bZ \to \bG)$ in $\Pi^\rig_{[\phi]}(\bG, \bZ)$.
\end{definition}

%\begin{remark} %HERE
    %Rigid inner twist [z] necessary
%\end{remark}

We now show that Conjecture \ref{conj: LLC} implies the diagram (\ref{eq: LLC}) commutes.

\begin{lemma}
Assume Conjecture \ref{conj: LLC} (1, 2). Then for every $[\phi] \in \Phi(\bG)$ and $[z] \in H^1(\bu \to W, \bZ \to \bG)$
     the map $\LL$ restricts to a bijection
    \[
    \Pi_{[\phi]}(\bG, [z]) \to \mathcal E_{[\phi]}(\bG, [z]).
    \]
\end{lemma}
\begin{proof}
By assumption $\LL$ is a bijection  so the sets $\Pi^\rig_{[\phi]}(\bG, \bZ) = \LL^{-1}(\mathcal E_{[\phi]}(\bG))$ partition $\Pi^\rig(\bG, \bZ)$.
    %As the diagram commutes, $\LL( \Pi_{[\phi]}(G'))$ is the fibre over $\chi_{[z]}$ in $\mathcal E_{[\phi]}(G)$.
   % By Theorem \ref{thm: Langlands class rep of RI} we consider $J^\rig(\Theta, \dot \pi, \nu) \in \Pi^\rig(\bG, \bZ)$ where %  $(\Theta, \dot \pi, \nu) \in \ST^\rig$. 
    %$\dot \pi = (\bM, \psi, c, \pi)$.
  %  $\dot \pi$ is a tempered representation of a rigid inner twist of $\bM_\Theta$ in the class $[c]$.
%The conjecture gives that if $\LL_\Theta(\dot \pi) = [\phi_c, \rho]_\Theta$ then $\chi_{[c]} = \chi_\rho^{\bM_\Theta}$ so $[\phi_c, \rho]_\Theta \in \mathcal{E}_{[\phi_c]}(\bM_\Theta, [c])$ and
%\[
%\LL(J^\rig(\Theta, \dot \pi, \nu)) = {}_\nu \nind{\bM_\Theta}{\bG}([\phi_c, \rho]_\Theta) \in \mathcal E_{[\phi]} (\bG, [i_*(z)]) %= [i_\Theta \circ (\phi_c)_{z(\nu)}, \rho].
%\]
%by Lemmata \ref{lemma: enh parabolic lift} and \ref{lemma: central characters of irr levi exchange}.
%
%{}_\nu \nind{\bM_\Theta}{\bG}(\LL_\Theta(\dot \pi)) 
%$
 Fix some $[\phi] \in \Phi(\bG)$ and $ \dot \pi \in \Pi^\rig_{[\phi]}(\bG, \bZ)$.   If $\dot \pi $ is tempered then this condition (2). The general case follows from Theorem \ref{thm: Langlands class rep of RI}  and condition (1).
%By definition  (see Lemma \ref{lemma: construction Jrig}) if $\dot \pi$ has class $[z]$ then $J^\rig(\Theta, \dot \pi, \nu) $ has class $[i_*(z)]$.
\end{proof}
\qed

%\begin{proposition}
%Let $\phi \in \Phi_\bdd(G)$. Then  $\rho = \rho \circ \sigma$.
  %  Suppose the properties in \S\ref{sec: conjectures} are satisfied by an irreducible tempered representation $\pi \in \Irr G$ .  Then . If  $G$ is quasisplit and $\pi_{\phi, \rho}$ then in addition .
%\end{proposition}

The interaction between hermitian duals and the local Langlands correspondence   for $\GL_n(\Re)$ is given by \cite[Theorem 1.5]{AdamsVogan16}. We now give the analogous result for  connected reductive groups  over nonarchimedean local  fields.

%For ease of notation we write $\rho \circ \sigma$ to mean $\rho \circ \pi_0(\overline{\sigma})$.

\begin{theorem} \label{thm: LL +}
   % Let $\dot \pi \in \Pi^\rig(G)$ and 
   Suppose Conjecture \ref{conj: LLC} (1, 2) holds for $\bG$.
    Then condition 3 is equivalent to 
   \[
   \LL(\dot \pi^h) = \sigma (\LL(\dot \pi)) \qquad \text{ for all } \dot \pi \in \Pi^\rig(\bG, \bZ).
   \]
   % and furthermore enhancements satisfy $(\pi[\phi, \rho])^+ = \pi[\phi^+, \rho \circ \pi_0(\overline{\sigma})]$. %{}^{n_\Theta^\vee}
\end{theorem}
\begin{proof}
By Theorem \ref{thm: Langlands class rep of RI} we can write $\dot \pi = J^\rig(\Theta, \dot \tau, \nu)$ for some $(\Theta, \dot \tau, \nu) \in \ST^\rig$. By Proposition \ref{prop: + simple RI}  and condition 1
\[
\LL(\dot \pi^h) = \LL(J^\rig(\Theta^*, {}^n \dot \tau, -w_0\nu)) = 
{}_{-w_0\nu} \nind{\bM_{\Theta^*}}{\bG}(\LL_{\Theta^*}({}^n \dot \tau)).
\]
By Proposition \ref{prop: commuting n sigma induction} and condition 1 
\[
\sigma (\LL(\dot \pi)) = \sigma ({}_\nu \nind{\bM_\Theta}{\bG}(\LL_\Theta(\dot \tau))) = {}_{-w_0\nu} \nind{\bM_{\Theta^*}}{\bG}(n_\Theta^\vee(\LL_\Theta(\dot \tau))).
\]
It follows that condition 3 implies $\LL(\dot \pi^h) = \sigma (\LL(\dot \pi))$. %Conversely  ${}_{-w_0\nu} \nind{\bM_{\Theta^*}}{\bG}$ is injective by Lemma~\ref{lemma: enh parabolic lift}.
The converse follows from Theorem \ref{thm: Langlands class rep of RI}.
\end{proof}
\qed

\begin{corollary}
   Suppose Conjecture \ref{conj: LLC} holds and fix a  standard representative $\phi = i_\Theta \circ (\phi_c)_{z(\nu)} \in j(\Theta, [\phi_c],\nu) \in \Phi(\bG)$. If  $\LL(\dot \pi) = [\phi, \rho]$ then
    \[
   \LL(\dot \pi^h) = [\phi^\sigma, \rho ]
    \]
    with $\phi^\sigma = i_\Theta \circ (\phi_c)_{z(-\nu)}$.
\end{corollary}

\begin{corollary}
 Suppose Conjecture \ref{conj: LLC} holds. Choose $[z] \in H^1(\bu \to W, \bZ \to \bG)$ and $[\phi] \in \Phi(\bG)$. The map $\pi \mapsto \pi^h$ is a bijection $\Pi_{[\phi]}(\bG, [z]) \to \Pi_{[\phi^\sigma]}(\bG, [z])$.  Hence if $[\phi] \neq [\phi^\sigma]$ then no member of $\Pi^\rig_{[\phi]}(\bG, \bZ)$ is hermitian.
\end{corollary}

%\begin{corollary}
%    Suppose Conjecture \ref{conj: LLC} holds. Then ${R}(\LL(\pi^\sigma)) = {R}(\LL(\pi))^h$.
%\end{corollary}

\subsection{Equivalences of desiderata} \label{sec: equivalences}
 Conjecture \ref{conj: LLC} (1) is a classical  compatibility with parabolic induction  \cite[3.5 Remark]{SilZink}.
 However     it is observed in \cite[1.4*, 4.6*]{SilZink}
     that there are alternative classifications
     \[
     \begin{aligned}
         s \colon  \mathrm{PST} &\to \Phi(\bG), &  (\Theta , [\phi_c]_\Theta , \nu) &\mapsto [i_\Theta \circ {(\phi_c)}_{z(-\nu)}] \\
        S \colon  \mathrm{ST}  &\to \Pi(\bG), & (\Theta , \pi, \nu) &\mapsto \soc (\nind{\bP_\Theta(F)}{\bG(F)} (\pi \otimes -\nu))
     \end{aligned}
 \]
     where $\soc (\nind{\bP_\Theta(F)}{\bG(F)} (\pi \otimes -\nu))$ is the unique irreducible subrepresentation. %These are related by $\phi_{z(-\nu)}(\mathrm{Frob}) = \phi_{z(\nu)}(\mathrm{Frob^{-1}})$
    % (i.e., replacing arithmetic Frobenius with geometric Frobenius) on the parameter side, and taking contragredients $s$ on the representation side.
   % Parabolic induction commutes with taking contragredients   $J \mapsto \widetilde{J}$ hence $S(\Theta, \pi,\nu) = \widetilde{J}(\Theta, \widetilde{\pi},\nu)$ \cite[1.4*]{SilZink} and  equation (\ref{eq: + of param})  shows $j(\Theta, [\phi_c]_\Theta, \nu)^+ = s(\Theta, [\phi_c]_\Theta , \nu)$. 
We extend these to
%\begin{lemma} \label{lemma: Srig se}
    %For $(\Theta, \dot \pi, \nu) \in \ST^\rig$ 
    \begin{align*}
        S^\rig \colon    \ST^\rig  &\to \Pi^\rig(G), & (\Theta , \dot \pi, \nu) &\mapsto (\bG' , \psi , i_*(z), \soc (\nind{\psi(\bP_\Theta)(F)}{\bG'(F)} (\pi \otimes -\nu \circ \psi^{-1})) ) \\
        s^e \colon \mathrm{PST}^e &\to \mathcal{E}(\bG), &  (\Theta , [\phi_c, \rho]_\Theta , \nu) &\mapsto  {}_{-\nu} \nind{M_\Theta}{G}([\phi_c, \rho]_\Theta) = [i_\Theta \circ {(\phi_c)}_{z(-\nu)}, \rho].
    \end{align*}
    
%\end{lemma}
%\begin{proof}
%    
%\end{proof}
%\qed

   \iffalse
  In the proofs of Propositions \ref{prop: + of simple} and \ref{prop: + of param} we show the alternative classifications are obtained by compositing $J$ with $h$ (resp. j with $\sigma$), and so for the conjectural map $\LL$, compatibility with these alternative classifications is equivalent to compatibility of $h$ with $\sigma$.
  For the enhanced rigid setting we have %\marginpar{\raggedright define with ${}_{-\nu}i$}
 \[
     \begin{aligned} 
          s \colon \mathrm{PST}^e &\to \mathcal{E}(\bG), &  (\Theta , [\phi_c, \rho]_\Theta , \nu) &\mapsto  {}_{-\nu} \nind{\bM_\Theta}{\bG}([\phi_c, \rho]_\Theta) = [i_\Theta \circ {(\phi_c)}_{z(-\nu)}, \rho] \\
        S \colon    \ST^\rig  &\to \Pi^\rig(\bG, \bZ), & (\Theta , \dot \pi, \nu) &\mapsto \left(\bG' , \psi , i_*(z), \soc (\nind{\psi(\bP_\Theta)(F)}{\bG'(F)} (\pi \otimes -\nu \circ \psi^{-1})) \right) 
     \end{aligned}
 \]
where $\dot \pi = (\psi(\bM_\Theta), \psi|_{\bM_\Theta} , z, \pi)$  has $(\psi(\bM_\Theta), \psi|_{\bM_\Theta} , z)$ restricted from a standard $(\bG', \psi, i_*(z)) \in RI_\bZ(\bG)$. 
\fi

\begin{proposition} \label{prop: equivalences}
    Assume Conjecture \ref{conj: LLC} (1, 2). The following are equivalent:
    \begin{enumerate}
    \item[3.] $\LL_{\Theta^*}({}^n \dot \pi) = n_\Theta^\vee (\LL_\Theta(\dot \pi))$ where  $n \in N_{\bG}(\bA_0)(F)$ is any lift of $w_0 w_\Theta $.
    \item[3*.] $\LL(\dot \pi^h) = \sigma(\LL( \dot \pi))$. 
        \item[3**.] $\LL(S^\rig(\Theta, \dot \pi, \nu)) = s^e(\Theta , \LL_\Theta( \dot\pi), \nu)$. 
    \end{enumerate}
\end{proposition}
\begin{proof}
The equivalence of 3 and 3* is Theorem % \ref{thm: simplified}.
\ref{thm: LL +}. By the proof of Proposition \ref{prop: + simple RI} and Lemma \ref{lemma: sigma to pi0},
  %applying $+$ to $\LL_{\Delta_0}(J(\Theta, \pi, \nu)) = j(\Theta , \LL_\Theta(\pi), \nu)$. 
 %the proofs of Propositions \ref{prop: + of simple} and \ref{prop: + of param}.
%the discussion above.
 $S^\rig(\Theta, \dot \pi, \nu) = J^\rig(\Theta, \dot \pi, \nu)^h$ and $s^e(\Theta , [\phi_c, \rho]_\Theta , \nu) = j^e(\Theta , [\phi_c, \rho]_\Theta , \nu)^\sigma$, hence the equivalence of 3* and 3**.
\end{proof}
\qed
%The following proposition states that Conjecture \ref{conj: LLC} (4,5) on the compatibility of normalisation of enhancements can be achieved canonically. 

\begin{proposition}
    Consider pairs $(\Theta, \Theta^*)$ for $\Theta \subset \Delta_0$. Suppose for one representative  $\Theta$ of each pair %, and for all $ [\phi]_\Theta \in \Phi_\bdd(M_\Theta)$, 
    there is a bijection 
  \begin{equation*} 
\LL_\Theta \colon \Pi_\temp^\rig(\bM_\Theta, \bZ) \to \cE_\bdd(\bM_\Theta)
  \end{equation*}
  satisfying Conjecture \ref{conj: LLC} (2) and, if $\Theta^* = \Theta$, also satisfying (3).
%  Then this extends canonically to a bijection $ \mathcal E_{[\phi]_\Theta}(M_\Theta)  \to \Pi_{[\phi]_\Theta}$ for every $\Theta \subset \Delta_0$ and $ [\phi]_\Theta \in \Phi(M_\Theta)$ 
Then there exist  unique bijections 
\[
\LL_{\Theta^*} \colon \Pi_\temp^\rig(\bM_{\Theta^*}, \bZ) \to \cE_\bdd(\bM_{\Theta^*})  ,\qquad \LL \colon \Pi^\rig(\bG, \bZ) \to \cE(\bG)
\]
satisfying Conjecture~\ref{conj: LLC}.
\end{proposition}
\begin{proof} For $\Theta$ a chosen representative and $\dot \pi \in \Pi_\temp^\rig(\bM_{\Theta^*}, \bZ)$,
  define   
  \[
  \LL_{\Theta^*}( \dot \pi) = n_\Theta^\vee(\LL_\Theta({}^{n^{-1}} \dot \pi))
  \]
  and then for all $\Theta \subset \Delta_0$ define 
 \[
  \LL(J^\rig(\Theta, \dot \pi, \nu)) = {}_\nu \nind{\bM_\Theta}{\bG}(\LL_\Theta(\dot \pi)).
 \]
  By Theorems \ref{thm: Langlands class rep of RI} and \ref{thm: Langlands class enh L params}, $\LL$ is a bijection satisfying (1).
  %By Lemma \ref{lemma: n action of Pi rig} and Corollary \ref{cor: vertical 1}
  By construction, $\LL_{\Theta^*}({}^n \dot \pi) = n_\Theta^\vee (\LL_\Theta(\dot \pi))$ for the chosen $\Theta$. It remains to show $\LL_{\Theta}({}^{n'} \dot \pi) = n_{\Theta^*}^\vee (\LL_{\Theta^*}(\dot \pi))$ where $n'$ lifts $w_0 w_{\Theta^*}$. In the proof of  Lemma \ref{lemma: conj LM} we show $w_0 w_{\Theta^*} = w_{\Theta} w_0 = (w_0 w_{\Theta})^{-1}$ hence $n' n $ is a lift of the identity and by Lemma \ref{lemma: n action of Pi rig} ${}^{n'n} \dot \pi = \dot \pi$, and similarly $ n_{\Theta^*}^\vee   n_{\Theta}^\vee \in T^\vee  \subset M_\Theta^\vee$ acts trivially on enhanced L-parameters. Hence replacing $\dot \pi $ by ${}^n \dot \pi$ and applying $n_{\Theta^*}^\vee$ gives (3) for all $\Theta \subset \Delta_0$.

  Condition (2) follows from the final part of Corollary \ref{cor: vertical 1}.
  %, let $\dot \pi = (\bM, \psi, z, \pi) \in \Pi_\temp^\rig(\bM_{\Theta^*})$ with $\LL_{\Theta^*}(\dot \pi) = [\phi_c, \rho]_{\Theta^*}$. We wish to show $\chi_\rho^{M_{\Theta^*}} = \chi_{[z]_{\Theta^*}}$.
  %Let $n$ lift $w_0 w_{\Theta}$, so
  %using Corollary \ref{cor: vertical 1}
  %\[
  %\LL_\Theta({}^{n^{-1}} \dot \pi) = (n_\Theta^\vee)^{-1}([\phi_c, \rho]_{\Theta^*}) = n_{\Theta^*}^\vee ([\phi_c, \rho]_{\Theta^*}) = [{}^{n_{\Theta^*}^\vee}\phi, \rho \circ \pi_0(\Ad(\overline{n_{\Theta^*}^\vee})^{-1})]_{\Theta}.
  %\]
\end{proof}
\qed

\bibliographystyle{aalpha}
\bibliography{bibfile}
\end{document}